\documentclass{article}

\usepackage{arxiv}
\usepackage[applemac]{inputenc} 		
\usepackage[T1]{fontenc}    		
\usepackage[colorlinks]{hyperref}[6.83]      
\usepackage{url}            			
\usepackage{amsthm}
\usepackage{booktabs}       		
\usepackage{amsfonts}       		
\usepackage{amsmath}
\usepackage{nicefrac}       		
\usepackage{microtype}      		
\usepackage{lipsum}				
\usepackage[square,numbers]{natbib}
\usepackage{mathtools}
\usepackage{algpseudocode}
\usepackage{graphicx}
\usepackage{indentfirst,latexsym,bm}

\usepackage{amssymb}
\usepackage{xcolor}
\usepackage{comment}
\usepackage{enumitem}
\usepackage{dsfont}

\usepackage{subcaption}  
\usepackage{algorithm}
\usepackage{algorithmicx}
\usepackage{float}
\usepackage{caption}

\usepackage{todonotes}
\usepackage{makecell}
\usepackage[flushleft]{threeparttable} 
\usepackage{tabularx,array}
\usepackage{bbding}
\usepackage{tikz}
\usetikzlibrary{arrows.meta,positioning}
\usepackage{pgfplots}
\pgfplotsset{compat=newest}
\usepgfplotslibrary{fillbetween}
\usetikzlibrary{shapes,decorations}
\usetikzlibrary{fit}

\colorlet{color1}{blue}
\colorlet{color2}{red!50!black}

\definecolor{ivory}{RGB}{218,215,203}

\definecolor{cuhkp}{RGB}{98,56,105} 	
\definecolor{cuhkpl}{RGB}{152,24,147} 	
\definecolor{cuhkb}{RGB}{219,160,1} 	
\definecolor{cuhkbd}{RGB}{178,129,0} 	
\definecolor{cuhkr}{RGB}{88,35,155}  	

\hypersetup{
  pdftitle={Distributed Stochastic Gradient Tracking over Time-Varying Networks: Linear Speedup for Smooth Nonconvex Optimization},
  pdfauthor={Yao Song, Kun Huang, Shi Pu},
  pdfkeywords={decentralized optimization, distributed optimization, distributed stochastic gradient tracking, time-varying networks, linear speedup, nonconvex optimization, expected B-contraction, ABC condition, data heterogeneity, decentralized learning},
  colorlinks=true,
  frenchlinks=false,
  pdfborder={0 0 0},
  naturalnames=false,
  hypertexnames=false,
  breaklinks,
  allcolors = cuhkbd,
  urlcolor = color2,
}

\RequirePackage[capitalize,nameinlink]{cleveref}[0.19]

\crefname{section}{section}{sections}
\crefname{subsection}{subsection}{subsections}

\Crefname{figure}{Figure}{Figures}

\crefformat{equation}{\textup{#2(#1)#3}}
\crefrangeformat{equation}{\textup{#3(#1)#4--#5(#2)#6}}
\crefmultiformat{equation}{\textup{#2(#1)#3}}{ and \textup{#2(#1)#3}}
{, \textup{#2(#1)#3}}{, and \textup{#2(#1)#3}}
\crefrangemultiformat{equation}{\textup{#3(#1)#4--#5(#2)#6}}%
{ and \textup{#3(#1)#4--#5(#2)#6}}{, \textup{#3(#1)#4--#5(#2)#6}}{, and \textup{#3(#1)#4--#5(#2)#6}}

\Crefformat{equation}{#2Equation~\textup{(#1)}#3}
\Crefrangeformat{equation}{Equations~\textup{#3(#1)#4--#5(#2)#6}}
\Crefmultiformat{equation}{Equations~\textup{#2(#1)#3}}{ and \textup{#2(#1)#3}}
{, \textup{#2(#1)#3}}{, and \textup{#2(#1)#3}}
\Crefrangemultiformat{equation}{Equations~\textup{#3(#1)#4--#5(#2)#6}}%
{ and \textup{#3(#1)#4--#5(#2)#6}}{, \textup{#3(#1)#4--#5(#2)#6}}{, and \textup{#3(#1)#4--#5(#2)#6}}

\crefdefaultlabelformat{#2\textup{#1}#3}

\theoremstyle{plain}
\newtheorem{theorem}{Theorem}[section]
\newtheorem{thm}{Theorem}[section]
\newtheorem{lemma}[thm]{Lemma}

\newtheorem{remark}{Remark}[section]
\newtheorem{assumption}[thm]{Assumption}
\theoremstyle{plain}

\newcommand{\R}{\mathbb{R}}

\newcommand{\order}[1]{\mathcal{O}\left(#1\right)}

\newcommand{\prt}[1]{\left(#1\right)}
\newcommand{\brk}[1]{\left[#1\right]}
\newcommand{\crk}[1]{\left\{#1\right\}}

\newcommand{\orderi}[1]{\mathcal{O}(#1)}
\newcommand{\prti}[1]{(#1)}
\newcommand{\brki}[1]{[#1]}
\newcommand{\crki}[1]{\{#1\}}

\newcommand{\inpro}[1]{\left\langle #1 \right\rangle}
\newcommand{\inproi}[1]{\langle #1\rangle}
\newcommand{\condE}[2]{\E\brk{#1\middle|#2}}
\newcommand{\condEi}[2]{\E[#1|#2]}
\newcommand{\norm}[1]{\left\Vert #1 \right\Vert}
\newcommand{\normi}[1]{\Vert #1 \Vert}
\newcommand{\bs}[1]{\boldsymbol{#1}}

\newcommand{\E}{\mathbb{E}}

\newcommand{\x}{\mathbf{x}}

\newcommand{\g}{\mathbf{g}}
\newcommand{\1}{\mathbf{1}}

\newcommand{\T}{\intercal}
\newcommand{\sumn}{\sum_{i=1}^n}

\newcommand{\y}{\mathbf{y}}

\newcommand{\cF}{\mathcal{F}}

\newcommand{\cL}{\mathcal{L}}
\newcommand{\0}{\mathbf{0}}

\newcommand{\cC}{\mathcal{C}}

\newcommand{\cA}{\mathcal{A}}

\newcommand{\floor}[1]{\left\lfloor#1\right\rfloor}

\usepackage{pifont}
\newcommand{\cmark}{\ding{51}}
\newcommand{\xmark}{\ding{55}}
\newtheorem{netcond}{Condition}

\newcommand{\tcL}{\tilde{\mathcal{L}}}

\title{Distributed Stochastic Gradient Tracking over Time-Varying Networks: Linear Speedup for Smooth Nonconvex Optimization}

\author{
    Yao Song\thanks{Equal contribution.} \\
    School of Data Science \\
    The Chinese University of Hong Kong, Shenzhen \\
    Shenzhen, China \\
    \texttt{yaosong1@link.cuhk.edu.cn}
    \And
    Kun Huang\footnotemark[1] \\
    Department of Decision and Control Systems \\
    School of Electrical Engineering and Computer Science\\
    KTH Royal Institute of Technology\\
    Stockholm, Sweden \\
    \texttt{kunhuang@kth.se}
    \And
    Shi Pu \\
    School of Data Science \\
    The Chinese University of Hong Kong, Shenzhen \\
    Shenzhen, China \\
    \texttt{pushi@cuhk.edu.cn}
}

\begin{document}
\maketitle
\begin{abstract}
    This paper studies distributed stochastic gradient tracking over time-varying networks (DSGT-TV) for smooth nonconvex optimization. The mixing matrices are assumed to satisfy expected $B$-contraction (Koloskova et al., 2020), a network condition that requires the consensus error to contract only in conditional expectation over windows of $B$ steps; thus, individual graphs may be disconnected. It includes both the typical $B$-contraction condition and the i.i.d.\ random-graph condition as special cases and is strictly weaker than their union. In our analysis, the mixing matrices need not be symmetric, and the stochastic gradients need only satisfy the ABC condition, which encompasses bounded variance and relaxed growth. We impose no bounded gradient dissimilarity or other data heterogeneity condition. Using a multi-step analysis over consecutive iteration windows, we prove that DSGT-TV achieves linear speedup with respect to the number of agents, matching the rate of centralized stochastic gradient descent. To the best of our knowledge, this is the first linear-speedup guarantee for smooth nonconvex decentralized stochastic optimization that simultaneously relaxes the assumptions on the network, gradient noise, and data heterogeneity. Numerical experiments demonstrate the empirical advantages of DSGT-TV over existing methods.
\end{abstract}

\section{Introduction}

We study distributed stochastic optimization over time-varying networks, where \(n\) agents collaboratively solve
\begin{equation}
\label{eq:P}
        \min_{x\in\R^p} f(x) = \frac{1}{n}\sum_{i=1}^n f_i(x).
\end{equation}
Here, \(f_i:\R^p \to \R\) denotes agent \(i\)'s local objective function. In practice, communication topologies often vary over time, e.g., due to random subgraph activation \cite{wang2022matcha} or random link failures \cite{ye2022decentralized}. At iteration $k$, the agents combine their variables through a mixing matrix $W(k)\in\R^{n\times n}$, whose $(i,j)$-th entry is the weight that agent~$i$ assigns to agent~$j$. Static-network guarantees~\cite{huang2024accelerated,pu2021distributed} assume that the mixing matrix contracts the consensus error at every step. For time-varying networks, some analyses impose single-step contraction, either uniformly, $\sup_{k\geq 0}\sigma_{\max}\prti{W(k)-\1\1^{\T}/n}<1$, where $\sigma_{\max}(\cdot)$ denotes the largest singular value, or in expectation at each iteration~\cite{huang2022optimal,yaustochastic}. The uniform condition requires every graph to be connected, whereas the expected condition can accommodate disconnected graphs when edges are activated randomly. However, neither condition applies in scenarios involving a deterministic disconnected graph, as in one-peer exponential graphs~\cite{ying2021exponential}, or skipped communication at certain steps, as in periodic communication with local updates~\cite{koloskova2020unified}. A common alternative is $B$-connectivity~\cite{assran2019stochastic,nedic2017achieving,nedic2014distributed}, which requires the union of the graphs over every window of $B$ consecutive steps to be connected. With doubly stochastic mixing matrices whose diagonal entries and active-edge weights are bounded away from zero, $B$-connectivity implies a uniform contraction over such windows~\cite{nedic2017achieving}:
\begin{equation}
    \label{eq:B-connected}
    \sup_{k\geq 0}\sigma_{\max}\prt{\prod_{t=k}^{k+B-1} W(t) - \frac{\1\1^{\T}}{n}}<1,\quad \prod_{t=k}^{k+B-1} W(t) := W(k+B-1)\cdots W(k+1)W(k).
\end{equation}
We refer to~\eqref{eq:B-connected} as $B$-contraction. Although it allows individual graphs to be disconnected, $B$-contraction is a worst-case condition: for random graphs, it must hold for every possible graph sequence, not merely in expectation. Consequently, it fails if the union graph over any $B$-step window is disconnected with positive probability, as may occur under independent random link failures~\cite{ye2022decentralized} or random subgraph activation without an always-active connected backbone~\cite{wang2022matcha}.  In such settings, contraction may hold only in expectation.

\begin{figure}[t]
    \centering
    \begin{tikzpicture}[font=\footnotesize]
        \draw[thick, rounded corners] (0,0) rectangle (13.0,5.3);
        \node[anchor=north west] at (0.1,5.25) {Expected $B$-contraction~\eqref{eq:B-contraction}};
        \fill[blue!15, fill opacity=0.7] (3.6,2.4) ellipse (2.4 and 1.5);
        \fill[orange!25, fill opacity=0.7] (7.2,2.4) ellipse (2.8 and 1.5);
        \draw (3.6,2.4) ellipse (2.4 and 1.5);
        \draw (7.2,2.4) ellipse (2.8 and 1.5);
        \draw[dashed, rounded corners] (0.5,0.35) rectangle (7.6,4.55); 
        \node[anchor=south west] at (0.55,0.4) {$B=1$};
        \node at (3.6,4.2) {i.i.d.\ random graphs~\cite{yaustochastic}};
        \node at (8.9,4.2) {$B$-contraction~\eqref{eq:B-connected}};
        \fill (2.6,2.5) circle (1.5pt) node[below, align=center] {\ref{rem:fspda:d} i.i.d.\ link\\failures};
        \fill (5.2,2.5) circle (1.5pt) node[below, align=center] {\ref{rem:fspda:c} static\\graph};
        \fill (6.7,2.5) circle (1.5pt) node[above, align=center] {\ref{rem:fspda:a}\\asymmetric\\mixing}; 
        \fill (8.9,2.5) circle (1.5pt) node[below, align=center] {\ref{rem:fspda:e} alternating\\schedule}; 
        \fill (11.5,2.5) circle (1.5pt) node[below, align=center] {\ref{rem:fspda:f} alternating\\+ failures};
    \end{tikzpicture}
    \caption{Relations among network conditions, viewed as sets of mixing-matrix sequences: expected $B$-contraction~\eqref{eq:B-contraction}, formalized as Assumption~\ref{as:graph}; the i.i.d.\ random-graph condition of \cite{yaustochastic} (Condition~\ref{as:fspda}) with $W(k)=I-\gamma\mathbf{L}(k)$; and $B$-contraction~\eqref{eq:B-connected} of \cite{nedic2017achieving} (Condition~\ref{as:diging}). The dashed box marks the sequences satisfying~\eqref{eq:B-contraction} with $B=1$. Each dot represents an example labeled by the corresponding item of Remark~\ref{rem:fspda}.}
    \label{fig:assumptions}
\end{figure}
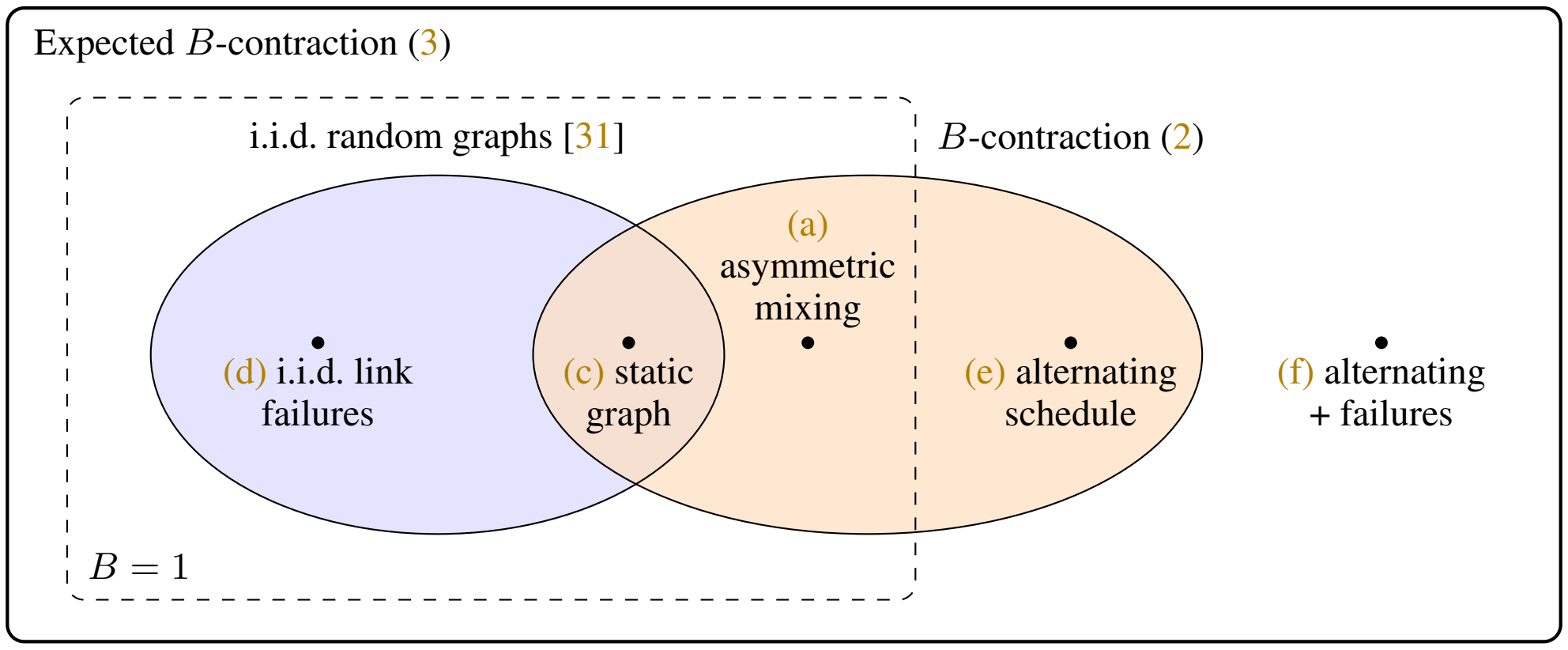

Combining the two relaxations above, we require contraction only in expectation and over windows of $B$ steps. This type of expected multi-step contraction was used in~\cite{koloskova2020unified} to analyze distributed stochastic gradient descent (DSGD) with symmetric, doubly stochastic mixing matrices. We adopt the following version, which we call expected $B$-contraction: for some $\delta\in(0,1)$ and integer $B\geq 1$,
\begin{equation}
    \label{eq:B-contraction}
    \condE{\norm{\prt{\prod_{t=k}^{k+B-1} W(t) - \frac{\1\1^{\T}}{n}}X}^2}{W(0),\ldots,W(k-1)} \leq \delta\norm{X - \frac{\1\1^{\T}}{n}X}^2
\end{equation}
for all $k\geq 0$ and every deterministic $X\in\R^{n\times p}$. Unlike the condition in~\cite{koloskova2020unified}, the mixing matrices need not be symmetric.
Condition~\eqref{eq:B-contraction} includes single-step expected contraction as the special case $B=1$, and $B$-contraction for deterministic graph sequences as another special case. It also covers settings that satisfy neither condition, such as periodic communication with random link failures, for which $B>1$ is needed. Figure~\ref{fig:assumptions} summarizes these relationships.

Although Koloskova et al.~\cite{koloskova2020unified} relax the network requirements for DSGD through expected $B$-contraction, data heterogeneity remains a separate challenge. DSGD analyses also impose the bounded gradient dissimilarity (BGD) condition~\cite{lian2017can,koloskova2020unified}: for some $\zeta,\psi\geq 0$,
\begin{equation}
    \label{eq:bgd}
    \frac{1}{n}\sum_{i=1}^n\norm{\nabla f_i(x)-\nabla f(x)}^2\leq\zeta^2+\psi^2\norm{\nabla f(x)}^2,\quad\forall x\in\R^p.
\end{equation}
This condition can fail even when every $f_i$ is smooth and bounded below (Remark~\ref{rem:bgd}). Gradient tracking removes this assumption~\cite{di2016next,qu2017harnessing,pu2021distributed,xu2015augmented}. On static networks, both DSGD \cite{lian2017can} and distributed stochastic gradient tracking (DSGT) \cite{pu2021distributed,xin2021improved,koloskova2021improved} asymptotically match the \(\orderi{1/\sqrt{nK}}\) rate achieved by centralized SGD using \(n\) samples per iteration over \(K\) iterations, thereby attaining linear speedup in \(n\). However, existing nonconvex linear-speedup guarantees for DSGT rely on static networks~\cite{xin2021improved,koloskova2021improved}. For time-varying networks, prior analyses of DSGT either do not establish linear speedup~\cite{chen2024accelerated}, or do so only under single-step contraction~\cite{huang2022optimal} or for (strongly) convex objectives with deterministic window mixing~\cite{alghunaim2026stochastic}. Under expected $B$-contraction~\eqref{eq:B-contraction}, a single step need not contract the consensus and gradient-tracking errors, precluding per-iteration arguments.

The network and heterogeneity challenges are further compounded by stochastic gradient noise. Each agent \(i\) accesses \(f_i\) only through unbiased stochastic gradients \(g_i(x;\xi_i)\). A common assumption in stochastic gradient analyses is bounded variance: \(\E\brki{\normi{g_i(x;\xi_i)-\nabla f_i(x)}^2}\leq\sigma^2\) \cite{pu2021distributed,xin2021improved,koloskova2021improved,yaustochastic}, or the relaxed growth condition~\cite{bottou2018optimization}, which allows the variance bound to depend on the gradient norm: \(\E\brki{\normi{g_i(x;\xi_i)-\nabla f_i(x)}^2}\leq\sigma^2+\eta^2\normi{\nabla f_i(x)}^2\) for some $\eta\geq 0$~\cite{khaled2022better}. These assumptions can fail even for standard finite-sum objectives \cite{khaled2022better} (see also Remark~\ref{rem:bgd}).  A more general alternative is the ABC condition \cite{khaled2022better,huang2023distributed,lei2019stochastic}, which allows the variance to grow with the local suboptimality \(f_i(x)-f_i^*\), where \(f_i^*=\inf_x f_i(x)>-\infty\).

It therefore remains open whether DSGT can achieve nonconvex linear speedup under expected \(B\)-contraction \eqref{eq:B-contraction} without imposing bounded gradient dissimilarity or bounded variance. Two challenges arise. First, a single step need not contract the consensus and gradient-tracking errors, so these coupled errors cannot generally be controlled iteration by iteration. Second, under the ABC condition, the noise level depends on the local suboptimality \(f_i(x)-f_i^*\). In the absence of per-iteration contraction, this dependence couples the noise with the consensus and tracking errors over multiple steps.

We answer this question affirmatively by studying Distributed Stochastic Gradient Tracking over Time-Varying Networks (DSGT-TV).
Our contributions are as follows.
\begin{itemize}[leftmargin=1.5em]
    \item \textbf{Linear speedup under expected $B$-contraction~\eqref{eq:B-contraction}.} For $L$-smooth nonconvex objective functions, DSGT-TV with a constant stepsize satisfies (Theorem~\ref{thm:gt-tv})
\begin{equation*}
    \begin{aligned}
        &\frac{1}{nK}\sum_{k=0}^{K-1}
            \sum_{i=1}^n
            \E\brk{\norm{\nabla f(x_i(k))}^2}=\mathcal O\Bigg(
            \frac{\sqrt{L\Delta_f\Gamma}+(L+C_0)\Delta_f}{\sqrt{nK}}+\frac{B^{4/3}\brk{(L+C_0)\Delta_f+\Gamma}}{(1-\delta)K^{2/3}}\\
        &\quad+\frac{B^2(L+C_0)\Delta_f}{(1-\delta)^2K}
            +\frac{B^2L(L+C_0)\sumn\norm{\bar{x}(0) - x_i(0)}^2}{(1-\delta)nK}+\frac{B^{4/3}\sum_{i=1}^n\|\nabla f_i(\bar{x}(0))\|^2}{(1-\delta)nK^{5/3}}\Bigg).
    \end{aligned}
\end{equation*}
    Here, $\bar{x}(0)=\frac{1}{n}\sum_{i=1}^n x_i(0)$, $f^*=\inf_x f(x)$, $\Delta_f=f(\bar{x}(0))-f^*$, $\sigma_f=f^*-\frac{1}{n}\sum_{i=1}^n f_i^*$, and $\Gamma=\sigma^2+C_0\sigma_f$, where $\sigma^2$ and $C_0$ are the constants in the ABC condition~\eqref{eq:abc}. The parameter $\delta\in(0,1)$ is the expected $B$-contraction factor in Assumption~\ref{as:graph}. 
    The leading term for sufficiently large $K$ is $\orderi{1/\sqrt{nK}}$, matching the rate of centralized SGD with $n$ samples per iteration. 
    
    \item \textbf{Weaker assumptions on the network, stochastic gradient noise, and data heterogeneity.} The mixing matrices need only satisfy expected $B$-contraction (Assumption~\ref{as:graph}), previously used to analyze DSGD with symmetric mixing matrices~\cite{koloskova2020unified}; our analysis also allows nonsymmetric matrices. Expected $B$-contraction includes both $B$-contraction~\eqref{eq:B-connected} and the i.i.d.\ random-graph condition of~\cite{yaustochastic} as special cases, and is strictly weaker than their union (Figure~\ref{fig:assumptions} and Remark~\ref{rem:fspda}). In contrast, prior guarantees for gradient tracking require single-step contraction~\cite{huang2022optimal,yaustochastic} or deterministic window mixing~\cite{alghunaim2026stochastic}. The stochastic gradients need only satisfy the ABC condition (Assumption~\ref{as:abc}), which strictly generalizes both bounded variance and relaxed growth. We impose no bounded gradient dissimilarity condition. Since smooth, lower-bounded local objectives can violate BGD, Theorem~\ref{thm:gt-tv} also covers problems excluded by BGD-based analyses (Remark~\ref{rem:bgd}).

    To the best of our knowledge, we provide the first linear-speedup guarantee for smooth nonconvex decentralized stochastic optimization that simultaneously relaxes the assumptions on the network, gradient noise, and data heterogeneity. Prior guarantees relax only some of these assumptions (Table~\ref{tab:dsgd_properties_en}).
    \item \textbf{Multi-step analysis under state-dependent noise.} We analyze the coupled evolution of objective descent, consensus error, and gradient-tracking error over windows of $B$ consecutive iterations through a Lyapunov function that combines the three quantities (see \eqref{eq:lya_can} in Section~\ref{sec:methods}). Notably, DSGT-TV does not require knowledge of when the network becomes connected.
\end{itemize}

\begin{table}[t]
    \centering
    \caption{Comparison of decentralized stochastic gradient methods that achieve linear speedup for smooth nonconvex optimization over undirected networks. The symbols \cmark\ and \xmark\ indicate whether the corresponding property is allowed or excluded by a method's assumptions, respectively. 
    The pair $(\zeta,\psi)$ denotes bounded gradient dissimilarity~\eqref{eq:bgd}; $(\zeta,0)$ corresponds to the special case $\psi=0$, and ``None'' indicates that no heterogeneity assumption is imposed (Remark~\ref{rem:bgd}). BV, RG, and ABC denote bounded variance, the relaxed growth condition, and Assumption~\ref{as:abc}, respectively. For smooth, lower bounded $f_i$, the ABC condition encompasses both BV and RG (Remark~\ref{rem:bgd}).}
    \label{tab:dsgd_properties_en}

    \small
    \setlength{\tabcolsep}{4pt}
    \renewcommand{\arraystretch}{1.15}

    \begin{tabularx}{\linewidth}{@{}l
        >{\raggedright\arraybackslash}X
        c c c l l@{}}
        \toprule
        \textbf{Method}
        & \textbf{Network condition}
        & \textbf{Random $W$}
        & \textbf{$B>1$}
        & \textbf{Asym.\ $W$}
        & \textbf{Heterogeneity}
        & \textbf{Noise} \\
        \midrule

        DSGD \cite{lian2017can}
        & Static, connected
        & \xmark & \xmark & \xmark
        & $(\zeta,0)$
        & BV \\

        DSGT \cite{koloskova2021improved}
        & Static, connected
        & \xmark & \xmark & \xmark
        & None
        & BV \\

        DSGD \cite{koloskova2020unified}
        & Expected $B$-contraction, symmetric $W$
        & \cmark & \cmark & \xmark
        & $(\zeta,\psi)$
        & RG \\

        FSPDA-SA \cite{yaustochastic}
        & I.i.d.\ subgraphs (Condition~\ref{as:fspda})
        & \cmark & \xmark & \xmark
        & None
        & BV \\

        \midrule
        \textbf{DSGT-TV (ours)}
        & \textbf{Expected $B$-contraction (Assumption~\ref{as:graph})}
        & \cmark & \cmark & \cmark
        & \textbf{None}
        & \textbf{ABC} \\

        \bottomrule
    \end{tabularx}
\end{table}

\subsection{Related Works}

For smooth nonconvex objectives over static networks, linear speedup has been extensively studied, and methods are commonly compared by their transient time, which is the number of iterations required to attain the $\orderi{1/\sqrt{nK}}$ convergence rate of centralized SGD. Let $1-\lambda$ denote the spectral gap of the fixed mixing matrix. For decentralized stochastic gradient methods, the transient time has been reduced from $\orderi{n^3/(1-\lambda)^4}$~\cite{lian2017can} to $\orderi{n^3/(1-\lambda)^2}$~\cite{alghunaim2022unified,huang2024cedas}, and then to $\orderi{n^{5/3}/(1-\lambda)}$~\cite{huang2024accelerated}. Without inner communication loops or large batches, this last bound is optimal for a general class of algorithms~\cite{huang2025distributed}. 
For DSGT, the best known transient time is $\orderi{\max\crki{n^3/(1-\lambda)^2, n/(1-\lambda)^{8/3}}}$~\cite{alghunaim2022unified,you2026stochastic}. 
These guarantees, however, rely on a static mixing matrix with per-iteration contraction and do not extend to time-varying networks in which individual graphs may be disconnected.

For time-varying networks, existing analyses differ primarily in their connectivity assumptions (Figure~\ref{fig:assumptions}). Under single-step contraction ($B=1$), Huang and Yuan~\cite{huang2022optimal} establish linear speedup using inner communication loops and large batches, while FSPDA-SA~\cite{yaustochastic} handles i.i.d.\ random subgraphs with a connected expected graph. Under the $B$-contraction condition~\eqref{eq:B-connected}, Nedi\'{c} et al.~\cite{nedic2017achieving} analyze deterministic gradient tracking (DIGing), and Alghunaim~\cite{alghunaim2026stochastic} analyzes stochastic gradient tracking; both works consider strongly convex objectives. Under expected $B$-contraction~\eqref{eq:B-contraction}, Koloskova et al.~\cite{koloskova2020unified} study DSGD, but require symmetric mixing matrix and the BGD condition. A separate line of work studies time-varying directed graphs, using column-stochastic or a pair of row-stochastic and column-stochastic matrices. Deterministic methods in this line include Subgradient-Push~\cite{nedic2014distributed}, Push-DIGing~\cite{nedic2017achieving}, and AB/Push-Pull~\cite{nedic2025ab}. For stochastic methods over directed graphs, SGP~\cite{assran2019stochastic} achieves nonconvex linear speedup under $B$-strong connectivity and BGD, whereas DSGTm-TV~\cite{nguyen2024decentralized} and Chen et al.~\cite{chen2024accelerated} study gradient tracking for strongly convex and nonconvex objectives, respectively, under bounded variance, but do not establish linear speedup. To the best of our knowledge, no prior work establishes nonconvex linear speedup for stochastic gradient tracking under~\eqref{eq:B-contraction}.

Beyond network assumptions, most decentralized analyses also impose restrictions on data heterogeneity or gradient noise. Data heterogeneity is commonly controlled through the BGD condition~\eqref{eq:bgd}~\cite{lian2017can,koloskova2020unified}, which can fail even for smooth, lower-bounded objectives~\cite[Theorem~1]{wang2026federated} (see Remark~\ref{rem:bgd}). Gradient tracking removes the need for BGD in both deterministic~\cite{di2016next,qu2017harnessing} and stochastic~\cite{pu2021distributed,xin2019introduction,koloskova2021improved} settings. For stochastic gradient noise, prior decentralized guarantees typically assume bounded variance as in~\cite{pu2021distributed,xin2021improved,koloskova2021improved,yaustochastic}. This assumption can fail even for standard finite-sum objectives~\cite{khaled2022better,huang2023distributed}. Recent decentralized analyses based on the ABC condition~\cite{huang2024accelerated,huang2024normalmap} focus on static networks. In contrast, this work analyzes decentralized stochastic gradient tracking under the ABC condition over time-varying networks.

Table~\ref{tab:dsgd_properties_en} summarizes representative decentralized stochastic gradient methods over undirected time-varying networks and compares their assumptions.

\subsection{Notation and Assumptions}

All vectors are column vectors unless specified otherwise. Let $x_i(k)\in\R^p$ denote agent $i$'s local iterate at iteration $k$, and let $\xi_i(k)$ denote the random sample drawn by agent $i$ at that iteration. Define the stochastic gradient $g_i(k):=g_i(x_i(k);\xi_i(k))$. We stack the iterates, stochastic gradients, and local gradients row-wise:
\begin{align*}
    \x(k)&:= (x_{1}(k),\ldots, x_{n}(k))^{\T}\in\R^{n\times p},\\ 
    \g(k)&:= (g_{1}(k),\ldots, g_{n}(k))^{\T}\in\R^{n\times p}, \\
    \nabla F (\x(k)) &:= \prt{\nabla f_1(x_{1}(k)),\ldots, \nabla f_n(x_{n}(k))}^{\T}\in\R^{n\times p},
\end{align*}
and write $\bs{\xi}(k):= (\xi_1(k),\ldots,\xi_n(k))^{\T}$.
Unless otherwise specified, \(\normi{\cdot}\) denotes the Euclidean norm for vectors and the Frobenius norm for matrices. For \(A,B\in\R^{n\times p}\) with rows \(A_i,B_i\), define \(\langle A,B\rangle:=\sumn\langle A_i,B_i\rangle\).

Our analysis relies on three standing assumptions: smoothness and lower boundedness of the local objectives (Assumption~\ref{as:smooth}), the ABC condition on the stochastic gradients (Assumption~\ref{as:abc}), and expected $B$-contraction of the mixing matrices (Assumption~\ref{as:graph}).

\begin{assumption}\label{as:smooth}
    Each \(f_i:\mathbb{R}^p\to\mathbb{R}\) is \(L\)-smooth, i.e., for some \(L>0\),
    \[
            \norm{\nabla f_i(x)-\nabla f_i(y)}
            \leq L\norm{x-y},
            \quad \forall x,y\in\mathbb{R}^p.
    \]
    Moreover, each \(f_i\) is bounded below:
    \[
            f_i(x)\geq f_i^*:=\inf_{x\in\mathbb{R}^p}f_i(x)>-\infty.
    \]
    We also define \(f^*:=\inf_{x\in\mathbb{R}^p}f(x)\).
\end{assumption}

We adopt the ABC condition~\cite{khaled2022better,huang2023distributed,lei2019stochastic}, which allows the variance of the stochastic gradient to grow with the local objective gap and is implied by uniformly bounded variance. Define the filtrations
\begin{align*}
    \cF(k):= \sigma\prti{\x(0), W(0), \ldots, W(k-1), \bs{\xi}(0),\ldots, \bs{\xi}(k-1)},\quad \cF^+(k):=\sigma(\cF(k),\bs{\xi}(k)).
\end{align*}
Then $\cF(k)\subset \cF^+(k)\subset\cF(k + 1)$, $\x(k)$ is $\cF(k)$-measurable, and $\g(k)$ is $\cF^+(k)$-measurable.

\begin{assumption}\label{as:abc}

    There exist constants $\sigma\geq 0$ and $C_0>0$ such that, for all $i\in\mathcal{N}:=\crki{1,2,\ldots,n}$ and $k\geq 0$,
    \begin{equation}
        \label{eq:abc}
        \condE{g_i(x_i(k);\xi_i(k))}{\cF(k)}=\nabla f_i(x_i(k))
        \quad\text{and}\quad
        \condE{\norm{g_i(k)-\nabla f_i(x_i(k))}^2}{\mathcal{F}(k)}\leq\sigma^2+C_0\brk{f_i(x_i(k))-f_i^*}.
    \end{equation}
    Moreover, the samples $\xi_1(k),\ldots,\xi_n(k)$ are conditionally independent given $\mathcal{F}(k)$.

\end{assumption}

\begin{remark}\label{rem:bgd}
    Assumptions~\ref{as:smooth} and~\ref{as:abc} cover problems excluded by analyses based on bounded gradient dissimilarity (BGD) or bounded variance. Smoothness and lower boundedness do not imply~\eqref{eq:bgd}: there exist $L$-smooth, lower-bounded $f_1,f_2$ for which~\eqref{eq:bgd} fails for every $\zeta,\psi\geq 0$~\cite[Theorem~1]{wang2026federated}. The ABC condition is strictly weaker than both bounded variance and relaxed growth~\cite{khaled2022better,huang2023distributed}. 
\end{remark}

At iteration $k$, the network  is an undirected graph $\mathcal{G}(k)=(\mathcal{N},\mathcal{E}(k))$, where $\{i,j\}\in\mathcal{E}(k)$ if and only if agents $i$ and $j$ can exchange information. Let $\mathcal{N}_i(k):=\{j:\{i,j\}\in\mathcal{E}(k)\}$ denote the neighbor set of agent $i$. Agent $i$ combines the information it receives using weights $W_{ij}(k)$, which form the mixing matrix $W(k)\in\mathbb{R}^{n\times n}$. We define products of mixing matrices by
\begin{equation}
    \label{eq:W_prod}
        \prod_{j=\ell_1}^{\ell_2} W(j) :=\begin{cases}
            W(\ell_2)\cdots W(\ell_1), &\ell_1\leq\ell_2\\
            I, &\ell_1>\ell_2,
        \end{cases} 
\end{equation}
and use the analogous convention for products of $W(j)-\frac{\1\1^{\T}}{n}$. 

The following assumption requires the mixing matrices to preserve network averages and contract the consensus error in expectation over windows of $B$ steps.

\begin{assumption}\label{as:graph}
    The mixing matrices satisfy the following conditions:
    \begin{enumerate}
        \item For every $k\geq 0$, $W(k)$ is nonnegative and doubly stochastic, i.e., $W(k)\mathbf{1}=\mathbf{1}$ and $\mathbf{1}^{\T}W(k)=\mathbf{1}^{\T}$. Moreover, $W_{ij}(k)=0$ whenever $i\neq j$ and $\{i,j\}\notin\mathcal{E}(k)$.
        
        \item There exist $\delta\in(0,1)$ and an integer $B\geq 1$ such that, for every $k\geq 0$ and every $\cF^+(k)$-measurable $X\in\mathbb{R}^{n\times p}$,
        \begin{equation*}
            \condE{\norm{\brk{\prod_{t=k}^{k + B-1}W(t) - \frac{\mathbf{1}\mathbf{1}^\T}{n}}X}^2}{\cF^+(k)} \leq \delta \norm{X - \frac{\mathbf{1}\mathbf{1}^\T}{n}X}^2.
        \end{equation*}

        \item The initial point $\x(0)$ is deterministic, and the sequence $\crki{W(k)}_{k\geq 0}$ is independent of the collection $\crki{\xi_i(k): i\in\mathcal{N},\, k\geq 0}$.
    \end{enumerate}
\end{assumption}
The independence condition in item~3 holds in typical time-varying networks, such as random subgraph activation \cite{wang2022matcha} and random link failures \cite{ye2022decentralized}, where the mixing matrices are generated independently of the data samples. Under this independence condition, item~2 is equivalent to~\eqref{eq:B-contraction}. We use the present form because $X$ may depend on the samples.

\begin{remark}\label{rem:fspda}
    We compare Assumption~\ref{as:graph} with the conditions in~\cite{yaustochastic} and~\cite{nedic2017achieving}. Throughout this comparison, assume that $\x(0)$ is deterministic, that all mixing matrices are nonnegative and doubly stochastic and respect their communication graphs, and that any random mixing sequence is independent of the data samples. Let $\mathbf{L}(k)$ be the Laplacian of $\mathcal{G}(k)$, and let $P:=I-\frac{\1\1^{\T}}{n}$. 
    
    Yau et al.~\cite{yaustochastic} draw $\mathcal{G}(k)$ at random from the subgraphs of a fixed graph $\mathcal{G}_0=(\mathcal{N},\mathcal{E}_0)$ with Laplacian $\mathbf{L}_{\mathcal{G}_0}$, independently of the data samples, and require the expected graph to be connected. 
    \begin{netcond}[{\cite[Assumption~3.2]{yaustochastic}}]\label{as:fspda}
        The graphs $\mathcal{G}(k)$, $k\geq 0$, are i.i.d.\ random subgraphs of $\mathcal{G}_0$. Moreover, there exist constants $\rho_{\max}\geq\rho_{\min}>0$ and $\bar{\rho}_{\max}\geq\bar{\rho}_{\min}>0$ such that $\rho_{\min}P\preceq\bar{\mathbf{L}}\preceq\rho_{\max}P$ and $\bar{\rho}_{\min}P\preceq\mathbf{L}_{\mathcal{G}_0}\preceq\bar{\rho}_{\max}P$, where $\bar{\mathbf{L}}:=\E[\mathbf{L}(k)]$.
    \end{netcond}
    For deterministic sequences, Nedi\'{c} et al.~\cite{nedic2017achieving} assume $B$-contraction~\eqref{eq:B-connected}, which follows from $B$-connectivity when the diagonal entries and the weights on active edges are bounded below by a positive constant. For random sequences, we consider its almost-sure version with a deterministic contraction factor.
    \begin{netcond}[{\cite[Assumption~1]{nedic2017achieving}}]\label{as:diging}
        Each $W(k)$ respects $\mathcal{G}(k)$ and is doubly stochastic. Moreover, there exist an integer $B\geq 1$ and a deterministic constant $\theta\in[0,1)$ such that
        \[
            \sup_{k\geq 0}\sigma_{\max}\prt{\prod_{j=k}^{k+B-1}W(j)-\frac{\1\1^{\T}}{n}}\leq\theta\quad\text{almost surely}.
        \]
    \end{netcond}
    These conditions are related as follows (see Appendix~\ref{app:fspda}):
    \begin{enumerate}[label=(\alph*), leftmargin=2em]
        \item\label{rem:fspda:a} Condition~\ref{as:fspda}, with $W(k)=I-\gamma\mathbf{L}(k)$ and $0<\gamma\leq 1/\bar{\rho}_{\max}$, implies Assumption~\ref{as:graph} with $B=1$ and any $\delta\in(0,1)$ satisfying $\delta\geq1-\gamma\rho_{\min}$. The converse fails: a constant nonsymmetric mixing matrix can satisfy both Assumption~\ref{as:graph} with $B=1$ and Condition~\ref{as:diging}, but it is not of the form $I-\gamma\mathbf{L}(k)$.
        \item\label{rem:fspda:b} Condition~\ref{as:diging} implies Assumption~\ref{as:graph} with the same $B$ and any $\delta\in(0,1)$ satisfying $\delta\geq\theta^2$. For deterministic sequences, the two conditions are equivalent.
        \item\label{rem:fspda:c} A static connected graph $\mathcal{G}_0$, with $W(k)\equiv I-\gamma\mathbf{L}_{\mathcal{G}_0}$ and $0<\gamma\leq 1/\bar{\rho}_{\max}$, satisfies both Conditions~\ref{as:fspda} and~\ref{as:diging}.
        \item\label{rem:fspda:d} I.i.d.\ random link failures on a connected graph satisfy Condition~\ref{as:fspda} but violate Condition~\ref{as:diging}.
        \item\label{rem:fspda:e} A deterministic schedule on three agents that alternates between the edges $\{1,2\}$ and $\{2,3\}$ satisfies Condition~\ref{as:diging} with $B=2$, but violates Assumption~\ref{as:graph} with $B=1$ and is not i.i.d., so it violates Condition~\ref{as:fspda}. Thus, by \ref{rem:fspda:d} and \ref{rem:fspda:e}, neither Condition~\ref{as:fspda} nor Condition~\ref{as:diging} implies the other.
        \item\label{rem:fspda:f} An alternating schedule with random link failures satisfies Assumption~\ref{as:graph} with $B=2$, but satisfies neither of the other two conditions.
    \end{enumerate}
    Figure~\ref{fig:assumptions} illustrates these relationships, with the examples in \ref{rem:fspda:a} and \ref{rem:fspda:c}--\ref{rem:fspda:f} marked by their corresponding labels.
\end{remark}

\section{Algorithm and Preliminary Analysis}
\label{sec:methods}

In this section, we introduce Distributed Stochastic Gradient Tracking over Time-Varying Networks (DSGT-TV) and develop the preliminary results used in its analysis.

At iteration \(k\geq0\), DSGT-TV updates each agent's local iterate and tracking variable as follows:
\begin{subequations}\label{eq:tvsgd}
    \begin{equation}
        \label{eq:xkp1}
        x_{i}(k+1)=\sum_{j\in\mathcal{N}_{i}(k)\cup\{i\}}W_{ij}(k)\prt{x_{j}(k)-\alpha y_{j}(k)},
    \end{equation}
    \begin{equation}
        \label{eq:ykp1}
        y_{i}(k+1)=\sum_{j\in\mathcal{N}_{i}(k)\cup\{i\}}W_{ij}(k)y_{j}(k)+g_{i}(k+1)-g_{i}(k).
    \end{equation}
\end{subequations}
Here, $\alpha>0$ is the stepsize, and \(y_i(0)=g_i(x_i(0);\xi_i(0))\). In~\eqref{eq:xkp1}, each agent takes a local step along its tracking variable $y_i(k)$ and averages the result with information from its current neighbors. Then, in~\eqref{eq:ykp1} it updates tracking variable $y_i(k)$ by mixing with its neighbors and adding a stochastic gradient correction. Since $\1^{\T}W(k)=\1^{\T}$, this update \eqref{eq:ykp1} preserves $\frac{1}{n}\sumn y_i(k) = \frac{1}{n}\sumn g_{i}(k)$ for all $k$ (Lemma~\ref{lm:average}). Thus, $y_i(k)$ tracks network-wide average stochastic gradient rather than only agent 
$i$'s local gradient. When $W(k)\equiv W$, DSGT-TV reduces to DSGT~\cite{pu2021distributed}.

For the analysis, we stack the local variables into $\x(k)$, $\y(k)$, and $\g(k)$, yielding the following compact form~\eqref{eq:tvsgd}:
\begin{equation}
\label{eq:tvsgdc}
    \begin{pmatrix}
        \mathbf{x}(k+1) \\
        \alpha\mathbf{y}(k+1)
    \end{pmatrix}
    =\begin{pmatrix}
        W(k) & -W(k)\\
        0 & W(k)
    \end{pmatrix}\begin{pmatrix}
        \mathbf{x}(k) \\
        \alpha\mathbf{y}(k)
    \end{pmatrix}+\alpha\begin{pmatrix}
        0 \\
        \g(k+1)-\g(k)
    \end{pmatrix}.
\end{equation}

We first derive one-step recursions for the network averages and consensus errors, then extend the recursions to a window of iterations from $k_1$ to $k_2$ with $0\leq k_1<k_2 = k_1 + m$. 
We next bound the relevant terms over this window and combine the resulting bounds in a Lyapunov function, which we use in Section~\ref{sec:ana} to establish the main result.

Let $\bar{x}(k):=\frac{1}{n}\sumn x_i(k)$ and $\bar{y}(k):=\frac{1}{n}\sumn y_i(k)$ denote the network averages. 
The following lemma gives their recursions, which follow by induction from $\1^{\T}W(k)=\1^{\T}$ (Assumption~\ref{as:graph}) and the initialization $y_i(0)=g_i(0)$.
\begin{lemma}\label{lm:average}
    Let Assumption~\ref{as:graph} hold. Then
    \begin{equation}
        \label{eq:x_average}
        \begin{aligned}
            \bar{x}(k+1)=&\bar{x}(k)-\frac{\alpha}{n}\sum^{n}_{i=1}g_{i}(k),
        \end{aligned}
    \end{equation}
    \begin{equation*}
            \bar{y}(k)=\frac{1}{n}\sum^{n}_{i=1}g_{i}(k).
    \end{equation*}
\end{lemma}

The next lemma gives the one-step recursions for the consensus errors, which follows from \eqref{eq:tvsgdc}.
\begin{lemma}\label{lm:diff}
    Let Assumption~\ref{as:graph} hold. The consensus errors $P\x(k)=\x(k)- \1\bar{x}(k)^{\T}$ and $P\y(k)=\y(k)-\1\bar{y}(k)^{\T}$ satisfy
    \begin{equation}
        \label{eq:error}
        \begin{aligned}
                P\mathbf{x}(k+1)&=\prt{W(k)-\frac{\mathbf{1}\mathbf{1}^{\T}}{n}}\prt{P\mathbf{x}(k)-\alpha P\mathbf{y}(k)},\\
                P\mathbf{y}(k+1)&=\prt{W(k)-\frac{\mathbf{1}\mathbf{1}^{\T}}{n}}P\mathbf{y}(k)+P\prt{\g(k+1)-\g(k)}.
        \end{aligned}
    \end{equation}
\end{lemma}

Because the communication graph $\mathcal{G}(k)$ may be disconnected, a single mixing step need not contract the consensus error. Since Assumption~\ref{as:graph} guarantees contraction only over windows of $B$ consecutive steps, we extend the recursions in \eqref{eq:error} to a window from $k_1$ to $k_2 = k_1 + m$ for some $m\geq 1$.

\begin{lemma}\label{lm:PX1X2}
    Let Assumption~\ref{as:graph} hold. Then
    \begin{equation}
        \label{eq:x_errork1k2}
        \begin{aligned}
            P\mathbf{x}(k_{2})=\brk{\prod_{t=k_{1}}^{k_{2}-1} W(t) - \frac{\mathbf{1}\mathbf{1}^{\T}}{n}}P\mathbf{x}(k_{1})-\alpha\sum_{t=k_{1}}^{k_{2}-1}\brk{\prod_{j=t}^{k_{2}-1}W(j)-\frac{\mathbf{1}\mathbf{1}^{\T}}{n}}P\mathbf{y}(t),
        \end{aligned}
    \end{equation}
    \begin{equation}
        \label{eq:y_errork1k2}
        P\y(k_2) = \brk{\prod_{t=k_1}^{k_2 - 1} W(t) - \frac{\1\1^{\T}}{n}} P\y(k_1) + \sum_{t=k_1}^{k_2 - 1} \brk{\prod_{j =t + 1}^{k_2 - 1} W(j) -
            \frac{\1\1^{\T}}{n}} P\brk{\g(t+1) - \g(t)}.
    \end{equation}
\end{lemma}

\begin{proof}
    See Appendix \ref{app:proof-1}.
\end{proof}

We next bound the decrease in $f(\bar{x}(k))$ over the window from $k_1$ to $k_2$.
\begin{lemma}\label{lm:average_gradient_norm}
    Let Assumptions~\ref{as:smooth}--\ref{as:graph} hold. Set \(\alpha\leq \min\{ 1/(2mL), 1/(4C_{0})\}\). Then
    \begin{equation}
    \label{eq:descent_f}
        \begin{aligned}
            &\condE{f(\bar{x}(k_{2})) - f^*}{\mathcal{F}(k_{1})}
                \leq \prt{1 + \frac{4\alpha^2m LC_0}{n}}\brk{f(\bar{x}(k_1)) - f^*} - \frac{\alpha m}{2}\norm{\nabla f(\bar{x}(k_1))}^2 + \frac{\alpha^2Lm(\sigma^2 + 2C_0\sigma_f)}{n}\\
            &\quad +  \frac{\alpha L^2}{n}\sum_{k=k_1}^{k_2 - 1} \sum_{i=1}^n\condE{\norm{\bar{x}(k_1) - x_i(k) }^2}{\cF(k_1)}+
                \frac{4\alpha^2L^2C_{0}}{n}\sum_{k=k_1}^{k_2-1} \condE{\norm{\bar{x}(k) - \bar{x}(k_1)}^2}{\cF(k_1)},
        \end{aligned}
    \end{equation}
    where \(\sigma_f:=f^*-\frac1n\sum_{i=1}^n f_i^*\).
\end{lemma}

\begin{proof}
    See Appendix \ref{app:proof-2}.
\end{proof}

The bound \eqref{eq:descent_f} depends on the cumulative displacement of the average iterate within the window. The next lemma bounds this term.

\begin{lemma}\label{lm:barxkx1}
    Let Assumptions~\ref{as:smooth}--\ref{as:graph} hold. Set $\alpha\leq \sqrt{n/(16mLC_0)}$. Then
    \begin{equation}
        \label{eq:xbarxbar1}
        \begin{aligned}
            &\sum_{k=k_1}^{k_2-1}\condE{\norm{\bar{x}(k) - \bar{x}(k_1)}^2}{\cF(k_1)}\leq
                \frac{2\alpha^2m^2(\sigma^2 + 2C_0 \sigma_f)}{n}+ \frac{8\alpha^2 m^2 C_0}{n}\brk{f(\bar{x}(k_1))- f^*}\\
            & \quad+\prt{\frac{8\alpha^2mLC_{0}}{n^2}+\frac{4\alpha^2m^2L^2}{n}}\sum_{k=k_1}^{k_2-1}\sum_{i=1}^n \condE{\norm{x_i(k)-\bar{x}(k_1)}^2}{\cF(k_1)} + \frac{8\alpha^2 m^3}{3}\norm{\nabla f(\bar{x}(k_1))}^2.
        \end{aligned}
    \end{equation}
\end{lemma}
\begin{proof}
    See Appendix \ref{app:proof-3}.
\end{proof}

In light of \eqref{eq:descent_f}, we next bound the cumulative deviation of the local iterates from $\bar{x}(k_1)$ in terms of the consensus and tracking errors.

\begin{lemma}\label{lm:states-error}
    Let Assumptions~\ref{as:smooth}--\ref{as:graph} hold, and set \(\alpha\leq \min\{ 1/(8mL), 1/(8C_{0})\}\). Then
    \begin{equation}
        \begin{aligned}\label{eq:xk1k2_diff}
            &\sum_{k=k_1}^{k_2-1}\sum_{i=1}^n\condE{\norm{x_i(k)-\bar{x}(k_1)}^2}{\cF(k_1)}\leq4m\norm{P\x(k_1)}^2+2\alpha^2m^2
                \sum_{k=k_1}^{k_2-1}\condE{\norm{P\y(k)}^2}{\cF(k_1)}\\
            &\quad+12\alpha^2m^2(\sigma^2 + 2C_0\sigma_f)+48\alpha^2m^2C_0
                \brk{f(\bar{x}(k_1))-f^*}+2\alpha^2m^3n\norm{\nabla f(\bar{x}(k_1))}^2,
        \end{aligned}
    \end{equation}
    and
    \begin{equation}
        \label{eq:xk1k2_diff2}
        \begin{aligned}
                &\sum_{k=k_1}^{k_2}\sum_{i=1}^n\condE{\norm{x_i(k)-\bar{x}(k_1)}^2}{\cF(k_1)}\leq 8m\norm{P\x(k_1)}^2+4\alpha^2m^2
                \sum_{k=k_1}^{k_2-1}\condE{\norm{P\y(k)}^2}{\cF(k_1)}\\
            &\quad+24\alpha^2m^2(\sigma^2 + 2C_0\sigma_f)+96\alpha^2m^2C_0\brk{f(\bar{x}(k_1))-f^*}+6\alpha^2m^3n\norm{\nabla f(\bar{x}(k_1))}^2.
        \end{aligned}
    \end{equation}

\end{lemma}

\begin{proof}
    See Appendix \ref{app:proof-4}.
\end{proof}

The next lemma bounds the consensus error $\condEi{\normi{P\x(k_2)}^2}{\cF(k_1)}$, the tracking error $\condEi{\normi{P\y(k_2)}^2}{\cF(k_1)}$, and the cumulative tracking error $\sum_{k=k_1}^{k_2-1}\condEi{\normi{P\y(k)}^2}{\cF(k_1)}$ over the window. These bounds provide the remaining ingredients for the Lyapunov analysis.
\begin{lemma}\label{lm:PX}
    Let Assumptions~\ref{as:smooth}--\ref{as:graph} hold and $m\geq B$. With \(\alpha\leq 1 / [6\sqrt{10}m^2(L+C_0)]\), we have
    \begin{equation} \label{eq:Pixk2}
        \begin{aligned}
            &\condE{\norm{P\mathbf x(k_2)}^2}{\mathcal F(k_1)}\le(1+C)\delta^{\floor{\frac{m}{B}}}\norm{P\mathbf
                x(k_1)}^2+2(2+C^{-1})\alpha^2m^2\delta^{\floor{\frac{m}{B}}}
                \condE{\norm{P\mathbf y(k_1)}^2}{\mathcal F(k_1)}\\
            &\quad +8\alpha^2m^3n(\sigma^2 + 2C_0\sigma_f)+16\alpha^2m^3nC_0\brk{f(\bar x(k_1))-f^*}\\
            &\quad+ 4\alpha^2m^2 L\brk{2
                C_0+(2+C^{-1})mL}\sum_{k=k_1}^{k_2-1}\sum_{i=1}^n \condE{\norm{x_i(k)-\bar{x}(k_1)}^2}{\cF(k_1)},
        \end{aligned}
    \end{equation}
    and
    \begin{equation}
        \label{eq:Piyk2}
        \begin{aligned}
            \condE{\norm{P\mathbf y(k_2)}^2}{\mathcal F(k_1)}
            & \leq \frac{\delta^{\floor{\frac{m}{B}}}}{c} \condE{\norm{P\mathbf y(k_1)}^2}{\mathcal F(k_1)}+16mn(\sigma^2 + 2C_0\sigma_f)\\
            & \quad +32mnC_0[f(\bar{x}(k_1))- f^*]+\prt{\frac{8m L^2}{1-c}+8LC_{0}} \sum_{k=k_1}^{k_2} \sum_{i=1}^n\condE{\norm{x_i(k)-\bar{x}(k_1)}^2}{\cF(k_1)}.
        \end{aligned}
    \end{equation}
    Here \(c\in(0,1)\) and \(C>0\) are arbitrary constants.
    Moreover,
    \begin{equation}
        \label{eq:sumpyk}
        \begin{aligned}
            &\sum_{k=k_1}^{k_2 - 1} \condE{\norm{P \y(k)}^2}{\cF(k_1)} \leq 6m\condE{\norm{P\y(k_1)}^2}{\mathcal F(k_1)} + 11m^2n(\sigma^2 + 2C_0\sigma_f)\\
            & \quad +22m^2nC_0\brk{f(\bar{x}(k_1))- f^*}+21m^3L\prt{2C_{0}+ L}\norm{P\x(k_1)}^2+11\alpha^2m^5L n (2C_0 + L)\norm{\nabla f(\bar{x}(k_1))}^2.
        \end{aligned}
    \end{equation}

\end{lemma}

\begin{proof}
    See Appendix \ref{app:proof-5}.
\end{proof}

Lemmas~\ref{lm:average_gradient_norm}--\ref{lm:PX} provide coupled bounds on the objective gap, consensus error, and tracking error. We combine these quantities in the Lyapunov function
\begin{equation}
    \label{eq:lya_can}
    \cL(k):= f(\bar{x}(k)) - f^* + \frac{\alpha m^2 L^2 \cC_1}{n(1-\delta)}\norm{P\x(k)}^2 + \frac{\alpha^3 m^4 L^2
        \cC_2}{n(1-\delta)^{3}}\norm{P\y(k)}^2,
\end{equation}
where $\cC_1,\cC_2>0$ are constants specified below. The weights are chosen so that contraction of the consensus and tracking errors over each window dominates the terms coupling them.

\begin{lemma}\label{lm:lyapnov}
    Let Assumptions~\ref{as:smooth}--\ref{as:graph} hold, and let $m\geq B$ and $\alpha\leq(1-\delta)^2/[100m^2(L+C_0)]$. Set $\cC_1=56$, and $\cC_2=832$. Then
    \begin{equation}
        \label{eq:lyap1}
        \begin{aligned}
            \condE{\cL(k_2)}{\cF(k_1)} &\leq \prt{1+\frac{8\alpha^2mLC_0}{n}+\frac{28592\alpha^3m^5L^2C_0}{(1-\delta)^3}}\condE{\cL(k_{1})}{\mathcal F(k_1)}- \frac{\alpha m}{4}\norm{\nabla f(\bar{x}(k_1))}^2\\
            &\quad+\prt{\frac{2\alpha^2mL}{n}+\frac{14716\alpha^3m^5L^2}{(1-\delta)^3}}(\sigma^2+2C_0\sigma_f).
        \end{aligned}
    \end{equation}
\end{lemma}
\begin{proof}
    See Appendix \ref{app:proof-6}.
\end{proof}

\section{Main Results}
\label{sec:ana}
This section establishes the convergence rate of DSGT-TV for smooth nonconvex optimization, measured by the squared gradient norm at the local iterates, averaged over all agents and iterations. We use the finite-window estimates developed in the preceding section. To do so, we partition the $K$ iterations into consecutive blocks of length $m$ and relate the gradient at each iteration to the gradient at the start of its block. 
Specifically,  write $K=mT+Q$, where $T=\lfloor K/m\rfloor$ and $0\leq Q<m$, and let $k_t=tm$ denote the starting iteration of block $t$. With this partition, we have
\begin{equation}
    \label{eq:goal}
    \begin{aligned}
        &\frac{1}{nK}\sum_{k=0}^{K-1}\sumn \E\brk{\norm{\nabla f(x_i(k))}^2} = \frac{1}{nK}\sum_{t=0}^{T-1} \sum_{q=0}^{m-1}\sumn \E\brk{\norm{\nabla
            f(x_i(k_t + q))}^2}\\
        &\quad +\frac{1}{nK}\sum_{q=0}^{Q-1}\sumn \E\brk{\norm{\nabla f(x_i(k_T + q))}^2}\\
        &\leq \frac{1}{nK}\sum_{t=0}^{T} \sum_{q=0}^{m-1}\sumn \E\brk{\norm{\nabla f(x_i(k_t + q))}^2}\\
        &\leq \frac{2m}{nK}\sum_{t=0}^T\sumn \E\brk{\norm{\nabla f (\bar{x}\prti{k_t})}^2} +
            \frac{2L^2}{nK}\sum_{t=0}^T\sum_{q=0}^{m-1}\sumn\E\brk{\norm{\bar{x}(k_t) - x_i(k_t + q)}^2},
    \end{aligned}
\end{equation}
where the first inequality follows from $Q<m$, and the second follows from the $L$-smoothness of $f$. The first term on the right-hand side involves only the gradients at the block-start average $\bar{x}(k_t)$ and is controlled by the Lyapunov descent relation \eqref{eq:lyap1}. The second term captures the deviation of the local iterates from the block-start average $\bar{x}(k_t)$ within each block; the following per-block estimates bound this deviation.

\begin{lemma}\label{lem:block_errors}
    Let Assumptions~\ref{as:smooth}--\ref{as:graph} hold, and let $m\geq B$ and $\alpha\leq(1-\delta)^2/[100m^2(L+C_0)]$. Then, for all $t\geq0$,
    \begin{equation}
        \label{eq:cons_goal}
        \begin{aligned}
            &\sum_{q=0}^{m-1}\sumn\E\brk{\norm{x_i(k_t + q) - \bar{x}(k_t)}^2}\leq5m\E\brk{\norm{P\x(k_t)}^2}+12\alpha^2m^3\E\brk{\norm{P\y(k_t)}^2}\\
            & \quad +34\alpha^2m^4n(\sigma^2+2C_0\sigma_f)+92\alpha^2m^4nC_0\E\brk{f(\bar{x}(k_t))-f^*} +3\alpha^2m^3n\E\brk{\norm{\nabla f(\bar{x}(k_t))}^2},
        \end{aligned}
    \end{equation}
    \begin{equation}
        \label{eq:Pxk2_E}
        \begin{aligned}
            &\E\brk{\norm{P\x(k_{t+1})}^2}\leq\frac{1+\delta}{2}\E\brk{\norm{P\x(k_t)}^2}+\frac{7\alpha^2m^2}{1-\delta}\E\brk{\norm{P\y(k_t)}^2}+9\alpha^2m^3n(\sigma^2+2C_0\sigma_f)\\
            &\quad+17\alpha^2m^3nC_0\E\brk{f(\bar{x}(k_t))-f^*}+\frac{36\alpha^4m^6nL}{1-\delta}\prt{L+\frac{2C_0}{m}}\E\brk{\norm{\nabla f(\bar{x}(k_t))}^2},
        \end{aligned}
    \end{equation}
    and
    \begin{equation}
        \label{eq:Pyk2_E}
        \begin{aligned}
            &\E\brk{\norm{P\y(k_{t+1})}^2}
            \leq\frac{1+\delta}{2}\E\brk{\norm{P\y(k_t)}^2}+17mn(\sigma^2+2C_0\sigma_f)+33mnC_0\E\brk{f(\bar{x}(k_t))-f^*}\\
            &\quad+\frac{168\alpha^2m^4nL}{1-\delta}\prt{L + \frac{C_0}{m}}\E\brk{\norm{\nabla f(\bar{x}(k_t))}^2} + \frac{216m^2L}{1-\delta}\prt{L + \frac{C_0}{m}}\E\brk{\norm{P\x(k_t)}^2}.
        \end{aligned}
    \end{equation}
\end{lemma}
\begin{proof}
    Fix $t\geq0$ and set $k_1=k_t$ and $k_2=k_{t+1}$. Under the same conditions, the proof of Lemma~\ref{lm:lyapnov} (Appendix~\ref{app:proof-6}) establishes the conditional versions of \eqref{eq:cons_goal}--\eqref{eq:Pyk2_E}, namely \eqref{eq:xkxbar_final}, \eqref{eq:Pxk2_norm_final}, and \eqref{eq:Pyk2_norm_final}. Taking the full expectation yields the result.
\end{proof}

Summing the estimates in Lemma~\ref{lem:block_errors} over the blocks bounds the second term in \eqref{eq:goal} by accumulated gradient norms and objective gaps at the block starting points, together with initial-error and noise terms. 
The next lemma bounds the accumulated gradient norms and objective gaps using the approximate descent relation \eqref{eq:lyap1} for the Lyapunov function.

\begin{lemma}\label{lm:gradient-sum}
    Suppose Assumptions~\ref{as:smooth}--\ref{as:graph} hold. Let $\cL$ be defined as in \eqref{eq:lya_can} with $\cC_1=56$ and $\cC_2=832$. Let $K\geq m\geq B$ and
    \begin{equation*}
        \alpha\leq\min\crk{\frac{1}{3(L+C_0)}\sqrt{\frac{n}{K}}, \frac{1-\delta}{50K^{1/3}m^{4/3}(L+C_0)}, \frac{(1-\delta)^2}{100m^2(L+C_0)}}.
    \end{equation*}
    Then
    \begin{equation}
        \label{eq:grad_sum}
        \sum_{t=0}^{T}\E\brk{\norm{\nabla f(\bar x(k_t))}^2}\leq \frac{4\exp(1)}{\alpha m}\E\brk{\cL(0)}+4\exp(1)(T+1)\prt{\frac{2\alpha L}{n}+\frac{14716\alpha^2m^4L^2}{(1-\delta)^3}}(\sigma^2+2C_0\sigma_f),
    \end{equation}
    and, for $0\leq t\leq T+1$,
    \begin{equation}
        \label{eq:cLkt}
        \E\brk{\cL(k_t)}\leq \exp(1)\brk{\E\brk{\cL(0)}+(T+1)\prt{\frac{2\alpha^2mL}{n}+\frac{14716\alpha^3m^5L^2}{(1-\delta)^3}}(\sigma^2+2C_0\sigma_f)},
    \end{equation}
    where
    \begin{align*}
        \E\brk{\cL(0)}= f(\bar{x}(0)) - f^* + \frac{56\alpha m^2 L^2}{n(1-\delta)}\norm{P\x(0)}^2 + \frac{832\alpha^3 m^4 L^2 }{n(1-\delta)^3}\E\brk{\norm{P\y(0)}^2}.
    \end{align*}
\end{lemma}
\begin{proof}
    See Appendix \ref{app:proof-8}.
\end{proof}

Combining \eqref{eq:goal} with Lemmas~\ref{lem:block_errors} and~\ref{lm:gradient-sum} yields the main result.

\begin{theorem}\label{thm:gt-tv}
    Let Assumptions~\ref{as:smooth}--\ref{as:graph} hold. Denote $\Delta_f := f(\bar{x}(0)) - f^*$. Let $K\geq B$ and
    \begin{align*}
        \alpha\leq\min\crk{\frac{1}{3(L+C_0)}\sqrt{\frac{n}{K}}, \frac{1-\delta}{50K^{1/3}B^{4/3}(L+C_0)}, \frac{(1-\delta)^2}{100B^2(L+C_0)}}.
    \end{align*}
    Then
   \begin{equation}
    \label{eq:gt-tv}
    \begin{aligned}
        &\frac{1}{nK}\sum_{k=0}^{K-1}\sumn \E\brk{\norm{\nabla f(x_i(k))}^2}
        \leq\frac{13\exp(1)\Delta_f}{\alpha K}+\frac{7C_0\Delta_f}{K} + \frac{52\exp(1)\alpha L (\sigma^2 + 2C_0 \sigma_f)}{n}\\
        &\quad  +\frac{(382616\exp(1)+87857)\alpha^2B^4L^2 (\sigma^2+2C_0\sigma_f)}{(1-\delta)^3} +\frac{2076B^2L(L+C_0)}{(1-\delta)nK}\norm{P\x(0)}^2\\
        &\quad +\frac{62042\alpha^2B^4L^2}{(1-\delta)^3nK}\sumn\norm{\nabla f_i(\bar x(0))}^2.
    \end{aligned}
\end{equation}
In particular, taking
\begin{equation*}
    \alpha=\brk{2\sqrt{\frac{LK(\sigma^2+2C_0\sigma_f)}{n\Delta_f}}+(L+C_0)\prt{3\sqrt{\frac{K}{n}}+\frac{50K^{1/3}B^{4/3}}{1-\delta}+\frac{100B^2}{(1-\delta)^2}}}^{-1},
\end{equation*}
we obtain
\begin{equation}
    \label{eq:order}
    \begin{aligned}
        &\frac{1}{nK}\sum_{k=0}^{K-1}\sum_{i=1}^n \E\brk{\norm{\nabla f(x_i(k))}^2}=\mathcal O\Bigg( \frac{\sqrt{L\Delta_f(\sigma^2+C_0\sigma_f)}+(L+C_0)\Delta_f}{\sqrt{nK}}\\
        &\quad+\frac{B^{4/3}\brk{(L+C_0)\Delta_f+\sigma^2+C_0\sigma_f}}{(1-\delta)K^{2/3}} +\frac{B^2(L+C_0)\Delta_f}{(1-\delta)^2K}\\
        &\quad+\frac{B^2L(L+C_0)\norm{P\x(0)}^2}{(1-\delta)nK}+\frac{B^{4/3}\sum_{i=1}^n\normi{\nabla f_i(\bar{x}(0))}^2}{(1-\delta)nK^{5/3}}\Bigg).
    \end{aligned}
\end{equation}
\end{theorem}

\begin{proof}
    See Appendix \ref{app:proof-9}.
\end{proof}
\begin{remark}
The leading term 
\begin{align*}
    \order{\frac{\sqrt{L\Delta_f(\sigma^2+C_0\sigma_f)}+(L+C_0)\Delta_f}{\sqrt{nK}}}
\end{align*}
in \eqref{eq:order} is independent of the network and matches the convergence rate of centralized SGD with $n$ agents. Thus, DSGT-TV achieves linear speedup. Data heterogeneity affects the rate only through the term $C_0\sigma_f$ arising from the ABC condition.

The network parameters $B$ and $1-\delta$ appear only in the higher-order terms of \eqref{eq:order}. Thus slower mixing, due to longer contraction windows or weaker network connectivity, increases the number of iterations required for the leading term to dominate, but does not affect the linear speedup.
\end{remark}

\section{Numerical Experiments}\label{sec:res}
\begin{figure}[htbp]
    \centering
    \begin{subfigure}{0.24\textwidth}
        \centering
        \includegraphics[width=\linewidth]{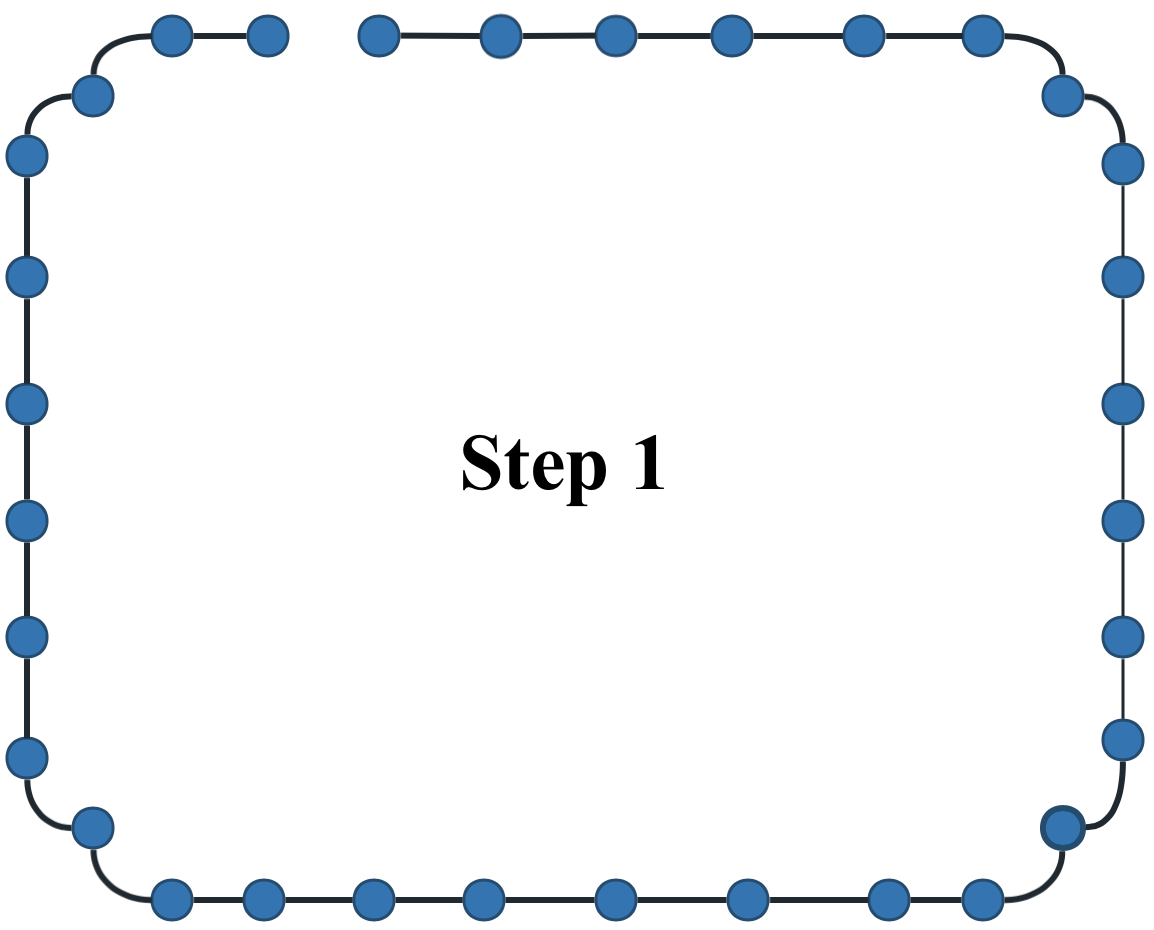}
        \caption{Step 1}
        \label{fig:sub1}
    \end{subfigure}
    \hfill
    \begin{subfigure}{0.24\textwidth}
        \centering
        \includegraphics[width=\linewidth]{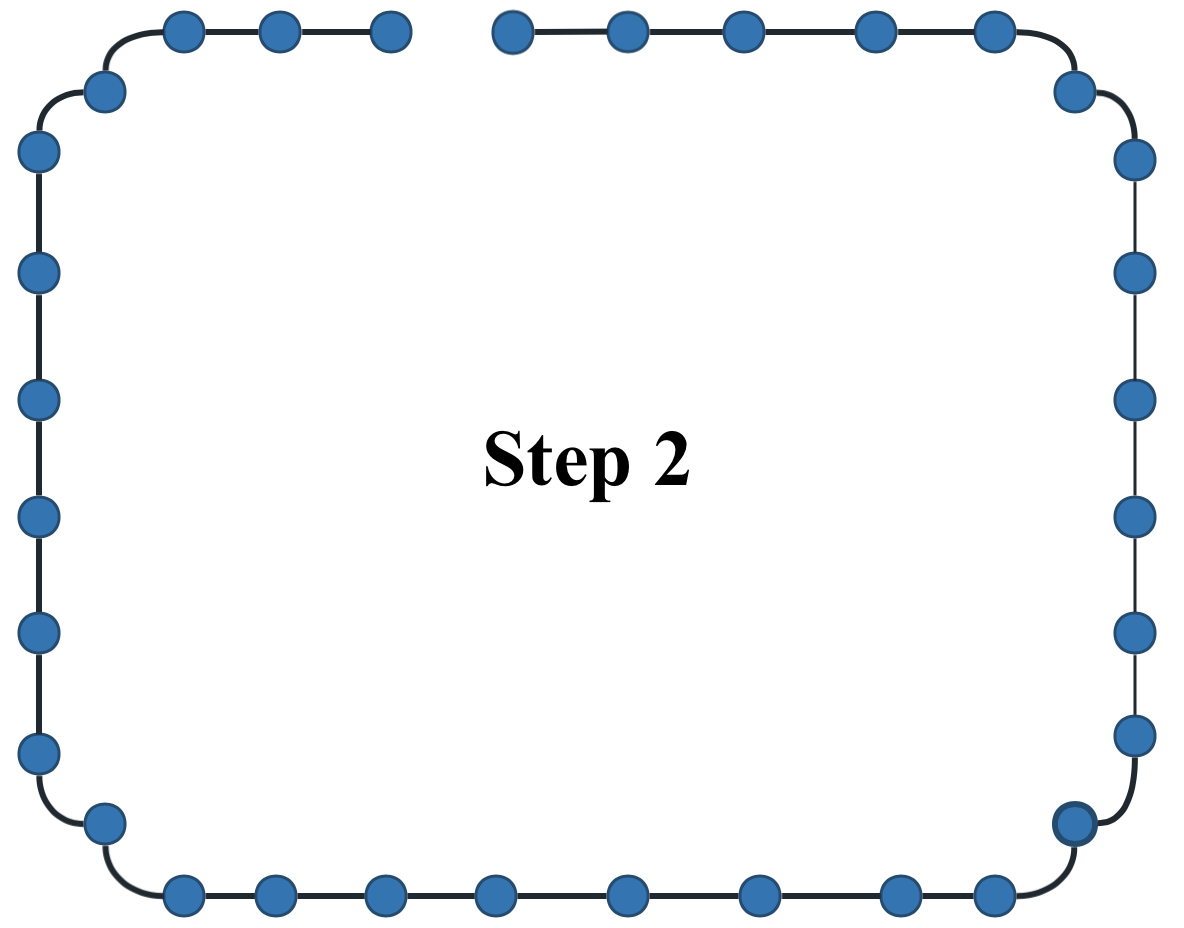}
        \caption{Step 2}
        \label{fig:sub2}
    \end{subfigure}
    \hfill
    \begin{subfigure}{0.24\textwidth}
        \centering
        \includegraphics[width=\linewidth]{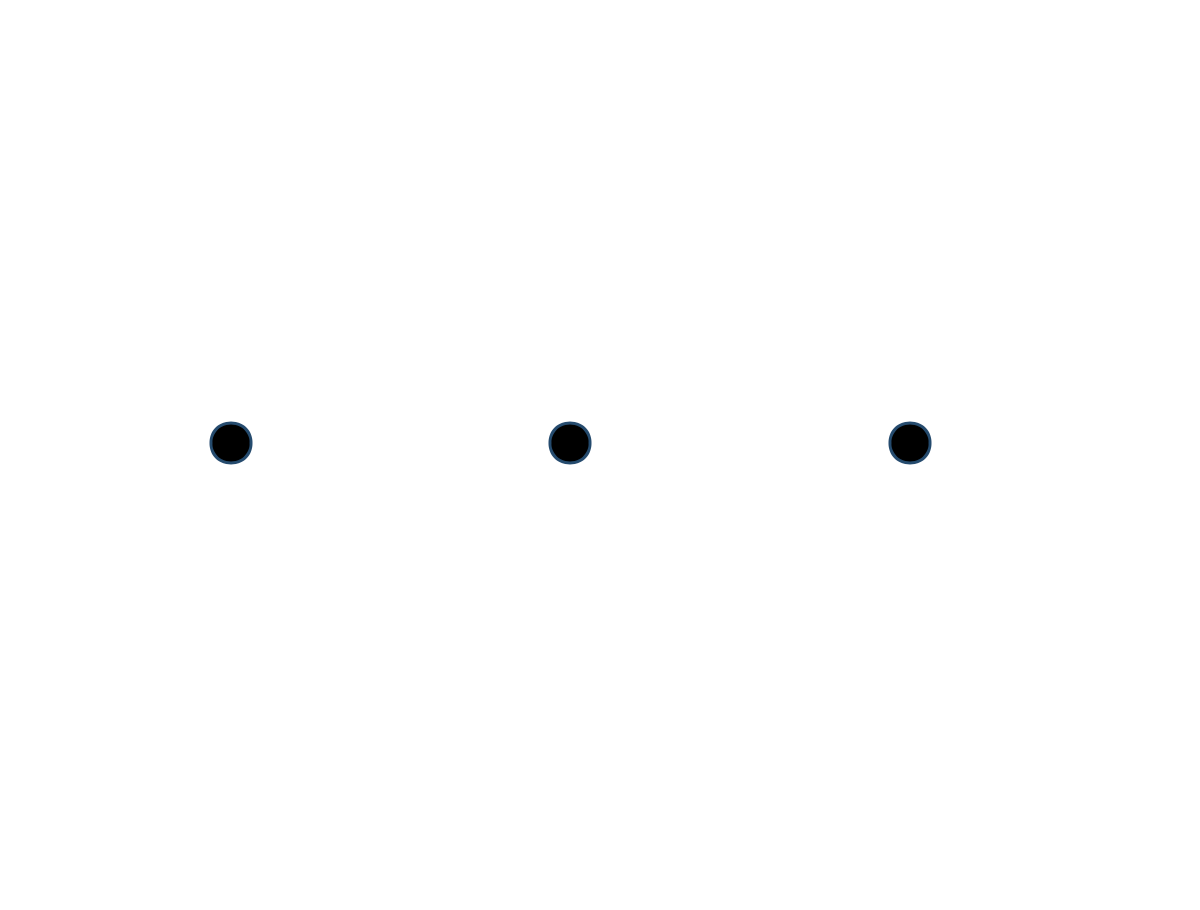}
        \caption{Step 3-Step 31}
        \label{fig:sub3}
    \end{subfigure}
    \hfill
    \begin{subfigure}{0.24\textwidth}
        \centering
        \includegraphics[width=\linewidth]{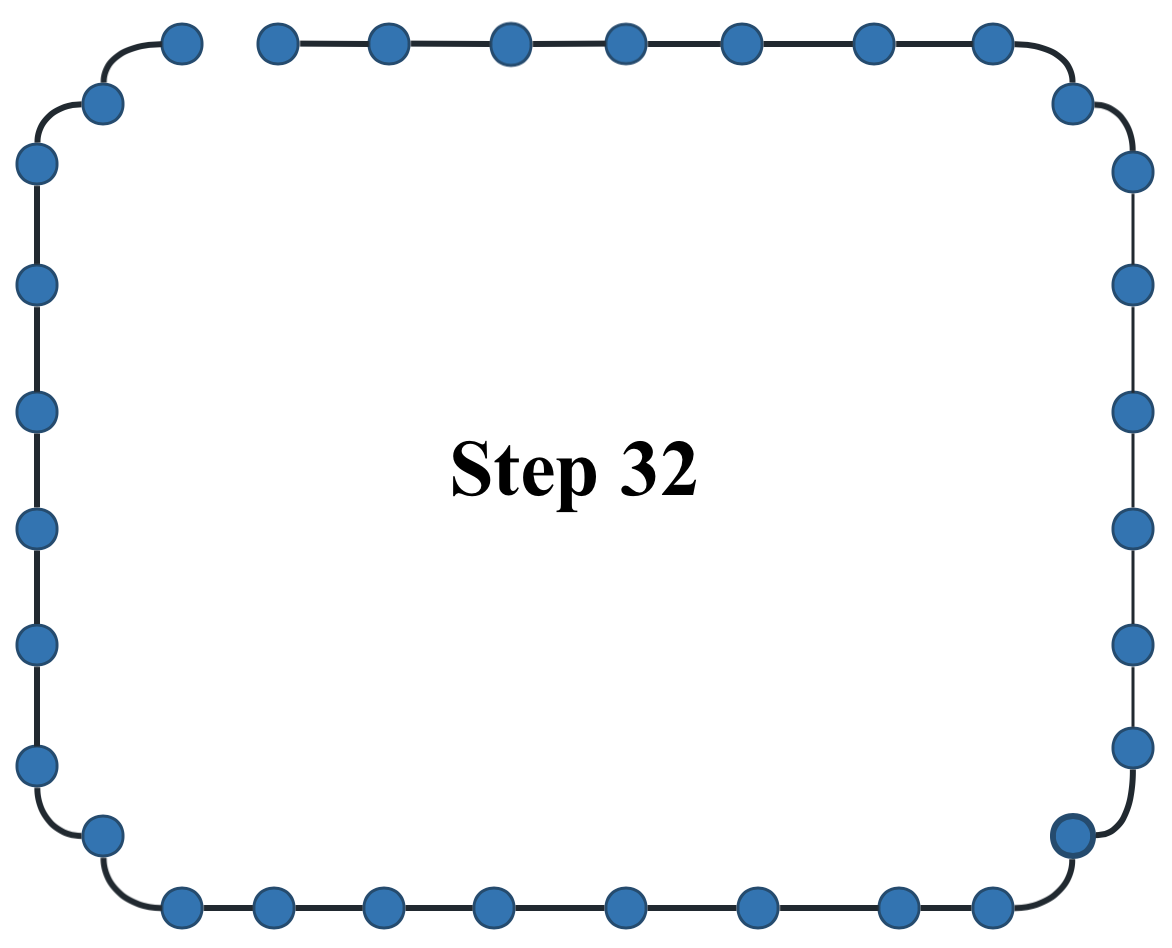}
        \caption{Step 32}
        \label{fig:sub4}
    \end{subfigure}
    \caption{Time-varying line topology with 32 agents.}
    \label{fig:all_eight}
\end{figure}

\begin{figure}[htbp]
    \centering
    \begin{subfigure}[b]{0.3\textwidth}
        \centering
        \includegraphics[width=\linewidth]{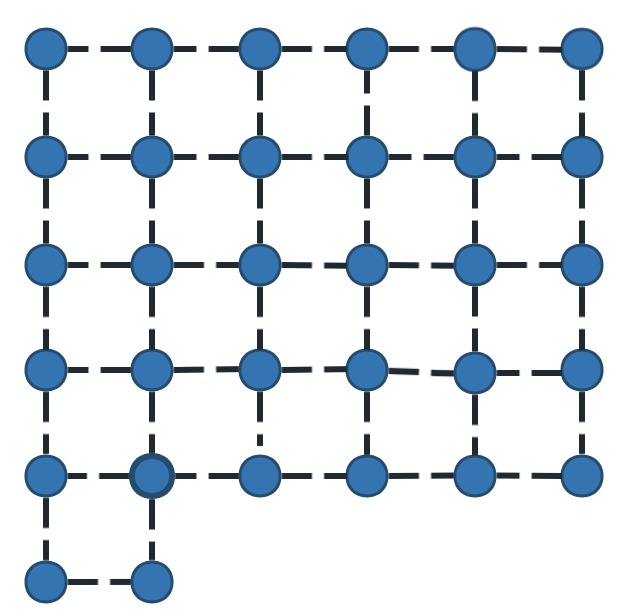}
        \caption{Union graph}
        \label{fig:grid_u}
    \end{subfigure}
    \begin{subfigure}[b]{0.3\textwidth}
        \centering
        \includegraphics[width=\linewidth]{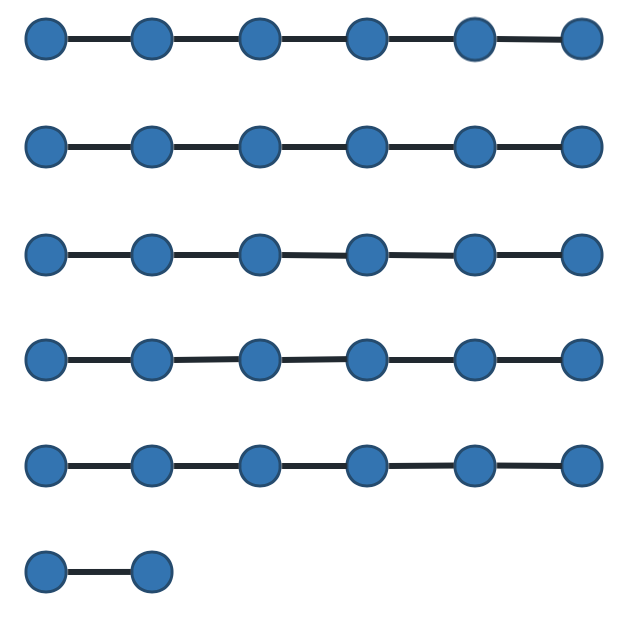}
        \caption{Even rounds ($k=2t$)}
        \label{fig:grid_h}
    \end{subfigure}
    \begin{subfigure}[b]{0.3\textwidth}
        \centering
        \includegraphics[width=\linewidth]{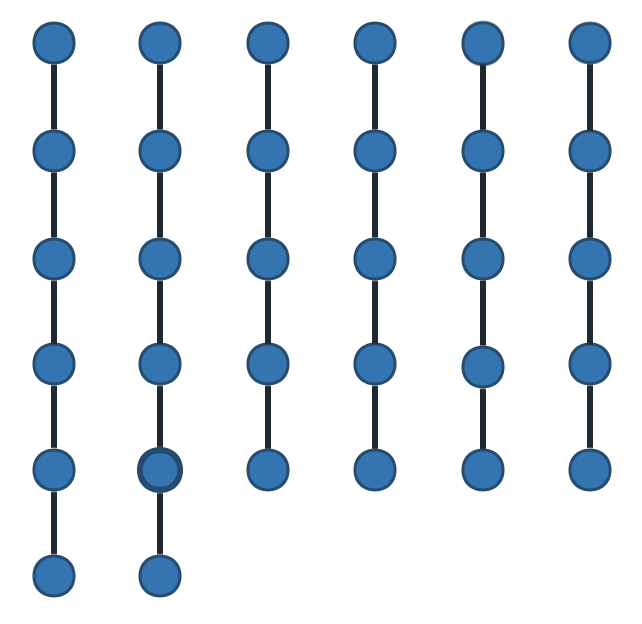}
        \caption{Odd rounds ($k=2t+1$)}
        \label{fig:grid_v}
    \end{subfigure}
    \caption{Time-varying grid topology with 32 agents.}
    \label{fig:grid}
\end{figure}

\begin{figure}[htbp]
    \centering
    \begin{subfigure}[b]{0.4\textwidth}
        \centering
        \includegraphics[width=\linewidth]{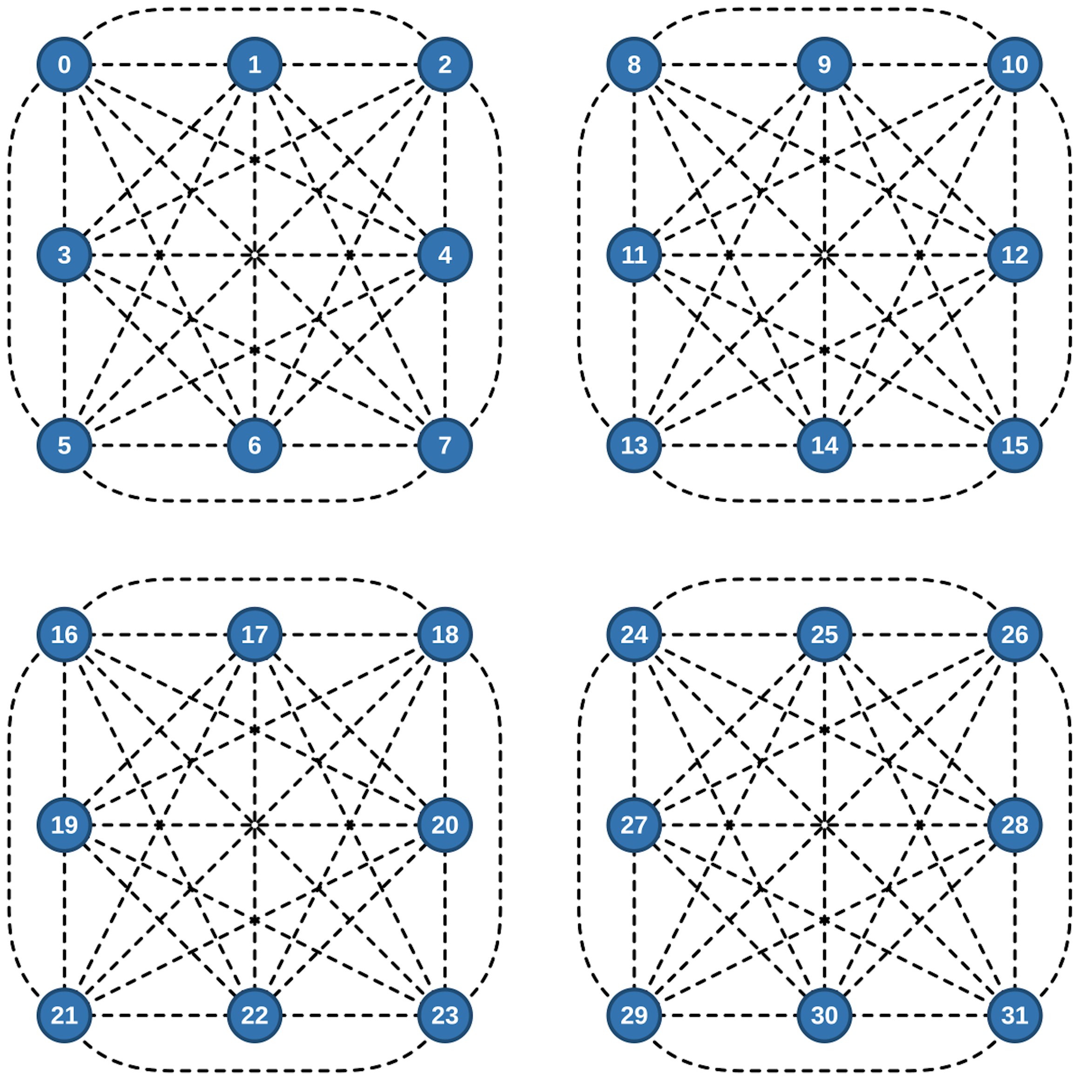}
        \caption{Even rounds ($k=2t$)}
        \label{fig:alternating1}
    \end{subfigure}
    \hfill
    \begin{subfigure}[b]{0.4\textwidth}
        \centering
        \includegraphics[width=\linewidth]{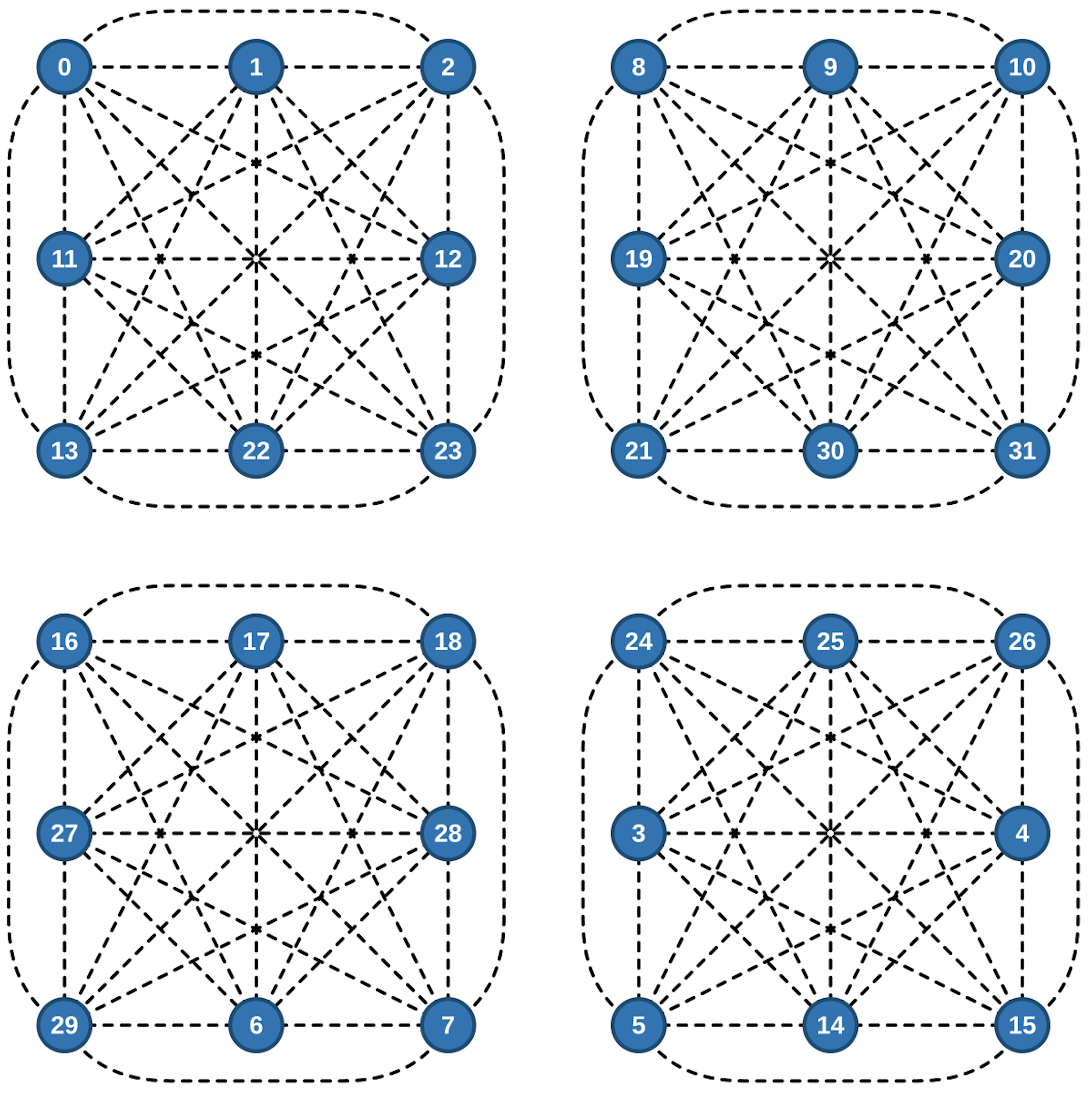}
        \caption{Odd rounds ($k=2t+1$)}
        \label{fig:alternating2}
    \end{subfigure}
    \caption{Alternating group topology with random link failures with 32 agents.}
    \label{fig:alternating}
\end{figure}

In this section, we evaluate DSGT-TV over three time-varying communication topologies with $n=32$ agents. In each
experimental setting, all compared algorithms are run for $K=50{,}000$ communication rounds using the same constant stepsize, and the results are averaged over three independent runs. The three topologies are described below and illustrated in Figures~\ref{fig:all_eight}--\ref{fig:alternating}, where solid lines represent active communication links and dashed lines represent links that may be inactive at a given iteration.

\begin{itemize}
    \item Time-varying line topology
    (Figure~\ref{fig:all_eight}).
    At each iteration, one edge is omitted from a ring, with the omitted edge shifting cyclically around the ring. The resulting line graph is connected at every iteration, satisfying $B$-connectivity with $B=1$.

    \item Time-varying grid topology
    (Figure~\ref{fig:grid}).
    Horizontal and vertical edges of the grid are activated alternately. While each individual graph is disconnected, the union over any $B=2$ consecutive iterations (Figure~\ref{fig:grid_u}) is connected, satisfying $B$-connectivity with $B=2$.

    \item Alternating group topology with random link failures
    (Figure~\ref{fig:alternating}).
    The agents alternate between two partitions into four groups of eight. At even iterations, the agents are divided in index order into four groups $V_1,\dots,V_4$. At odd iterations, the $r$-th group consists of the first three agents of $V_r$, the middle three of $V_{r+1}$, and the last two of $V_{r+2}$, where $V_5=V_1$ and $V_6=V_2$. All pairs of agents within each group are linked, and each link fails independently with probability $q=0.1$ across links and iterations. While deterministic $B$-connectivity cannot be guaranteed for any finite $B$, this topology mixes in expectation over any $B=2$ consecutive iterations, satisfying expected $B$-contraction with $B=2$, as in Remark~\ref{rem:fspda}\ref{rem:fspda:f}.
\end{itemize}

In the following experiments, DSGT-TV~\eqref{eq:tvsgd}, DSGD~\cite{koloskova2020unified}, and FSPDA-SA~\cite{yaustochastic} use the same communication graph at each iteration. DSGT-TV and DSGD construct their mixing matrices using the Metropolis rule, while FSPDA-SA employs the corresponding unweighted graph Laplacian.

\subsection{Nonconvex Logistic Regression}\label{subsec:LR}

We consider logistic regression with a nonconvex regularizer for two binary classification tasks: airplanes versus trucks in CIFAR-10~\cite{krizhevsky2009learning} and digits $0$ versus $1$ in MNIST~\cite{mnist}. The problem is
\begin{equation}
    \label{eq:regression}
    \min_{x \in \mathbb{R}^p} f(x) = \frac{1}{n} \sum_{i=1}^n f_i(x), \quad f_i(x) := \frac{1}{|S_i|} \sum_{(u_j,v_j) \in S_i} \log[1 + \exp(-x^\T u_j v_j)] +
        \frac{\omega}{2} \sum_{q=1}^p \frac{[x]_q^2}{1 + [x]_q^2}.
\end{equation}
Here, $u_j \in \mathbb{R}^p$ is an input image, $v_j \in \crki{-1,1}$ is its label, and $\omega=0.05$. Each agent has a distinct local dataset \(S_i = \{(u_j, v_j)\}\) selected from the full dataset \(S\). To consider the data heterogeneous setting, we sort the samples by label before assigning them to the agents. 

We compare all three algorithms over the three time-varying topologies on both datasets. For each topology, they use the same constant stepsize. Specifically, we set $\alpha=0.001$ for the time-varying line and grid topologies (Figures~\ref{fig:all_eight}--\ref{fig:grid}) and $\alpha=0.003$ for the alternating group topology with random link failures (Figure~\ref{fig:alternating}). For FSPDA-SA, we set $\beta=1$ and $\eta=10^{-4}$ across all settings, and set $\gamma$ to $1/3$, $1/5$, and $1/8$ for the line, grid, and alternating group topologies, respectively, according to their neighbor sets~\cite{yaustochastic}.

\begin{figure}[htbp]
    \centering
    \begin{subfigure}{0.4\textwidth}
        \centering
        \includegraphics[width=\linewidth]{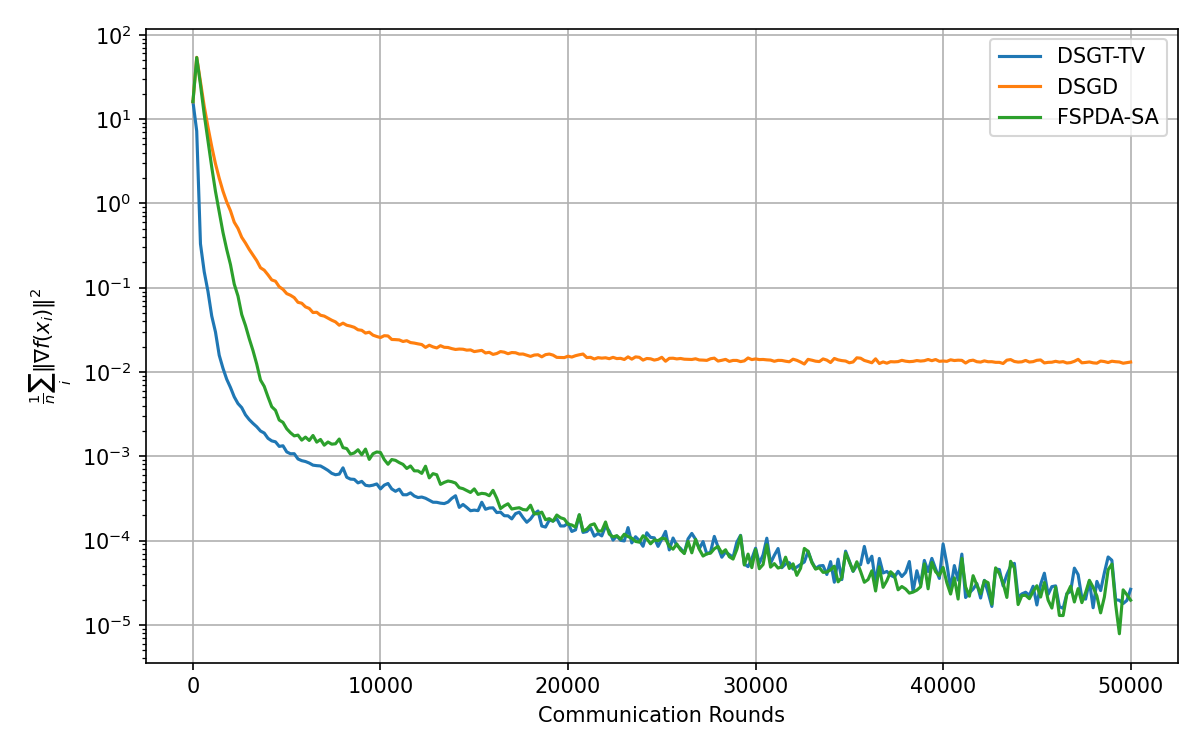}
        \caption{MNIST, time-varying line}
        \label{fig:stationarity_mnist_line}
    \end{subfigure}
    \begin{subfigure}{0.4\textwidth}
        \centering
        \includegraphics[width=\linewidth]{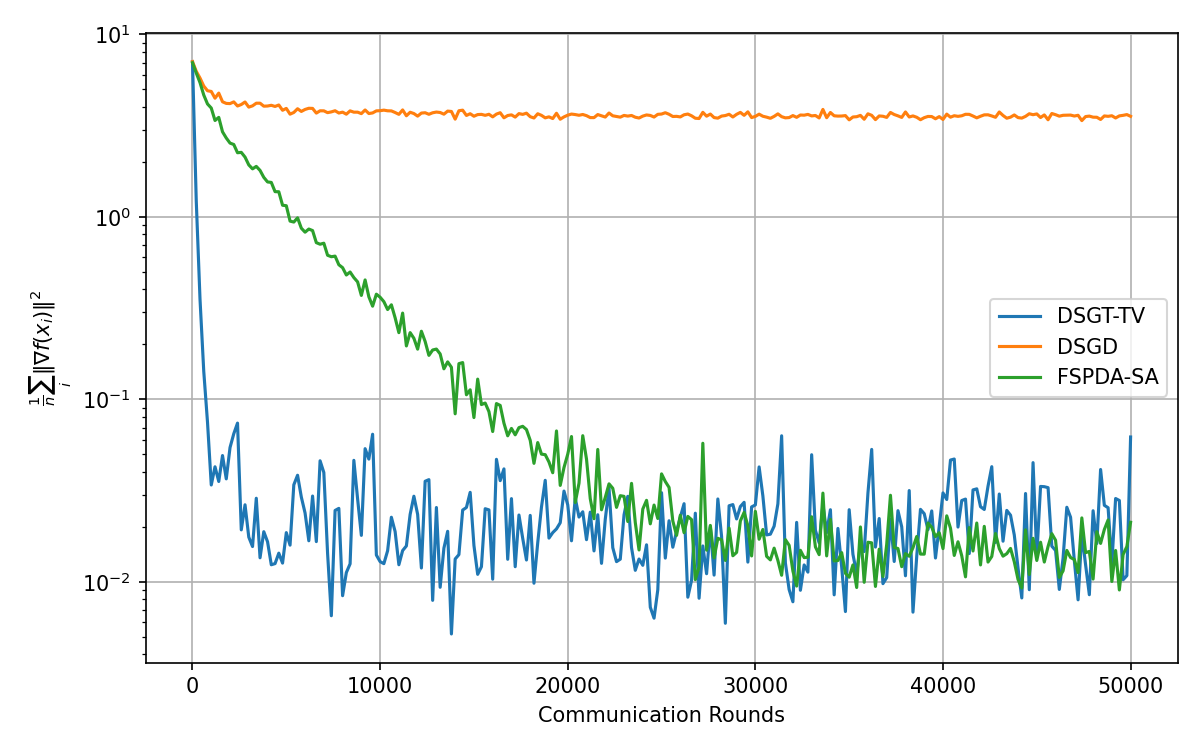}
        \caption{CIFAR-10, time-varying line}
        \label{fig:stationarity_cifar_line}
    \end{subfigure}
    \begin{subfigure}{0.4\textwidth}
        \centering
        \includegraphics[width=\linewidth]{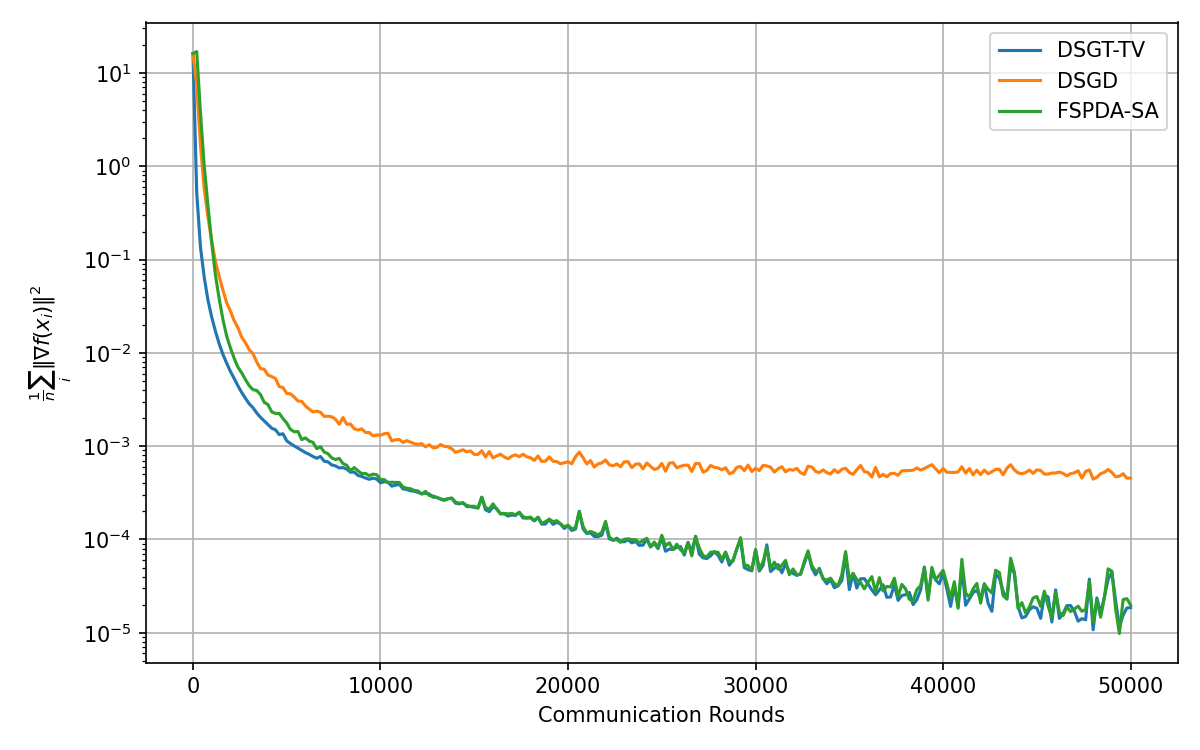}
        \caption{MNIST, time-varying grid}
        \label{fig:stationarity_mnist_grid}
    \end{subfigure}
        \begin{subfigure}{0.4\textwidth}
        \centering
        \includegraphics[width=\linewidth]{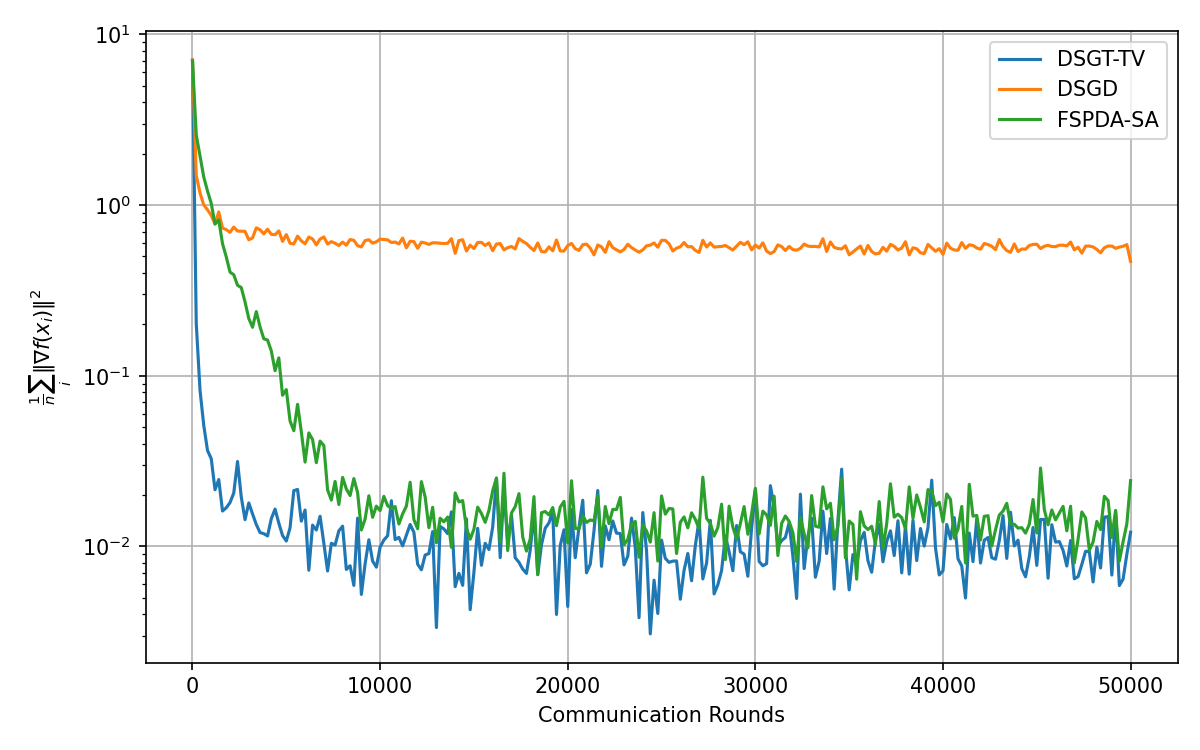}
        \caption{CIFAR-10, time-varying grid}
        \label{fig:stationarity_cifar_grid}
    \end{subfigure}
        \begin{subfigure}{0.4\textwidth}
        \centering
        \includegraphics[width=\linewidth]{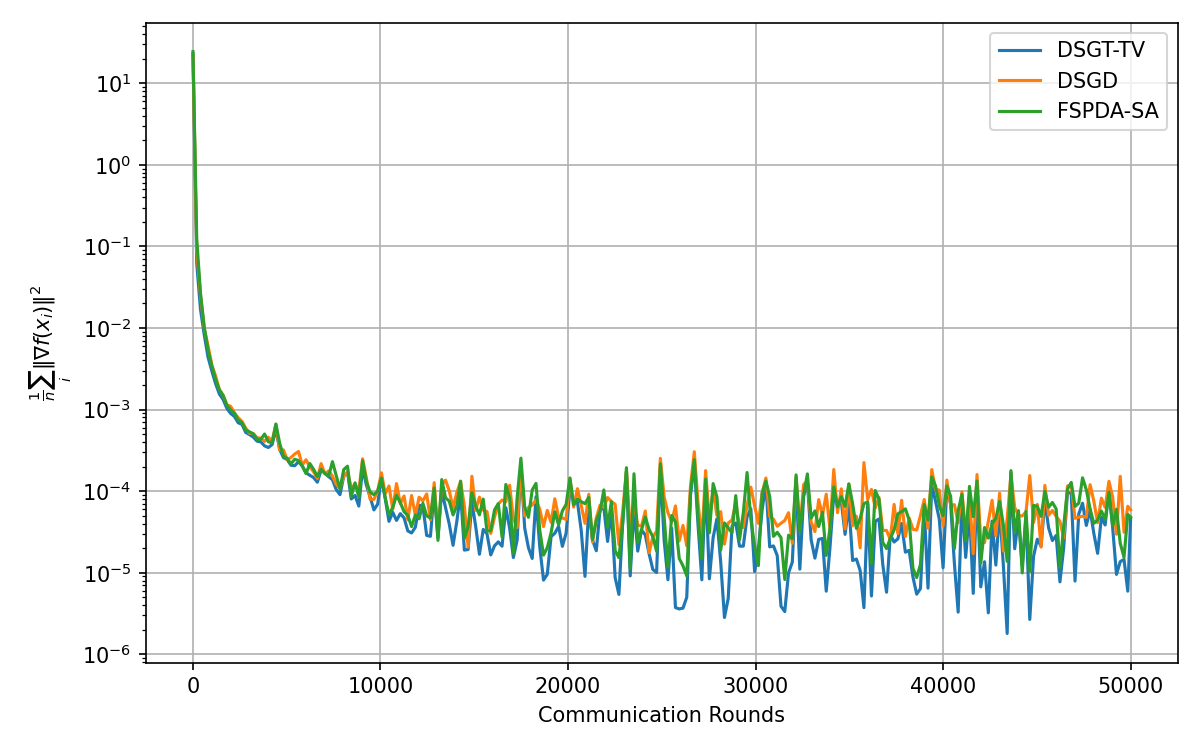}
        \caption{MNIST, alternating group with random failures}
        \label{fig:stationarity_mnist_alt}
    \end{subfigure}
    \begin{subfigure}{0.4\textwidth}
        \centering
        \includegraphics[width=\linewidth]{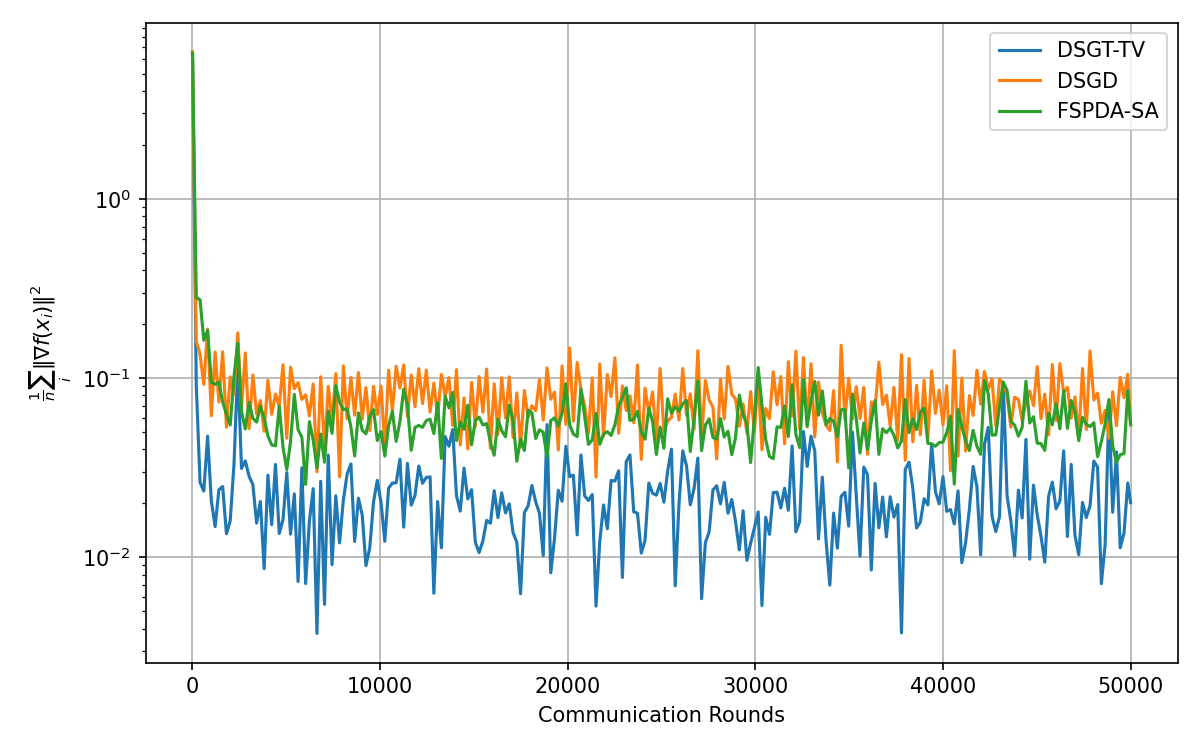}
        \caption{CIFAR-10, alternating group with random failures}
        \label{fig:stationarity_cifar_alt}
    \end{subfigure}
    \caption{Stationarity comparison of DSGT-TV~\eqref{eq:tvsgd}, DSGD~\cite{koloskova2020unified}, and FSPDA-SA~\cite{yaustochastic} on the nonconvex logistic regression problem~\eqref{eq:regression}, using MNIST and CIFAR-10 over three time-varying topologies. All algorithms use the same constant stepsize within each experimental setting. Stationarity is measured by $\frac{1}{n}\sum_{i=1}^{n}\|\nabla f(x_i(k))\|^2$.}
    \label{fig:lr}
\end{figure}

On MNIST, DSGT-TV and FSPDA-SA achieve comparable stationarity levels as the number of communication rounds increases, both outperforming DSGD (Figures~\ref{fig:stationarity_mnist_line} and~\ref{fig:stationarity_mnist_grid}).
Under the alternating topology with random link failures, Figure~\ref{fig:stationarity_mnist_alt} shows that all three algorithms exhibit similar convergence behavior initially, while DSGT-TV generally attains a smaller stationarity measure in the later stages of training.

On CIFAR-10, the advantage of DSGT-TV is more pronounced. As shown in Figure~\ref{fig:stationarity_cifar_line}, DSGT-TV reduces the stationarity measure below $10^{-1}$ within approximately $1{,}000$ communication rounds, whereas FSPDA-SA requires approximately $15{,}000$ communication rounds to reach a comparable level. DSGD remains at a substantially higher stationarity level. A similar trend is observed under the time-varying grid topology (Figure~\ref{fig:stationarity_cifar_grid}), where DSGT-TV converges faster initially than FSPDA-SA and achieves a lower stationarity level later in training. Under the alternating group topology with random link failures (Figure~\ref{fig:stationarity_cifar_alt}), DSGT-TV maintains a lower stationarity level than both DSGD and FSPDA-SA. This illustrates its effectiveness under expected $B$-contraction when deterministic $B$-contraction is not guaranteed.

\subsection{Neural Network}

\begin{figure}[htbp]
    \centering
    \begin{subfigure}{0.4\textwidth}
        \centering
        \includegraphics[width=\linewidth]{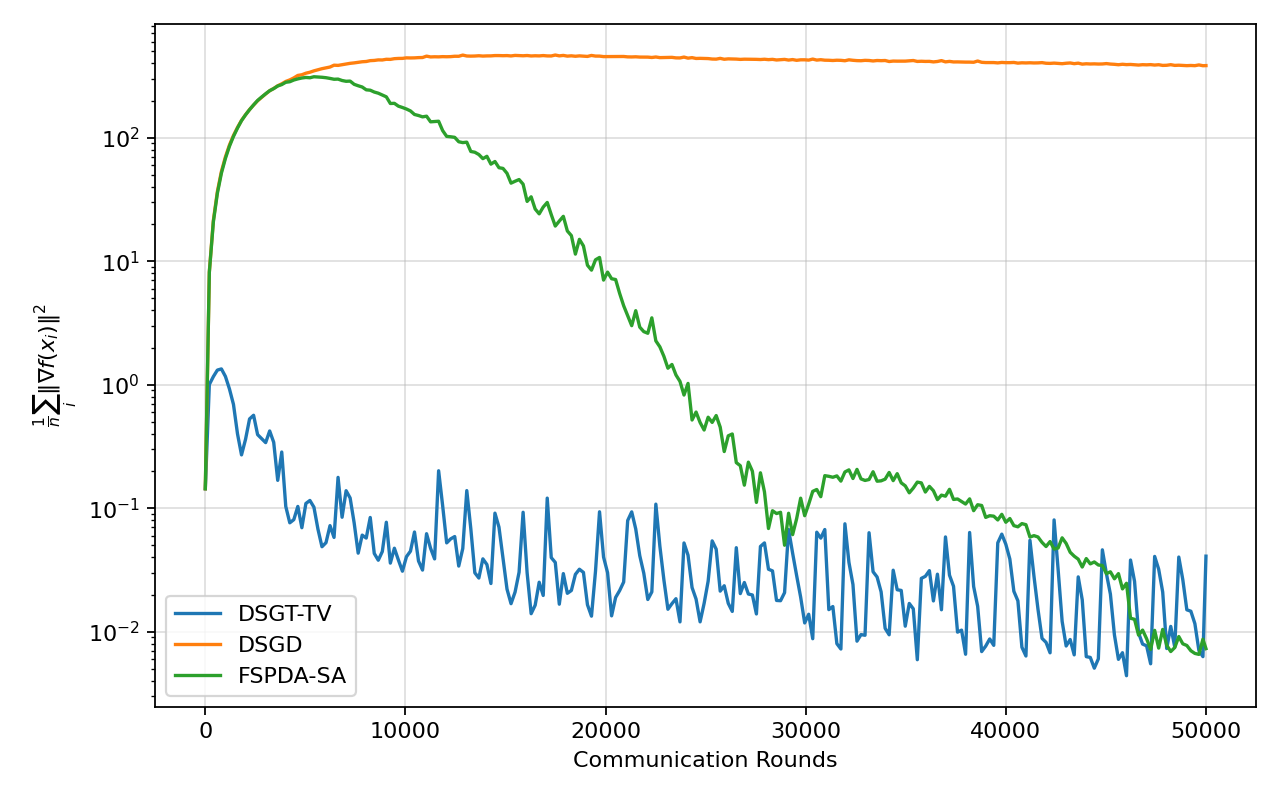}
        \caption{MNIST, time-varying line}
        \label{fig:stationarity_mnist_line_cnn}
    \end{subfigure}
        \begin{subfigure}{0.4\textwidth}
        \centering
        \includegraphics[width=\linewidth]{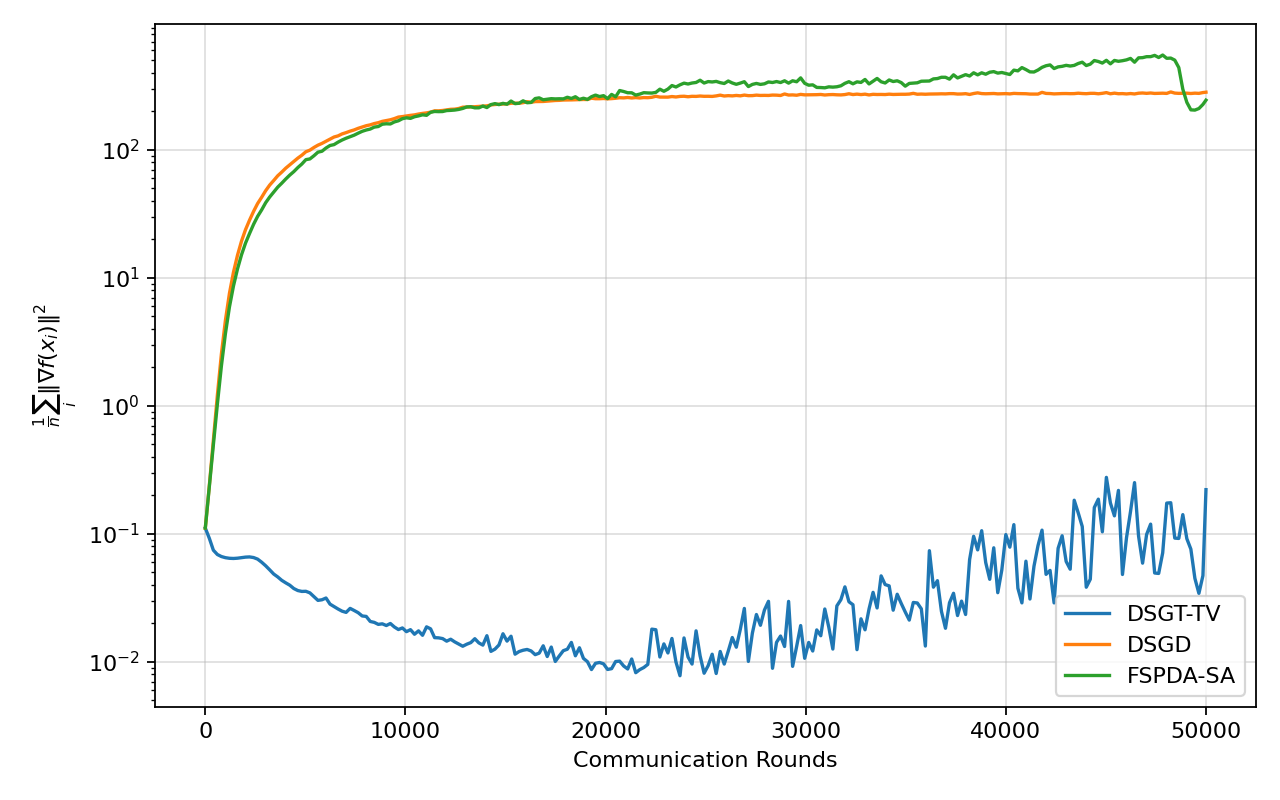}
        \caption{CIFAR-10, time-varying line}
        \label{fig:stationarity_cifar_line_cnn}
    \end{subfigure}
    \begin{subfigure}{0.4\textwidth}
        \centering
        \includegraphics[width=\linewidth]{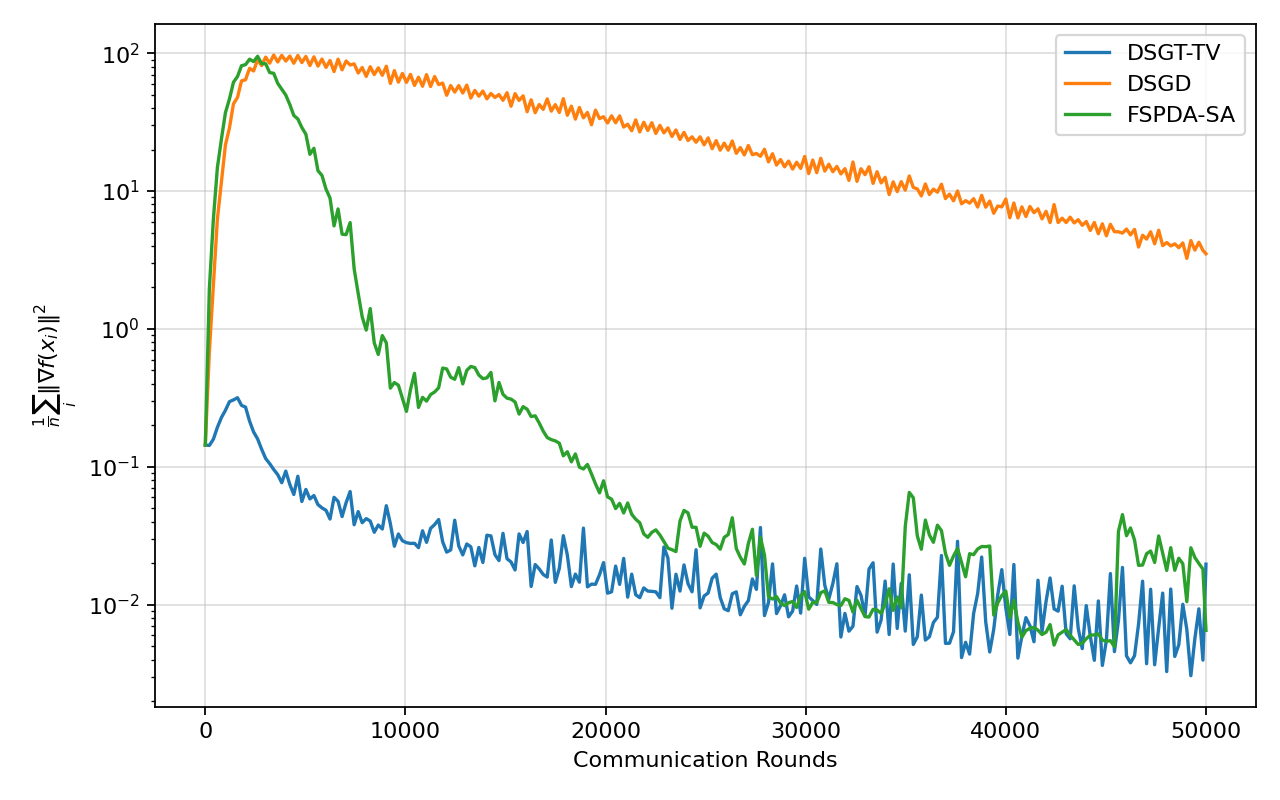}
        \caption{MNIST, time-varying grid}
        \label{fig:stationarity_mnist_grid_cnn}
    \end{subfigure}
            \begin{subfigure}{0.4\textwidth}
        \centering
        \includegraphics[width=\linewidth]{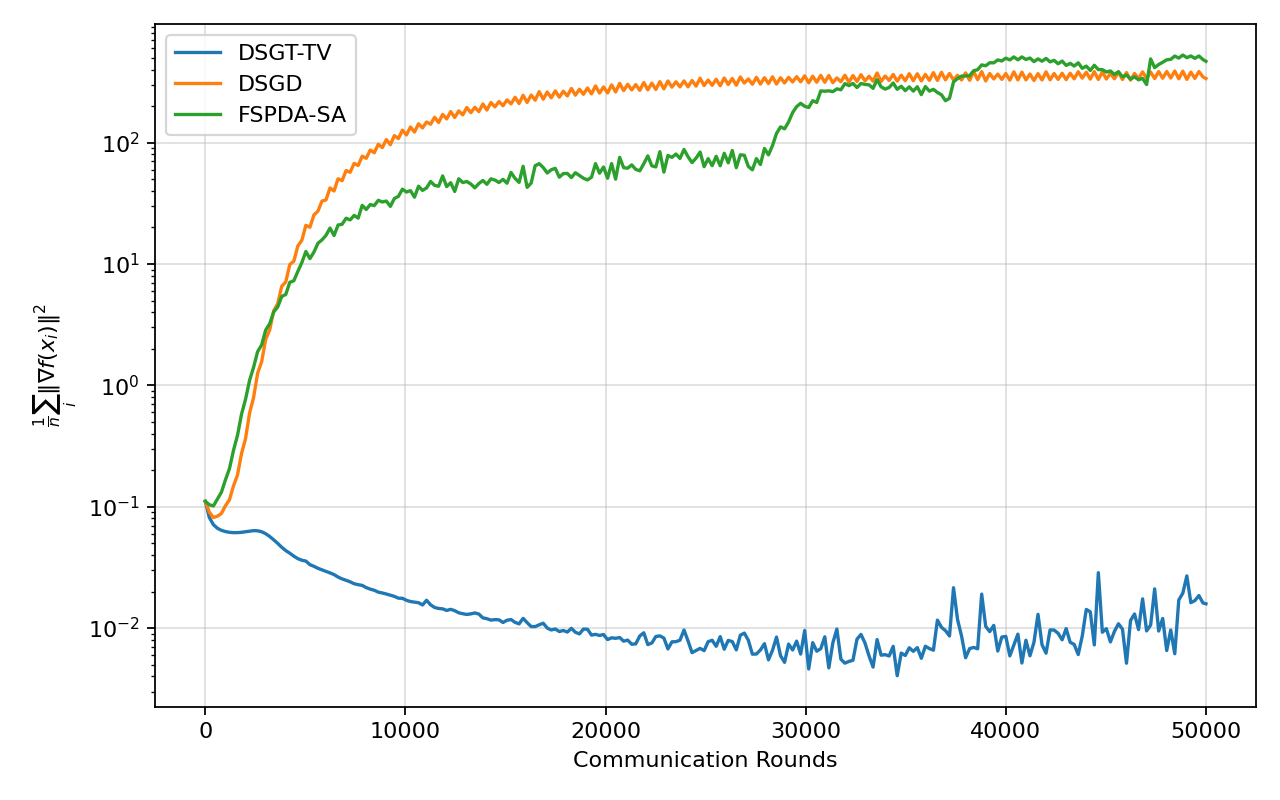}
        \caption{CIFAR-10, time-varying grid}
        \label{fig:stationarity_cifar_grid_cnn}
    \end{subfigure}
        \begin{subfigure}{0.4\textwidth}
        \centering
        \includegraphics[width=\linewidth]{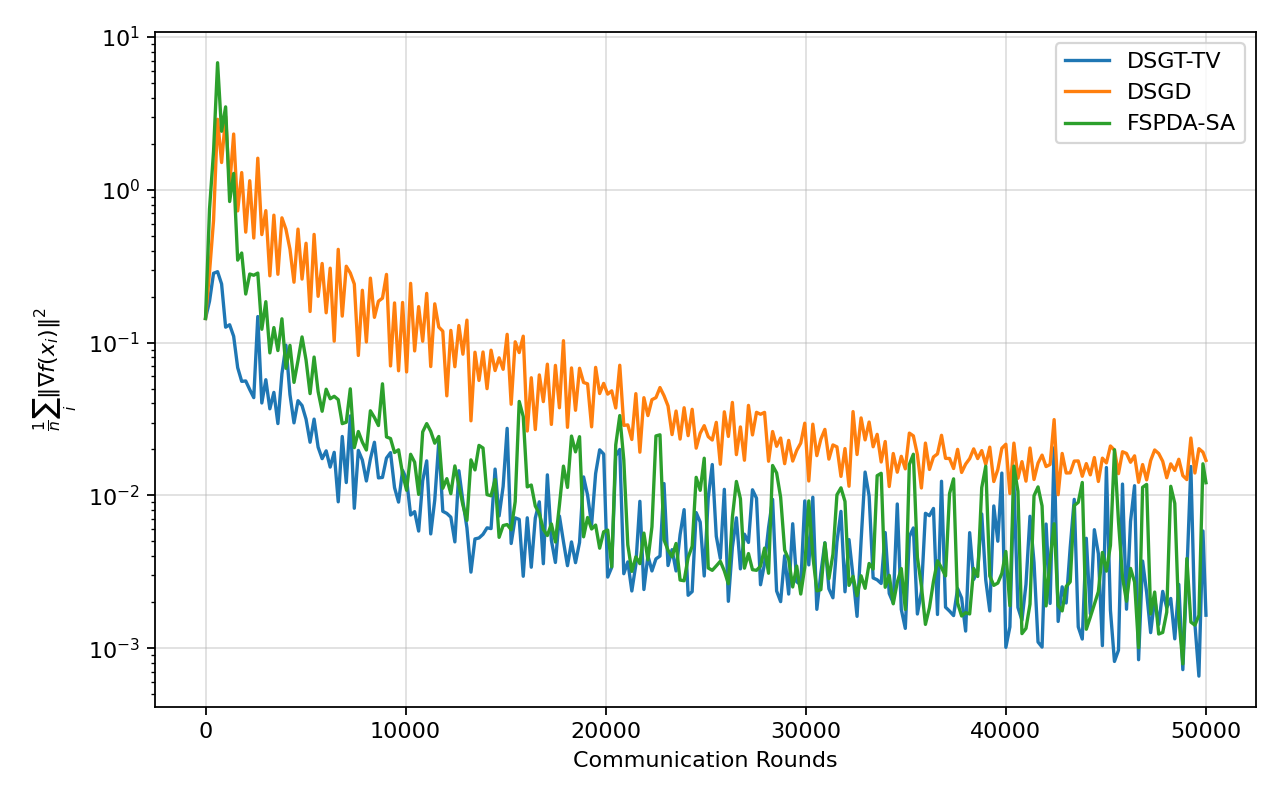}
        \caption{MNIST, alternating group with random failures}
        \label{fig:stationarity_mnist_alt_cnn}
    \end{subfigure}
    \begin{subfigure}{0.4\textwidth}
        \centering
        \includegraphics[width=\linewidth]{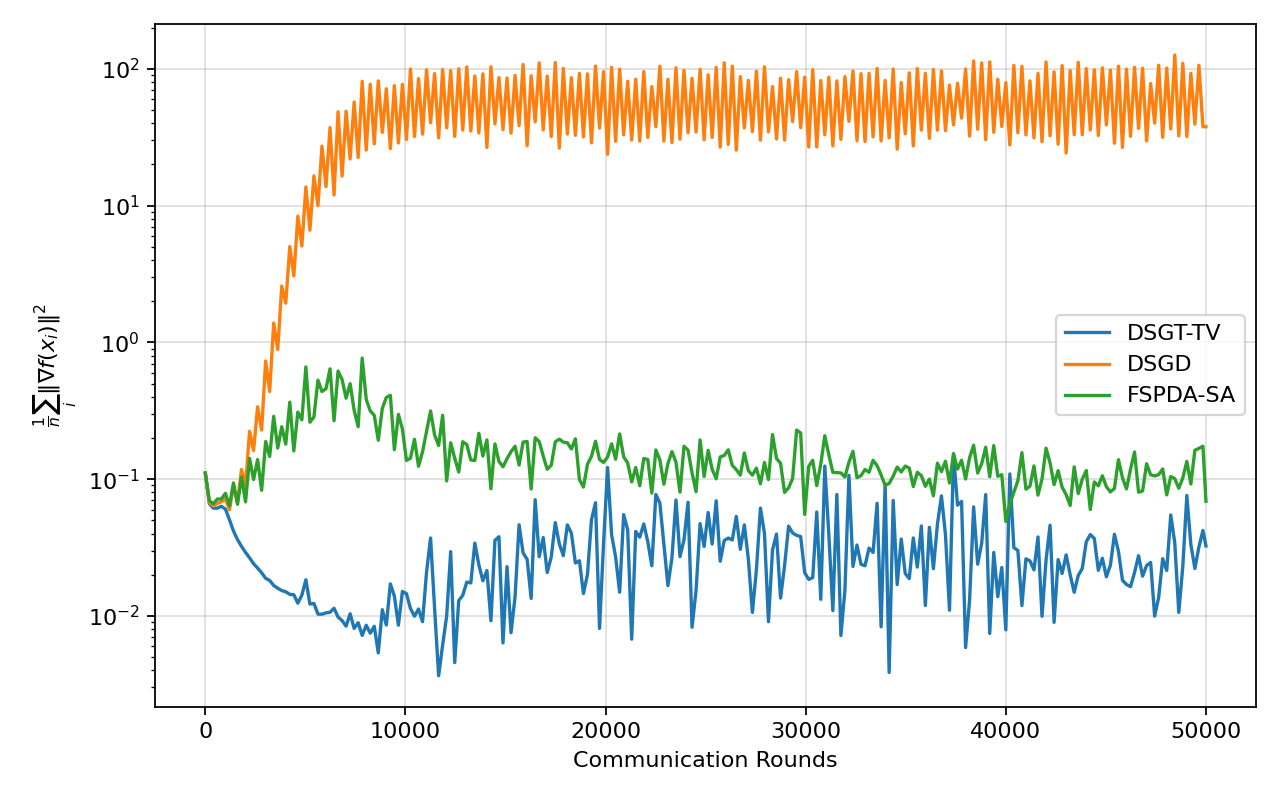}
        \caption{CIFAR-10, alternating group with random failures}
        \label{fig:stationarity_cifar_alt_cnn}
    \end{subfigure}
    \caption{Stationarity comparison of DSGT-TV~\eqref{eq:tvsgd}, DSGD~\cite{koloskova2020unified}, and FSPDA-SA~\cite{yaustochastic} for training a convolutional neural network on MNIST and CIFAR-10 over three time-varying topologies. All algorithms use the same constant stepsize within each experimental setting. Stationarity is measured by $\frac{1}{n}\sum_{i=1}^{n}\|\nabla f(x_i(k))\|^2$.}
    \label{fig:results_2}
\end{figure}

We now evaluate the three algorithms on training a convolutional neural network (CNN) on the CIFAR-10 and MNIST datasets. We consider the same binary classification tasks and heterogeneous data partitioning scheme as in Section~\ref{subsec:LR}. The CNN has two convolutional blocks with $16$ and $32$ output channels, respectively. Each block consists of a $3\times 3$ convolutional layer, a ReLU activation, and a $2\times 2$ max-pooling layer. An adaptive average-pooling layer reduces the spatial dimensions of the feature maps to $4\times 4$, followed by a fully connected layer that outputs a scalar logit. We retain the logistic loss and nonconvex regularization term in~\eqref{eq:regression}, with $\omega=0.05$, replacing the linear predictor $x^\T u_j$ with the output of the CNN parameterized by $x$.
We run each algorithm for $K=50{,}000$ communication rounds, with the same algorithm parameters and stationarity measure as in Section~\ref{subsec:LR}.

On MNIST, DSGT-TV and FSPDA-SA attain comparable stationarity levels by the end of training, both lower than that of DSGD (Figures~\ref{fig:stationarity_mnist_line_cnn}, \ref{fig:stationarity_mnist_grid_cnn}, and \ref{fig:stationarity_mnist_alt_cnn}). However, DSGT-TV converges faster than FSPDA-SA, requiring fewer communication rounds to reach a comparable stationarity level.

On CIFAR-10, DSGT-TV achieves substantially lower stationarity values than both DSGD and FSPDA-SA across all three topologies (Figures~\ref{fig:stationarity_cifar_line_cnn}, \ref{fig:stationarity_cifar_grid_cnn}, and~\ref{fig:stationarity_cifar_alt_cnn}), by several orders of magnitude under the time-varying line and grid topologies. These results support the communication efficiency of DSGT-TV and its effectiveness on nonconvex problems over time-varying networks with heterogeneous local datasets, including under random link failures.

\section{Conclusions}
\label{sec:con}
This paper studied distributed stochastic gradient tracking over time-varying networks (DSGT-TV) for smooth nonconvex optimization. We showed that DSGT-TV achieves linear speedup under relaxed assumptions on the network, stochastic gradient noise, and data heterogeneity. The mixing matrices satisfy expected $B$-contraction, a condition previously used to analyze decentralized stochastic gradient descent with symmetric mixing matrices. Our analysis allows random, nonsymmetric mixing matrices and possibly disconnected individual graphs. The stochastic gradients need only satisfy the ABC condition, which encompasses bounded variance and relaxed growth, and we impose no bounded gradient dissimilarity or other data heterogeneity condition. To the best of our knowledge, this is the first linear-speedup guarantee for smooth nonconvex decentralized stochastic optimization that simultaneously relaxes the assumptions on the network, stochastic gradient noise, and data heterogeneity.

\appendix
\section{Proofs}

\subsection{Proof of Remark \ref{rem:fspda}}\label{app:fspda}
We prove the items of Remark~\ref{rem:fspda} in order, using its notation. Since each $W(k)$ is doubly stochastic, we have 
\begin{align}\label{eq:W2P}
    \prt{\prod_{j=k}^{k+B-1}W(j)-\frac{\1\1^{\T}}{n}}\x=\prt{\prod_{j=k}^{k+B-1}W(j)}P\x,\quad \forall \x\in\R^{n\times p}.
\end{align}

    \begin{enumerate}[label=(\alph*), leftmargin=2em]
        \item Since $0\preceq\mathbf{L}(k)\preceq\mathbf{L}_{\mathcal{G}_0}\preceq\bar{\rho}_{\max}I$, the degrees satisfy $d_i(k)=e_i^{\T}\mathbf{L}(k)e_i\leq\bar{\rho}_{\max}\leq 1/\gamma$. Hence $W(k)=I-\gamma\mathbf{L}(k)$ is nonnegative, symmetric, doubly stochastic, and respects $\mathcal{G}(k)$. Moreover, $\mathbf{L}(k)^2\preceq\bar{\rho}_{\max}\mathbf{L}(k)\preceq\gamma^{-1}\mathbf{L}(k)$. Since the graphs are i.i.d.\ and independent of the samples, $\mathbf{L}(k)$ is independent of $\cF^+(k)$. Therefore, for any $\cF^+(k)$-measurable $\x$,
        \[
            \condE{\norm{W(k)P\x}^2}{\cF^+(k)}
            \leq\norm{P\x}^2-\gamma\,\mathrm{tr}\prt{\x^{\T}P\bar{\mathbf{L}}P\x}
            \leq(1-\gamma\rho_{\min})\norm{P\x}^2,
        \]
        i.e., Assumption~\ref{as:graph} holds with $B=1$ and any $\delta\in(0,1)$ such that $\delta\geq1-\gamma\rho_{\min}$. The converse fails. 
        For $n=3$, let each $\mathcal{G}(k)$ be the complete graph and let 
        \begin{align*}
            W(k)\equiv\frac{1}{2}(I+S),\quad S=\begin{pmatrix}0&0&1\\1&0&0\\0&1&0\end{pmatrix}.
        \end{align*}
        The matrix $W(k)$ is nonnegative and doubly stochastic, and it respects $\mathcal{G}(k)$. Since $S+S^{\T}=\1\1^{\T}-I$, we have $W(k)^{\T}W(k)=\frac{1}{4}(2I+S+S^{\T})=\frac{1}{4}(I+\1\1^{\T})$, and $\1^{\T}P=0$ gives $\normi{W(k)P\x}^2=\frac{1}{4}\normi{P\x}^2$. Hence Assumption~\ref{as:graph} holds with $B=1$ and $\delta=1/4$. So Condition~\ref{as:diging} also holds with $B=1$ and $\theta=1/2$. However, $W(k)$ is not symmetric and thus not of the form $I-\gamma\mathbf{L}(k)$.
        \item By the common premises of Remark~\ref{rem:fspda}, the matrices $W(k)$ are nonnegative and, if random, independent of the samples, so items~1 and~3 of Assumption~\ref{as:graph} hold. For item~2, applying \eqref{eq:W2P} to $P\x$ and using Condition~\ref{as:diging}, we obtain $\normi{\prti{\prod_{j=k}^{k+B-1}W(j)}P\x}\leq\theta\normi{P\x}$ almost surely for every $\x$, so Assumption~\ref{as:graph} holds with the same $B$ and any $\delta\in(0,1)$ such that $\delta\geq\theta^2$. Conversely, if a deterministic sequence satisfies Assumption~\ref{as:graph}, then taking deterministic $\x$ shows that Condition~\ref{as:diging} holds with $\theta=\sqrt{\delta}<1$.
        \item Let $\mathcal{G}_0$ be connected, and let $\mathcal{G}(k)\equiv\mathcal{G}_0$ and $W(k)\equiv I-\gamma\mathbf{L}_{\mathcal{G}_0}$ with $0<\gamma\leq 1/\bar{\rho}_{\max}$. This degenerate i.i.d.\ sequence has $\bar{\mathbf{L}}=\mathbf{L}_{\mathcal{G}_0}$, so Condition~\ref{as:fspda} holds with $\rho_{\min}=\bar{\rho}_{\min}$ and $\rho_{\max}=\bar{\rho}_{\max}$. The eigenvalues of $W(k)$ on $\1^{\perp}$ lie in $[0,1-\gamma\bar{\rho}_{\min}]$, so Condition~\ref{as:diging} holds with $B=1$ and $\theta=1-\gamma\bar{\rho}_{\min}<1$.
        \item Let $\mathcal{G}_0$ be connected, and let each edge be active with probability $p\in(0,1)$, independently across edges and iterations. Then $\bar{\mathbf{L}}=p\mathbf{L}_{\mathcal{G}_0}$, so Condition~\ref{as:fspda} holds with $\rho_{\min}=p\bar{\rho}_{\min}$ and $\rho_{\max}=p\bar{\rho}_{\max}$. For any $B$, all edges are inactive over a window of length $B$ with probability $(1-p)^{|\mathcal{E}_0|B}>0$, in which case $\prod_{j=k}^{k+B-1}W(j)=I$ and $\sigma_{\max}\prt{\prod_{j=k}^{k+B-1}W(j)-\frac{\1\1^{\T}}{n}}=1$. Since these events are independent over disjoint windows, the Borel--Cantelli lemma implies that they occur infinitely often almost surely. Hence the supremum in Condition~\ref{as:diging} equals $1$ almost surely, and Condition~\ref{as:diging} fails for every $B$.
        \item Let $n=3$ and alternate deterministically between $\mathcal{E}(2t)=\{\{1,2\}\}$ and $\mathcal{E}(2t+1)=\{\{2,3\}\}$, with the Metropolis weights
        \[
            W(2t)=\frac{1}{2}\begin{pmatrix}1&1&0\\1&1&0\\0&0&2\end{pmatrix},\qquad
            W(2t+1)=\frac{1}{2}\begin{pmatrix}2&0&0\\0&1&1\\0&1&1\end{pmatrix}.
        \]
        Every $\mathcal{G}(k)$ is disconnected. For $x=(1,1,-2)^{\T}\in\R^3$, we have $W(2t)x=x$ and $\frac{\1\1^{\T}}{n}x=0$, so $\norm{\prt{W(2t)-\frac{\1\1^{\T}}{n}}x}=\norm{Px}>0$. Taking $\x$ with first column $x$ and all other columns zero shows that Assumption~\ref{as:graph} fails with $B=1$, and so does Condition~\ref{as:diging} by~\ref{rem:fspda:b}.
        Over two steps, however, a direct computation gives
        \[
            \begin{aligned}
                W(2t+1)W(2t)&=\frac{1}{4}\begin{pmatrix}2&2&0\\1&1&2\\1&1&2\end{pmatrix}, &\qquad
                W(2t+1)W(2t)-\frac{\1\1^{\T}}{n}&=\frac{1}{12}\begin{pmatrix}2\\-1\\-1\end{pmatrix}\begin{pmatrix}1&1&-2\end{pmatrix},\\
                W(2t+2)W(2t+1)&=\frac{1}{4}\begin{pmatrix}2&1&1\\2&1&1\\0&2&2\end{pmatrix}, &\qquad
                W(2t+2)W(2t+1)-\frac{\1\1^{\T}}{n}&=\frac{1}{12}\begin{pmatrix}1\\1\\-2\end{pmatrix}\begin{pmatrix}2&-1&-1\end{pmatrix}.
            \end{aligned}
        \]
        Both differences are rank one, with largest singular value $\frac{1}{12}\cdot\sqrt{6}\cdot\sqrt{6}=\frac{1}{2}$, so Condition~\ref{as:diging} holds with $B=2$ and $\theta=1/2$. The sequence is deterministic and non-constant, so it is not i.i.d.\ and violates Condition~\ref{as:fspda}. In contrast, if the active edge is drawn i.i.d.\ uniformly from $\{\{1,2\},\{2,3\}\}$, then $\bar{\mathbf{L}}=\mathbf{L}_{\mathcal{G}_0}/2$ for the path $\mathcal{G}_0$, whose Laplacian has eigenvalues $1$ and $3$ on $\1^{\perp}$. Thus Condition~\ref{as:fspda} holds with $\rho_{\min}=1/2$, $\rho_{\max}=3/2$, $\bar{\rho}_{\min}=1$, and $\bar{\rho}_{\max}=3$, and by \ref{rem:fspda:a}, $W(k)=I-\gamma\mathbf{L}(k)$ with $0<\gamma\leq 1/3$ satisfies Assumption~\ref{as:graph} with $B=1$. Hence the window length $B>1$ matters for non-i.i.d.\ sequences such as the deterministic alternation above.
        \item Modify \ref{rem:fspda:e} so that the scheduled edge at each step fails independently with probability $q\in(0,1)$, in which case $W(k)=I$. The sequence is not identically distributed, so it violates Condition~\ref{as:fspda}. As in \ref{rem:fspda:d}, almost surely infinitely many windows of any length $B$ contain only failures, so Condition~\ref{as:diging} fails for every $B$. As in \ref{rem:fspda:e}, $x=(1,1,-2)^{\T}$ is fixed by both $W(2t)$ and $I$, so Assumption~\ref{as:graph} fails with $B=1$. For $B=2$, the failures at steps $k$ and $k+1$ are independent of $\cF^+(k)$. With probability $(1-q)^2$, both edges are active and the product is as in \ref{rem:fspda:e}. Otherwise, the product consists of orthogonal projections and the identity and is nonexpansive. Hence
        \[
            \condE{\norm{\prt{\prod_{j=k}^{k+1}W(j)-\frac{\1\1^{\T}}{n}}\x}^2}{\cF^+(k)}
            \leq\prt{1-\frac{3}{4}(1-q)^2}\norm{P\x}^2,
        \]
        and Assumption~\ref{as:graph} holds with $B=2$.
    \end{enumerate}

\subsection{Proof of Lemma \ref{lm:PX1X2}}\label{app:proof-1}
Applying the first relation in \eqref{eq:error} recursively for $k=k_2-1,k_2-2,\ldots,k_1$ gives
\begin{equation}
    \label{eq:x_cons_k1k2}
    \begin{aligned}
        P\x(k_{2})
        &= \prod_{t=k_1}^{k_2-1}\brk{W(t) - \frac{\1\1^{\T}}{n}} P\x(k_1) - \alpha \sum_{t=k_1}^{k_2 - 1} \prod_{j=t}^{k_2 - 1}\brk{W(j) -
            \frac{\1\1^{\T}}{n}} P\y(t)\\
        &= \brk{\prod_{t=k_1}^{k_2 - 1}W(t)  - \frac{\1\1^{\T}}{n}}P\x(k_1) - \alpha \sum_{t=k_1}^{k_2 - 1} \brk{\prod_{j=t}^{k_2 - 1} W(j) -
            \frac{\1\1^{\T}}{n}} P\y(t),
    \end{aligned}
\end{equation}
where the second equality uses the identity
\begin{equation*}
        \prod_{t=a}^{b-1}\brk{W(t) - \frac{\1\1^{\T}}{n}} = \prod_{t=a}^{b-1}W(t) - \frac{\1\1^{\T}}{n}, \quad \forall a < b,
\end{equation*}
Similarly, applying the second relation in \eqref{eq:error} recursively gives \eqref{eq:y_errork1k2}. For the term $t=k_2-1$, where the product is empty, we use $\prti{I-\frac{\1\1^{\T}}{n}}P=P$.

\subsection{Proof of Lemma \ref{lm:average_gradient_norm}}\label{app:proof-2}
It follows from \eqref{eq:x_average} that
\begin{equation}
    \label{eq:xbar_k1k2}
    \begin{aligned}
        \bar{x}(k_2) &= \bar{x}(k_1) - \frac{\alpha}{n} \sum_{k=k_1}^{k_2 - 1} \sum_{i=1}^n g_i(k).
    \end{aligned}
\end{equation}

Applying the descent lemma to \eqref{eq:xbar_k1k2} and invoking the tower property of conditional expectation together with the conditional unbiasedness in Assumption~\ref{as:abc}, we obtain
\begin{equation}
    \label{eq:f_s1}
    \begin{aligned}
        &\condE{f(\bar{x}(k_{2}))}{\mathcal{F}(k_{1})}
            \leq f(\bar{x}(k_1)) + \condE{\inpro{\nabla f(\bar{x}(k_1)), -\frac{\alpha}{n} \sum_{k=k_1}^{k_2 - 1} \sum_{i=1}^n \nabla
                f_i(x_i(k))}}{\cF(k_1)}\\
        &\quad + \frac{L}{2}\condE{\norm{\frac{\alpha}{n} \sum_{k=k_1}^{k_2 - 1} \sum_{i=1}^n g_i(k)}^2}{\cF(k_1)}\\
        &\leq f(\bar{x}(k_1)) - \frac{\alpha m}{2}\norm{\nabla f(\bar{x}(k_1))}^2 - \frac{\alpha m }{2}\prt{1 - 2\alpha mL}\condE{\norm{\frac{1}{nm} \sum_{k=k_1}^{k_2 - 1}\sum_{i=1}^n \nabla f_i(x_i(k))}^2}{\cF(k_1)}\\
        &\quad +  \frac{\alpha L^2}{2n}\sum_{k=k_1}^{k_2 - 1}\sumn \condE{\norm{\bar{x}(k_1) -x_i(k)}^2}{\cF(k_1)}
        + \alpha^2 m^2L \condE{\norm{\frac{1}{nm} \sum_{k=k_1}^{k_2 - 1} \sum_{i=1}^n \brk{g_i(k) - \nabla f_i(x_i(k))}}^2}{\cF(k_1)},
    \end{aligned}
\end{equation}
where the second inequality uses $-2\inproi{a,b}=\normi{a-b}^2-\normi{a}^2-\normi{b}^2$, Jensen's inequality with Assumption~\ref{as:smooth}, and $\normi{u+v}^2\leq 2\normi{u}^2+2\normi{v}^2$.

Let $\delta_i(k):=g_i(k)-\nabla f_i(x_i(k))$. By Assumption~\ref{as:abc}, $\condEi{\delta_i(k)}{\cF(k)}=0$. Since $\x(k)$ is $\cF(k)$-measurable, $\delta_i(k)$ and $\delta_j(k)$ inherit the conditional independence of $\xi_i(k)$ and $\xi_j(k)$ given $\cF(k)$, so $\condEi{\inproi{\delta_i(k),\delta_j(k)}}{\cF(k)}=0$ for $i\neq j$. For $k<k'$, $\delta_i(k)$ is $\cF(k')$-measurable, so $\condEi{\inproi{\delta_i(k),\delta_j(k')}}{\cF(k')}=\inproi{\delta_i(k),\condEi{\delta_j(k')}{\cF(k')}}=0$. Since $\cF(k_1)\subseteq\cF(k)$ for $k\geq k_1$, the tower property implies that all cross terms vanish under $\condEi{\cdot}{\cF(k_1)}$. Consequently,
\begin{equation}
    \label{eq:noise_sum_bound}
    \begin{aligned}
        &\condE{\norm{\frac{1}{nm} \sum_{k=k_1}^{k_2 - 1} \sum_{i=1}^n \brk{g_i(k) - \nabla f_i(x_i(k))}}^2}{\cF(k_1)}=\frac{1
            }{m^2n^2}\sum_{k=k_1}^{k_2-1}\sum_{i=1}^n \condE{\norm{\nabla f_i(x_i(k)) - g_i(k) }^2}{\cF(k_1)}\\
        &\quad \leq \frac{1}{m^2n^2}\sum_{k=k_1}^{k_2-1}\sum_{i=1}^n \condE{\sigma^2+C_{0}[f_i(x_{i}(k))-f_i^*]}{\cF(k_1)}\leq\frac{\sigma^2}{mn}+\frac{C_{0}}{m^2n^2}\sum_{k=k_1}^{k_2-1}\sum_{i=1}^n \condE{f_i(x_{i}(k))-f_i^*}{\cF(k_1)}.
    \end{aligned}
\end{equation}

By the \(L\)-smoothness of each local objective function, we have
\begin{equation}
    \label{eq:fi2f}
    \begin{aligned}
        f_i(x_i(k)) - f_i^* &\leq f_i(\bar{x}(k)) - f_i^* + \inpro{\nabla f_i(\bar{x}(k)), x_i(k) - \bar{x}(k)} + \frac{L}{2} \norm{x_i(k) - \bar{x}(k)}^2\\
        &\leq f_i(\bar{x}(k)) - f_i^* + \frac{1}{2L} \norm{\nabla f_i(\bar{x}(k))}^2 + L \norm{x_i(k) - \bar{x}(k)}^2\\
        &\leq 2\brk{f_i(\bar{x}(k)) - f_i^*} + L \norm{x_i(k) - \bar{x}(k)}^2,
    \end{aligned}
\end{equation}
where the second inequality uses $\inproi{a,b}\leq\frac{1}{2L}\normi{a}^2+\frac{L}{2}\normi{b}^2$ and the last uses $\normi{\nabla f_i(\bar{x}(k))}^2\leq 2L\brki{f_i(\bar{x}(k))-f_i^*}$ for $L$-smooth $f_i$ bounded below (Assumption~\ref{as:smooth}).

Averaging on both sides of \eqref{eq:fi2f} over \(i = 1, 2, \ldots, n\) leads to
\begin{equation}
    \label{eq:fi}
    \frac{1}{n} \sum_{i=1}^n \brk{f_i(x_i(k)) - f_i^*} \leq 2\brk{f(\bar{x}(k)) - f^*}+ 2\sigma_f + \frac{L}{n}
        \sum_{i=1}^n \norm{x_i(k) - \bar{x}(k)}^2.
\end{equation}

Applying the argument of \eqref{eq:fi2f} to $f$, which is $L$-smooth with $\inf f=f^*$, gives
\begin{equation}
    \label{eq:lip}
    f(\bar{x}(k)) - f^* \leq 2\brk{f(\bar{x}(k_1))-f^*} + L \norm{\bar{x}(k) - \bar{x}(k_1)}^2.
\end{equation}

Combining \eqref{eq:fi} and \eqref{eq:lip} leads to
\begin{equation}
    \label{eq:fi-f*}
    \frac{1}{n} \sum_{i=1}^n \brk{f_i(x_i(k)) - f_i^*} \leq 4\brk{f(\bar{x}(k_1)) - f^*}+ 2L \norm{\bar{x}(k) - \bar{x}(k_1)}^2 + 2\sigma_f + \frac{L}{n} \sum_{i=1}^n \norm{x_i(k) - \bar{x}(k)}^2.
\end{equation}
Substituting \eqref{eq:fi-f*} into \eqref{eq:noise_sum_bound}, using $\normi{x_i(k)-\bar{x}(k)}^2\leq 2\normi{x_i(k)-\bar{x}(k_1)}^2+2\normi{\bar{x}(k)-\bar{x}(k_1)}^2$, and multiplying by $\alpha^2m^2L$ yields
\begin{equation}
    \label{eq:difference}
    \begin{aligned}
        &\alpha^2 m^2 L\condE{\norm{\frac{1}{nm} \sum_{k=k_1}^{k_2 - 1} \sum_{i=1}^n \brk{g_i(k) - \nabla f_i(x_i(k))}}^2}{\cF(k_1)}
        \leq \frac{\alpha^2Lm(\sigma^2 + 2C_0\sigma_f)}{n} +\frac{4\alpha^2 LmC_{0}}{n}\brk{f(\bar{x}(k_{1}))- f^*}\\
        & + \frac{4\alpha^2L^2C_{0}}{n}\sum_{k=k_1}^{k_2-1} \condE{\norm{\bar{x}(k) - \bar{x}(k_1)}^2}{\cF(k_1)} +\frac{2\alpha^2
            L^2C_{0}}{n^2}\sum_{k=k_1}^{k_2-1}\sum_{i=1}^n \condE{\norm{x_i(k)-\bar{x}(k_1)}^2}{\cF(k_1)}.
    \end{aligned}
\end{equation}

Substituting \eqref{eq:difference} into \eqref{eq:f_s1} and subtracting $f^*$ from both sides yields \eqref{eq:descent_f}. Here, $\alpha\leq 1/(2mL)$ makes the term involving $1-2\alpha mL$ nonpositive, and $\alpha\leq 1/(4C_0)$ gives $\frac{\alpha L^2}{2n}+\frac{2\alpha^2L^2C_0}{n^2}\leq\frac{\alpha L^2}{n}$.

\subsection{Proof of Lemma \ref{lm:barxkx1}}\label{app:proof-3}
Fix $k$ with $k_1<k\leq k_2$. By \eqref{eq:xbar_k1k2} with $k_2$ replaced by $k$, and by applying $\normi{u+v}^2\leq 2\normi{u}^2+2\normi{v}^2$ first to separate the stochastic gradient noise and then to separate $\nabla f(\bar{x}(k_1))$ from the averaged gradient, we have
\begin{equation}
    \label{eq:k-k1diff}
    \begin{aligned}
        &\condE{\norm{\bar{x}(k) - \bar{x}(k_1)}^2}{\cF(k_1)}= \condE{\norm{\frac{\alpha}{n}\sum_{p=k_{1}}^{k-1}\sum^{n}_{i=1}g_{i}(p)}^2}{\cF(k_1)}\\
        &\leq\frac{2\alpha^2}{n^2} \condE{\norm{ \sum_{p=k_1}^{k-1} \sum_{i=1}^n \brk{g_i(p) - \nabla f_i(x_i(p))}}^2}{\cF(k_1)}  +4\alpha^2(k-k_{1})^2\norm{\nabla f(\bar{x}(k_1))}^2 \\
        &\quad +4\alpha^2(k-k_{1})^2\condE{\norm{\nabla f(\bar{x}(k_1))-\frac{1}{(k-k_{1})n} \sum_{p=k_1}^{k-1} \sum_{i=1}^n \nabla f_i(x_i(p))}^2}{\cF(k_1)}\\
        &\leq \frac{2\alpha^2(k-k_1)(\sigma^2 + 2C_0\sigma_f)}{n} + \frac{8\alpha^2(k-k_1)C_0}{n}\brk{f(\bar{x}(k_1)) - f^*} + \frac{8\alpha^2 LC_{0}}{n}\sum_{p=k_1}^{k-1}\condE{\norm{\bar{x}(p) - \bar{x}(k_1)}^2}{\cF(k_1)}\\
        &\quad + \frac{4\alpha^2LC_{0}}{n^2}\sum_{p=k_1}^{k-1}\sum_{i=1}^n \condE{\norm{x_i(p)-\bar{x}(k_1)}^2}{\cF(k_1)} + 4\alpha^2(k-k_1)^2\norm{\nabla f(\bar{x}(k_1))}^2 \\
        &\quad + \frac{4\alpha^2(k-k_{1})L^2}{n}\sum_{p=k_1}^{k-1} \sum_{i=1}^n\condE{\norm{\bar{x}(k_1)- x_i(p)}^2}{\cF(k_1)},
    \end{aligned}
\end{equation}
where the second inequality follows from the derivation of \eqref{eq:difference} applied to the window $\{k_1,\ldots,k-1\}$, together with Jensen's inequality and Assumption~\ref{as:smooth}. Summing \eqref{eq:k-k1diff} over $k=k_1+1,\ldots, k_2 - 1$ and using $\sum_{j=0}^{m-1}j\leq m^2/2$, $\sum_{j=0}^{m-1}j^2\leq m^3/3$, we obtain
\begin{equation}
    \label{eq:k-k1diff_sum}
    \begin{aligned}
        &\prt{1 - \frac{8\alpha^2 m LC_0}{n}}\sum_{k=k_1}^{k_2 - 1}\condE{\norm{\bar{x}(k) - \bar{x}(k_1)}^2}{\cF(k_1)}\leq \frac{\alpha^2m^2(\sigma^2 + 2C_0\sigma_f)}{n} + \frac{4\alpha^2m^2C_0}{n}\brk{f(\bar{x}(k_1)) - f^*} \\
        &\quad + \prt{\frac{4\alpha^2 m LC_{0}}{n^2} + \frac{2\alpha^2 m^2 L^2}{n} }\sum_{p=k_1}^{k_2-1}\sum_{i=1}^n \condE{\norm{x_i(p)-\bar{x}(k_1)}^2}{\cF(k_1)} + \frac{4\alpha^2 m^3}{3}\norm{\nabla f(\bar{x}(k_1))}^2.
    \end{aligned}
\end{equation}
Since $\alpha\leq \sqrt{n/(16mLC_0)}$ implies $1-\frac{8\alpha^2mLC_0}{n}\geq\frac{1}{2}$, dividing both sides of \eqref{eq:k-k1diff_sum} by $1-\frac{8\alpha^2mLC_0}{n}$ yields \eqref{eq:xbarxbar1}.

\subsection{Proof of Lemma \ref{lm:states-error}}\label{app:proof-4}
For $k_1\leq k\leq k_2$, since $\sum_{i=1}^n\prti{x_i(k)-\bar{x}(k)}=0$, the cross term vanishes and
\begin{equation}
    \label{eq:X_decomp}
   \begin{aligned}
     \sum_{i=1}^n\condE{\norm{x_i(k)-\bar{x}(k_1)}^2}{\cF(k_1)}=\condE{\norm{P\x(k)}^2}{\cF(k_1)}+n\condE{\norm{\bar{x}(k)-\bar{x}(k_1)}^2}{\cF(k_1)}.
   \end{aligned}
\end{equation}
Since each $W(k)$ is nonnegative and doubly stochastic, we have
\begin{equation}
    \label{eq:W_prod_norm}
    \norm{\prod_{q=a}^{b} W(q) - \frac{\1\1^{\T}}{n}}_2 \leq 1,\quad \forall a,b\geq 0,
\end{equation}
where the empty product ($b<a$) is the identity.
By \eqref{eq:x_errork1k2} with $k_2$ replaced by $k$, it follows from \eqref{eq:W_prod_norm}
\begin{equation*}
    \norm{P\x(k)}^2\leq 2\norm{P\x(k_1)}^2+2\alpha^2(k-k_1)\sum_{p=k_1}^{k-1}\norm{P\y(p)}^2.
\end{equation*}
Taking conditional expectations given $\cF(k_1)$, summing over $k=k_1,\ldots,k_2-1$, and using $\sum_{j=0}^{m-1}j\leq m^2/2$, we obtain
\begin{equation}
    \label{eq:Px_sum}
    \sum_{k=k_1}^{k_2-1}\condE{\norm{P\x(k)}^2}{\cF(k_1)}\leq 2m\norm{P\x(k_1)}^2+\alpha^2m^2\sum_{k=k_1}^{k_2-1}\condE{\norm{P\y(k)}^2}{\cF(k_1)}.
\end{equation}

Moreover, $\alpha\leq\min\{1/(8mL),1/(8C_0)\}$ implies $\frac{8\alpha^2mLC_0}{n}\leq\frac{1}{8}$. Hence, by \eqref{eq:k-k1diff_sum},
\begin{equation}
    \label{eq:nbarx_sum}
    \begin{aligned}
        &n\sum_{k=k_1}^{k_2-1}\condE{\norm{\bar{x}(k)-\bar{x}(k_1)}^2}{\cF(k_1)}\leq\frac{8}{7}\brk{\alpha^2m^2(\sigma^2+2C_0\sigma_f)+4\alpha^2m^2C_0\brk{f(\bar{x}(k_1))-f^*}}\\
        &\quad +\frac{32\alpha^2m^3n}{21}\norm{\nabla f(\bar{x}(k_1))}^2 +\frac{8}{7}\prt{\frac{4\alpha^2mLC_0}{n}+2\alpha^2m^2L^2}\sum_{k=k_1}^{k_2-1}\sum_{i=1}^n\condE{\norm{x_i(k)-\bar{x}(k_1)}^2}{\cF(k_1)}.
    \end{aligned}
\end{equation}
Summing \eqref{eq:X_decomp} over $k=k_1,\ldots,k_2-1$ and substituting \eqref{eq:Px_sum} and \eqref{eq:nbarx_sum}, we obtain
\begin{equation}
    \label{eq:xik_xbark1_sum}
    \begin{aligned}
        &\brk{1 - \frac{8}{7}\prt{\frac{4\alpha^2mLC_0}{n}+2\alpha^2m^2L^2}}\sum_{k=k_1}^{k_2-1}\sum_{i=1}^n\condE{\norm{x_i(k)-\bar{x}(k_1)}^2}{\cF(k_1)}\leq 2m\norm{P\x(k_1)}^2\\
        &\quad +\alpha^2m^2\sum_{k=k_1}^{k_2-1}\condE{\norm{P\y(k)}^2}{\cF(k_1)}+\frac{8\alpha^2m^2(\sigma^2+2C_0\sigma_f)}{7}+\frac{32\alpha^2m^2C_0}{7}\brk{f(\bar{x}(k_1))-f^*}\\
        &\quad +\frac{32\alpha^2m^3n}{21}\norm{\nabla f(\bar{x}(k_1))}^2,
    \end{aligned}
\end{equation}
which implies \eqref{eq:xk1k2_diff}.

For \eqref{eq:xk1k2_diff2}, the same argument over $k=k_1,\ldots,k_2$, with $\sum_{j=0}^{m}j\leq m^2$, gives
\begin{equation*}
    \sum_{k=k_1}^{k_2}\condE{\norm{P\x(k)}^2}{\cF(k_1)}\leq 4m\norm{P\x(k_1)}^2+2\alpha^2m^2\sum_{k=k_1}^{k_2-1}\condE{\norm{P\y(k)}^2}{\cF(k_1)}.
\end{equation*}
Multiplying \eqref{eq:k-k1diff} by $n$, summing over $k=k_1+1,\ldots,k_2$, and using $\sum_{j=1}^{m}j\leq m^2$, $\sum_{j=1}^{m}j^2\leq m^3$, we have
\begin{equation*}
    \begin{aligned}
        &n\sum_{k=k_1}^{k_2}\condE{\norm{\bar{x}(k)-\bar{x}(k_1)}^2}{\cF(k_1)}\leq 2\alpha^2m^2(\sigma^2+2C_0\sigma_f)+8\alpha^2m^2C_0\brk{f(\bar{x}(k_1))-f^*}\\
        &\quad+4\alpha^2m^3n\norm{\nabla f(\bar{x}(k_1))}^2+8\alpha^2mLC_0\sum_{k=k_1}^{k_2-1}\condE{\norm{\bar{x}(k)-\bar{x}(k_1)}^2}{\cF(k_1)}\\
        &\quad+\prt{\frac{4\alpha^2mLC_0}{n}+4\alpha^2m^2L^2}\sum_{k=k_1}^{k_2-1}\sum_{i=1}^n\condE{\norm{x_i(k)-\bar{x}(k_1)}^2}{\cF(k_1)}.
    \end{aligned}
\end{equation*}
Following a similar derivation to \eqref{eq:xik_xbark1_sum}, we obtain \eqref{eq:xk1k2_diff2}.

\subsection{Proof of Lemma \ref{lm:PX}}\label{app:proof-5}
Throughout, let $\bs{\Delta}(t):=\g(t)-\nabla F(\x(t))$. Since $W(j)\frac{\1\1^{\T}}{n}=\frac{\1\1^{\T}}{n}W(j)=\frac{\1\1^{\T}}{n}$, we have
\begin{equation}
    \label{eq:prod_split}
    \prt{\prod_{j=k'}^{k''-1}W(j)-\frac{\1\1^{\T}}{n}}\prt{\prod_{j=k}^{k'-1}W(j)-\frac{\1\1^{\T}}{n}}=\prod_{j=k}^{k''-1}W(j)-\frac{\1\1^{\T}}{n},\quad\text{for all } k\leq k'\leq k''.
\end{equation}

Write $m=qB+r$ with $q=\lfloor m/B\rfloor\geq 1$ and $0\leq r<B$. We first show that, for any $\cF^+(k_1)$-measurable $Z\in\R^{n\times p}$,
\begin{equation}
    \label{eq:block_contraction}
    \condE{\norm{\prt{\prod_{j=k_1}^{k_2-1}W(j)-\frac{\1\1^{\T}}{n}}Z}^2}{\cF^+(k_1)}\leq\delta^{\floor{\frac{m}{B}}}\norm{Z}^2.
\end{equation}
Let 
\begin{align*}
    Z_\ell:=\prt{\prod_{j=k_1}^{k_1+\ell B-1}W(j)-\frac{\1\1^{\T}}{n}}Z,\qquad \ell=0,\ldots,q.
\end{align*}
By \eqref{eq:W_prod} and \eqref{eq:prod_split}, 
\begin{align*}
    Z_{\ell+1}=\prt{\prod_{j=k_1+\ell B}^{k_1+(\ell+1)B-1}W(j)-\frac{\1\1^{\T}}{n}}Z_\ell,\quad Z_0 = \prt{I-\frac{\1\1^{\T}}{n}}Z.
\end{align*}
Since $Z_\ell$ depends only on $Z$ and $W(k_1),\ldots,W(k_1+\ell B-1)$, it is $\cF^+(k_1+\ell B)$-measurable, and $PZ_\ell=Z_\ell$. Hence Assumption~\ref{as:graph} gives $\condEi{\normi{Z_{\ell+1}}^2}{\cF^+(k_1+\ell B)}\leq\delta\normi{Z_\ell}^2$, and the tower property yields $\condEi{\normi{Z_q}^2}{\cF^+(k_1)}\leq\delta^{q}\normi{Z_0}^2\leq\delta^{q}\normi{Z}^2$. Hence, \eqref{eq:block_contraction} holds by noting $\prod_{j=k_1}^{k_2-1}W(j)-\frac{\1\1^{\T}}{n}=\prti{\prod_{j=k_1+qB}^{k_2-1}W(j)-\frac{\1\1^{\T}}{n}}\prti{\prod_{j=k_1}^{k_1+qB-1}W(j)-\frac{\1\1^{\T}}{n}}$ and \eqref{eq:W_prod_norm}.

Let $\{A_t\}$ be $\sigma(\{W(k)\}_{k\geq0})$-measurable matrices with $\normi{A_t}_2\leq a_t$ for deterministic constants $a_t\geq0$. Then, for $\mathcal{T}\subseteq\crki{k_1, k_1 + 1,\ldots, k_2}$,
\begin{equation}
    \label{eq:mart}
    \condE{\norm{\sum_{t\in\mathcal{T}}A_tP\bs{\Delta}(t)}^2}{\cF(k_1)}\leq\sum_{t\in\mathcal{T}}a_t^2\condE{\norm{\bs{\Delta}(t)}^2}{\cF(k_1)}.
\end{equation}
Indeed, since $\{W(k)\}$ is independent of the samples (Assumption~\ref{as:graph}), Assumption~\ref{as:abc} implies that $\{\bs{\Delta}(t)\}_{t\geq k_1}$ remains a martingale difference sequence when we also condition on $\{W(k)\}_{k\geq0}$. Hence, after expanding the square in~\eqref{eq:mart}, every cross term $\condEi{\inproi{A_tP\bs{\Delta}(t),A_{t'}P\bs{\Delta}(t')}}{\cF(k_1)}$ with $t<t'$ vanishes, and the bound follows from $\normi{A_tP}_2\leq a_t$.
Moreover, by Assumption~\ref{as:abc}, the tower property, and \eqref{eq:fi2f} with $\bar{x}(k)$ replaced by $\bar{x}(k_1)$, for $t\geq k_1$,
\begin{equation}
    \label{eq:Delta_bound}
    \condE{\norm{\bs{\Delta}(t)}^2}{\cF(k_1)}\leq n\prt{\sigma^2+2C_0\sigma_f+2C_0\brk{f(\bar{x}(k_1))-f^*}}+LC_0\sum_{i=1}^n\condE{\norm{x_i(t)-\bar{x}(k_1)}^2}{\cF(k_1)}.
\end{equation}

\textbf{Proof of \eqref{eq:Pixk2}.} 
Fix $k_1\leq t\leq k_2$. By \eqref{eq:y_errork1k2} with $k_2$ replaced by $t$, we obtain
\begin{equation}
    \label{eq:Pyk}
    \begin{aligned}
        P\y(t) &= \prt{\prod_{j=k_1}^{t-1} W(j) - \frac{\1\1^{\T}}{n}} P\y(k_1)\\
        &\quad + \sum_{s=k_1}^{t-1} \prt{\prod_{j=s+1}^{t-1} W(j) - \frac{\1\1^{\T}}{n}} P\brk{\bs{\Delta}(s+1)-\bs{\Delta}(s)+\nabla F(\x(s+1))-\nabla F(\x(s))},
    \end{aligned}
\end{equation}
where we used $\g(s)=\bs{\Delta}(s)+\nabla F(\x(s))$.

We substitute \eqref{eq:Pyk} into \eqref{eq:x_errork1k2} and apply \eqref{eq:prod_split}. The first term of \eqref{eq:Pyk} contributes $-\alpha m\prti{\prod_{j=k_1}^{k_2-1}W(j)-\frac{\1\1^{\T}}{n}}P\y(k_1)$ to \eqref{eq:x_errork1k2}. For the second term, exchanging the order of summation leads to
\begin{equation*}
    \begin{aligned}
        &\sum_{t=k_1}^{k_2-1}\sum_{s=k_1}^{t-1}\prt{\prod_{j=s+1}^{k_2-1}W(j)-\frac{\1\1^{\T}}{n}}P\brk{\bs{\Delta}(s+1)-\bs{\Delta}(s)+\nabla F(\x(s+1))-\nabla F(\x(s))}\\
        &=\sum_{s=k_1}^{k_2-2}\sum_{t=s+1}^{k_2-1}\prt{\prod_{j=s+1}^{k_2-1}W(j)-\frac{\1\1^{\T}}{n}}P\brk{\bs{\Delta}(s+1)-\bs{\Delta}(s)+\nabla F(\x(s+1))-\nabla F(\x(s))}\\
        &=\sum_{s=k_1}^{k_2-2}(k_2-1-s)\prt{\prod_{j=s+1}^{k_2-1}W(j)-\frac{\1\1^{\T}}{n}}P\brk{\bs{\Delta}(s+1)-\bs{\Delta}(s)+\nabla F(\x(s+1))-\nabla F(\x(s))}.
    \end{aligned}
\end{equation*}
Renaming $s$ as $t$, we obtain
\begin{equation*}
    \begin{aligned}
        P\x(k_2)&=\prt{\prod_{j=k_1}^{k_2-1}W(j)-\frac{\1\1^{\T}}{n}}P\x(k_1)-\alpha m \prt{\prod_{j=k_1}^{k_2-1}W(j)-\frac{\1\1^{\T}}{n}} P\y(k_1)\\
        &\quad-\alpha\sum_{t=k_1}^{k_2-2}(k_2-1-t)\prt{\prod_{j=t+1}^{k_2-1}W(j)-\frac{\1\1^{\T}}{n}}P\brk{\bs{\Delta}(t+1)-\bs{\Delta}(t)+\nabla F(\x(t+1))-\nabla F(\x(t))}.
    \end{aligned}
\end{equation*}
Let $\mathbf{a}:=\prti{\prod_{j=k_1}^{k_2-1}W(j)-\frac{\1\1^{\T}}{n}}P\x(k_1)$ be the first term, $\mathbf{q}$ the noise terms (those involving $\bs{\Delta}$), and $\mathbf{b}$ the remaining terms. Since $\mathbf{a}$ is $\sigma(\cF(k_1),\{W(k)\}_{k\geq0})$-measurable and each $\bs{\Delta}(t)$, $t\geq k_1$, has zero conditional mean given $\cF(t)$ and $\{W(k)\}_{k\geq0}$, we have $\condEi{\inproi{\mathbf{a},\mathbf{q}}}{\cF(k_1)}=0$. Hence, by $2\inproi{\mathbf{a},\mathbf{b}}\leq C\normi{\mathbf{a}}^2+C^{-1}\normi{\mathbf{b}}^2$ and $\normi{\mathbf{q}+\mathbf{b}}^2\leq2\normi{\mathbf{q}}^2+2\normi{\mathbf{b}}^2$,
\begin{equation*}
    \condE{\norm{P\x(k_2)}^2}{\cF(k_1)}\leq(1+C)\condE{\norm{\mathbf{a}}^2}{\cF(k_1)}+2\condE{\norm{\mathbf{q}}^2}{\cF(k_1)}+(2+C^{-1})\condE{\norm{\mathbf{b}}^2}{\cF(k_1)}.
\end{equation*}
Then, splitting $\mathbf{b}$ into the $P\y(k_1)$ term and the gradient-difference term by $\normi{u+v}^2\leq2\normi{u}^2+2\normi{v}^2$, and using \eqref{eq:block_contraction} with $Z=P\y(k_1)$, which is $\cF^+(k_1)$-measurable, together with \eqref{eq:mart}, we obtain
\begin{equation}
    \label{eq:Pxk2_norm}
    \begin{aligned}
        &\condE{\norm{P\x(k_2)}^2}{\cF(k_1)}\leq(1+C)\delta^{\floor{\frac{m}{B}}}\norm{P\x(k_1)}^2+2(2+C^{-1})\alpha^2m^2\delta^{\floor{\frac{m}{B}}}\condE{\norm{P\y(k_1)}^2}{\cF(k_1)}\\
        &\quad+8\alpha^2m^2\sum_{t=k_1}^{k_2-1}\condE{\norm{\bs{\Delta}(t)}^2}{\cF(k_1)} +4(2+C^{-1})\alpha^2m^3L^2\sum_{t=k_1}^{k_2-1}\sum_{i=1}^n\condE{\norm{x_i(t)-\bar{x}(k_1)}^2}{\cF(k_1)}.
    \end{aligned}
\end{equation}

Here, regrouping the noise terms by $\bs{\Delta}(t)$ gives coefficient matrices with spectral norm at most $2m$ by \eqref{eq:W_prod_norm}, so \eqref{eq:mart} applies with $a_t=2m$. The last term above follows from
\begin{equation}
    \label{eq:nablaF_diff}
    \begin{aligned}
        &\norm{\sum_{t=k_1}^{k_2-2}(k_2-1-t)\prt{\prod_{j=t+1}^{k_2-1}W(j)-\frac{\1\1^{\T}}{n}}P\brk{\nabla F(\x(t+1))-\nabla F(\x(t))}}^2\\
        &\leq\frac{m^3}{2}\sum_{t=k_1}^{k_2-2}\norm{\nabla F(\x(t+1))-\nabla F(\x(t))}^2\leq\frac{m^3L^2}{2}\sum_{t=k_1}^{k_2-2}\sum_{i=1}^n\norm{x_i(t+1)-x_i(t)}^2\\
        &\leq 2m^3L^2\sum_{t=k_1}^{k_2-1}\sum_{i=1}^n\norm{x_i(t)-\bar{x}(k_1)}^2,
    \end{aligned}
\end{equation}
where the last step uses $\normi{x_i(t+1)-x_i(t)}^2\leq2\normi{x_i(t+1)-\bar{x}(k_1)}^2+2\normi{x_i(t)-\bar{x}(k_1)}^2$. Substituting \eqref{eq:Delta_bound} into \eqref{eq:Pxk2_norm} yields \eqref{eq:Pixk2}.

\textbf{Proof of \eqref{eq:Piyk2}.} 
Set $t=k_2$ in \eqref{eq:Pyk}. We write $P\y(k_1)=P\hat{\y}(k_1)+P\bs{\Delta}(k_1)$ with $\hat{\y}(k_1):=\y(k_1)-\bs{\Delta}(k_1)=\y(k_1)-\g(k_1)+\nabla F(\x(k_1))$, which is $\cF(k_1)$-measurable because $\y(0)-\g(0)=0$, $\y(k_1)-\g(k_1)=W(k_1-1)\y(k_1-1)-\g(k_1-1)$ for $k_1\geq1$, and $\x(k_1)$ is $\cF(k_1)$-measurable. Let $\mathbf{a}:=\prti{\prod_{j=k_1}^{k_2-1}W(j)-\frac{\1\1^{\T}}{n}}P\hat{\y}(k_1)$, let $\mathbf{q}$ collect the noise terms (involving $\bs{\Delta}(s)$), and let $\mathbf{b}$ be the remaining terms. As in the proof of \eqref{eq:Pixk2}, $\condEi{\inproi{\mathbf{a},\mathbf{q}}}{\cF(k_1)}=0$. Hence, by $2\inproi{\mathbf{a},\mathbf{b}}\leq\frac{1-c}{c}\normi{\mathbf{a}}^2+\frac{c}{1-c}\normi{\mathbf{b}}^2$ and $\normi{\mathbf{q}+\mathbf{b}}^2\leq2\normi{\mathbf{q}}^2+2\normi{\mathbf{b}}^2$,
\begin{equation*}
    \condE{\norm{P\y(k_2)}^2}{\cF(k_1)}\leq\frac{1}{c}\condE{\norm{\mathbf{a}}^2}{\cF(k_1)}+2\condE{\norm{\mathbf{q}}^2}{\cF(k_1)}+\frac{2-c}{1-c}\condE{\norm{\mathbf{b}}^2}{\cF(k_1)}.
\end{equation*}
Since $\condEi{\bs{\Delta}(k_1)}{\cF(k_1)}=0$, we have 
\begin{align*}
    \condE{\norm{P\y(k_1)}^2}{\cF(k_1)}=\norm{P\hat{\y}(k_1)}^2+\condE{\norm{P\bs{\Delta}(k_1)}^2}{\cF(k_1)}\geq\norm{P\hat{\y}(k_1)}^2.
\end{align*}
Invoking \eqref{eq:block_contraction} with $Z=P\hat{\y}(k_1)$ and the tower property leads to
\begin{align*}
    \condE{\norm{\mathbf{a}}^2}{\cF(k_1)} \leq \delta^{\floor{\frac{m}{B}}} \norm{P\hat{\y}(k_1)}^2\leq \delta^{\floor{\frac{m}{B}}} \condE{\norm{P\y(k_1)}^2}{\cF(k_1)}.
\end{align*}
Applying \eqref{eq:mart} with $a_t=2$, an argument similar to that for \eqref{eq:nablaF_diff}, and the inequality $\frac{2-c}{1-c}\leq\frac{2}{1-c}$, we obtain
\begin{equation}
    \label{eq:Pyk_norm}
    \begin{aligned}
        \condE{\norm{P\y(k_2)}^2}{\cF(k_1)}&\leq\frac{\delta^{\floor{\frac{m}{B}}}}{c}\condE{\norm{P\y(k_1)}^2}{\cF(k_1)}+8\sum_{s=k_1}^{k_2}\condE{\norm{\bs{\Delta}(s)}^2}{\cF(k_1)}\\
        &\quad+\frac{8mL^2}{1-c}\sum_{s=k_1}^{k_2}\sum_{i=1}^n\condE{\norm{x_i(s)-\bar{x}(k_1)}^2}{\cF(k_1)}.
    \end{aligned}
\end{equation}
Substituting \eqref{eq:Delta_bound} into \eqref{eq:Pyk_norm} and using $m+1\leq2m$ leads to \eqref{eq:Piyk2}.

\textbf{Proof of \eqref{eq:sumpyk}.} Let $k_1\leq t\leq k_2-1$. We write the gradient difference in \eqref{eq:Pyk} as $\brki{\nabla F(\x(s+1))-\nabla F(\1\bar{x}(k_1)^{\T})}-\brki{\nabla F(\x(s))-\nabla F(\1\bar{x}(k_1)^{\T})}$, so that \eqref{eq:Pyk} consists of five terms. Applying $\normi{\sum_{\ell=1}^5\mathbf{a}_\ell}^2\leq5\sum_{\ell=1}^5\normi{\mathbf{a}_\ell}^2$ to these five terms, and using \eqref{eq:W_prod_norm}, \eqref{eq:mart}, and Assumption~\ref{as:smooth}, we obtain
\begin{equation*}
    \begin{aligned}
        \frac{1}{5}\condE{\norm{P\y(t)}^2}{\cF(k_1)}&\leq\condE{\norm{P\y(k_1)}^2}{\cF(k_1)}+2\sum_{s=k_1}^{k_2-1}\condE{\norm{\bs{\Delta}(s)}^2}{\cF(k_1)}\\
        &\quad+2(t-k_1)L^2\sum_{s=k_1}^{k_2-1}\sum_{i=1}^n\condE{\norm{x_i(s)-\bar{x}(k_1)}^2}{\cF(k_1)}.
    \end{aligned}
\end{equation*}
Summing over $t=k_1,\ldots,k_2-1$, and using \eqref{eq:Delta_bound} and $\sum_{j=0}^{m-1}j\leq m^2/2$, yields
\begin{equation*}
    \begin{aligned}
        \frac{1}{5}\sum_{t=k_1}^{k_2-1}\condE{\norm{P\y(t)}^2}{\cF(k_1)}&\leq m\condE{\norm{P\y(k_1)}^2}{\cF(k_1)}+2m^2n\prt{\sigma^2+2C_0\sigma_f+2C_0\brk{f(\bar{x}(k_1))-f^*}}\\
        &\quad+\prt{2mLC_0+m^2L^2}\sum_{t=k_1}^{k_2-1}\sum_{i=1}^n\condE{\norm{x_i(t)-\bar{x}(k_1)}^2}{\cF(k_1)}.
    \end{aligned}
\end{equation*}
Substituting \eqref{eq:xk1k2_diff} into the above bound, we obtain
\begin{equation}
    \label{eq:Pyk_sum_norm}
    \begin{aligned}
        &\brk{1 - 10\alpha^2 m^2\prt{2mLC_0+m^2L^2}}\sum_{t=k_1}^{k_2-1}\condE{\norm{P\y(t)}^2}{\cF(k_1)}\leq 5m\condE{\norm{P\y(k_1)}^2}{\cF(k_1)}\\
        &\quad + 10m^2n\brk{1 + \frac{6\alpha^2(2mLC_0 + m^2L^2)}{n}}(\sigma^2 + 2C_0\sigma_f)\\
        &\quad+20m^2nC_0\brk{1 + \frac{12\alpha^2(2mLC_0 + m^2 L^2)}{n}}\brk{f(\bar{x}(k_1))-f^*}+\prt{40m^2LC_0+20m^3L^2}\norm{P\x(k_1)}^2\\
        &\quad+ 10\alpha^2m^3n\prt{2mLC_0 + m^2L^2}\norm{\nabla f(\bar{x}(k_1))}^2.
    \end{aligned}
\end{equation}
The stepsize condition $\alpha\leq 1/[6\sqrt{10}m^2(L + C_0)]$, together with $2mLC_0+m^2L^2\leq m^2(L+C_0)^2$, implies $\alpha^2m^2\prti{2mLC_0+m^2L^2}\leq1/360$, which gives 
\begin{align*}
    &1 - 10\alpha^2 m^2\prt{2mLC_0+m^2L^2}\geq \frac{35}{36},\quad \frac{6\alpha^2(2mLC_0 + m^2L^2)}{n} \leq \frac{1}{60m^2n}.
\end{align*}
Dividing \eqref{eq:Pyk_sum_norm} by its left-hand coefficient and using the above inequalities yields \eqref{eq:sumpyk}.

\subsection{Proof of Lemma \ref{lm:lyapnov}}\label{app:proof-6}
Throughout, $\alpha\leq(1-\delta)^2/[100m^2(L+C_0)]$, so that $\alpha m^2L\leq 1/100$ and $\alpha m^2C_0\leq 1/100$, and the stepsize conditions of Lemmas~\ref{lm:average_gradient_norm}--\ref{lm:PX} hold. We will repeatedly use
\begin{equation}
    \label{eq:alpha_small}
    \alpha^2m^4(L+C_0)^2\leq\frac{(1-\delta)^{4}}{10^4},
\end{equation}
which also gives $\alpha^2m^4L(2C_0+L)\leq 10^{-4}$.
Moreover, $m\geq B$ implies
\begin{equation}
    \label{eq:delta_largem}
    \delta^{\floor{\frac{m}{B}}}\leq \delta.
\end{equation}

\textbf{Bounding the deviation.} Substituting \eqref{eq:sumpyk} into \eqref{eq:xk1k2_diff} yields
\begin{equation}
    \label{eq:xkxbar_final}
    \begin{aligned}
        &\sum_{k=k_1}^{k_2-1}\sum_{i=1}^n\condE{\norm{x_i(k)-\bar{x}(k_1)}^2}{\cF(k_1)}\leq4m\brk{1+\frac{42\alpha^2m^4L(2C_0+L)}{4}}\norm{P\x(k_1)}^2\\
        &\quad +12\alpha^2m^3\condE{\norm{P\y(k_1)}^2}{\cF(k_1)}+22\alpha^2m^4 n\prt{1+\frac{12}{22m^2n}}(\sigma^2+2C_0\sigma_f)\\
        &\quad + 44\alpha^2m^4nC_0\prt{1+\frac{48}{44m^2n}}\brk{f(\bar{x}(k_1))-f^*}\\
        &\quad+2\alpha^2m^3n\brk{1 +11\alpha^2m^4L(2C_0+L)}\norm{\nabla f(\bar{x}(k_1))}^2\\
        &\leq5m\norm{P\x(k_1)}^2+12\alpha^2m^3\condE{\norm{P\y(k_1)}^2}{\cF(k_1)}+34\alpha^2m^4n(\sigma^2+2C_0\sigma_f)\\
        &\quad+92\alpha^2m^4nC_0\brk{f(\bar{x}(k_1))-f^*}+3\alpha^2m^3n\norm{\nabla f(\bar{x}(k_1))}^2,
    \end{aligned}
\end{equation}
where we invoked \eqref{eq:alpha_small} and $m,n\geq 1$ in the last inequality. Similarly, substituting \eqref{eq:sumpyk} into \eqref{eq:xk1k2_diff2} and then using \eqref{eq:alpha_small} and $m,n\geq1$, we obtain
\begin{equation}
    \label{eq:xkxbar_final2}
    \begin{aligned}
        &\sum_{k=k_1}^{k_2}\sum_{i=1}^n\condE{\norm{x_i(k)-\bar{x}(k_1)}^2}{\cF(k_1)}
        \leq 9m\norm{P\x(k_1)}^2+24\alpha^2m^3\condE{\norm{P\y(k_1)}^2}{\cF(k_1)}\\
        &\quad +68\alpha^2m^4n(\sigma^2+2C_0\sigma_f) +184\alpha^2m^4nC_0\brk{f(\bar{x}(k_1))-f^*}+7\alpha^2m^3n\norm{\nabla f(\bar{x}(k_1))}^2.
    \end{aligned}
\end{equation}

\textbf{Bounding the tracking error.} Take $c=3\delta/(1+2\delta)$ in \eqref{eq:Piyk2}, so that $\delta/c=(1+2\delta)/3$ and $\frac{1}{1-c}=\frac{1+2\delta}{1-\delta}\leq\frac{3}{1-\delta}$; hence $\frac{8mL^2}{1-c}+8LC_0\leq\frac{24mL}{1-\delta}\prt{L+\frac{C_0}{m}}$. Substituting \eqref{eq:delta_largem} and \eqref{eq:xkxbar_final2} into \eqref{eq:Piyk2}, we obtain
\begin{equation}
    \label{eq:Pyk2_norm_final}
    \begin{aligned}
        &\condE{\norm{P\y(k_2)}^2}{\cF(k_1)}\leq \brk{\frac{1+2\delta}{3} + \frac{576\alpha^2m^4L}{1-\delta}\prt{L + \frac{C_0}{m}}} \condE{\norm{P\y(k_1)}^2}{\cF(k_1)}\\
        &\quad +16mn\brk{1 + \frac{102\alpha^2m^4L}{1-\delta}\prt{L + \frac{C_0}{m}}}(\sigma^2+2C_0\sigma_f)\\
        &\quad+32mnC_0\brk{1 + \frac{138\alpha^2m^4L}{1-\delta}\prt{L + \frac{C_0}{m}}} \brk{f(\bar{x}(k_1))-f^*}\\
        &\quad + \frac{168\alpha^2m^4nL}{1-\delta}\prt{L + \frac{C_0}{m}}\norm{\nabla f(\bar{x}(k_1))}^2 + \frac{216m^2L}{1-\delta}\prt{L + \frac{C_0}{m}}\norm{P\x(k_1)}^2\\
        &\leq\frac{1+\delta}{2}\condE{\norm{P\y(k_1)}^2}{\cF(k_1)}+17mn(\sigma^2+2C_0\sigma_f)+33mnC_0\brk{f(\bar{x}(k_1))-f^*}\\
        &\quad+\frac{168\alpha^2m^4nL}{1-\delta}\prt{L + \frac{C_0}{m}}\norm{\nabla f(\bar{x}(k_1))}^2 + \frac{216m^2L}{1-\delta}\prt{L + \frac{C_0}{m}}\norm{P\x(k_1)}^2,
    \end{aligned}
\end{equation}
where we invoked \eqref{eq:alpha_small} and $m\geq 1$ in the last inequality.

\textbf{Bounding the consensus error.} Taking $C=\frac{1-\delta}{3\delta}$ in \eqref{eq:Pixk2}, so that $(1+C)\delta=\frac{1+2\delta}{3}$ and $2+C^{-1}=\frac{2+\delta}{1-\delta}\leq\frac{3}{1-\delta}$, noting \eqref{eq:delta_largem}, using $4\alpha^2m^2L\brki{2C_0+(2+C^{-1})mL}\leq\frac{12\alpha^2m^3L}{1-\delta}\prti{L+\frac{2C_0}{m}}$, and substituting \eqref{eq:xkxbar_final} into \eqref{eq:Pixk2}, we obtain
\begin{equation}
    \label{eq:Pxk2_norm_final}
    \begin{aligned}
        &\condE{\norm{P\x(k_2)}^2}{\cF(k_1)}\leq\brk{\frac{1+2\delta}{3}+\frac{60\alpha^2m^4L}{1-\delta}\prt{L+\frac{2C_0}{m}}}\norm{P\x(k_1)}^2\\
        &\quad+\frac{6\alpha^2m^2}{1-\delta}\brk{\delta+24\alpha^2m^4L\prt{L+\frac{2C_0}{m}}}\condE{\norm{P\y(k_1)}^2}{\cF(k_1)}\\
        &\quad+8\alpha^2m^3n\brk{1+\frac{51\alpha^2m^4L}{1-\delta}\prt{L+\frac{2C_0}{m}}}(\sigma^2+2C_0\sigma_f)\\
        &\quad+16\alpha^2m^3nC_0\brk{1+\frac{69\alpha^2m^4L}{1-\delta}\prt{L+\frac{2C_0}{m}}}\brk{f(\bar{x}(k_1))-f^*}+\frac{36\alpha^4m^6nL}{1-\delta}\prt{L+\frac{2C_0}{m}}\norm{\nabla f(\bar{x}(k_1))}^2\\
        &\leq\frac{1+\delta}{2}\norm{P\x(k_1)}^2+\frac{7\alpha^2m^2}{1-\delta}\condE{\norm{P\y(k_1)}^2}{\cF(k_1)}+9\alpha^2m^3n(\sigma^2+2C_0\sigma_f)\\
        &\quad+17\alpha^2m^3nC_0\brk{f(\bar{x}(k_1))-f^*}+\frac{36\alpha^4m^6nL}{1-\delta}\prt{L+\frac{2C_0}{m}}\norm{\nabla f(\bar{x}(k_1))}^2,
    \end{aligned}
\end{equation}
where we invoked \eqref{eq:alpha_small} and $m\geq 1$ in the last inequality.

\textbf{Bounding the objective gap.} Substituting \eqref{eq:xbarxbar1} into \eqref{eq:descent_f} leads to
\begin{equation}
    \label{eq:descent_f1}
    \begin{aligned}
        &\condE{f(\bar{x}(k_2))-f^*}{\cF(k_1)}\leq\prt{1+\frac{4\alpha^2mLC_0}{n}+\frac{32\alpha^4m^2L^2C_0^2}{n^2}}\brk{f(\bar{x}(k_1))-f^*} \\
        &\quad -\frac{\alpha m }{2}\prt{1-\frac{64\alpha^3m^2L^2C_0}{3n}}\norm{\nabla f(\bar{x}(k_1))}^2 + \frac{\alpha^2mL}{n}\prt{1+\frac{8\alpha^2m L C_0}{n}}(\sigma^2+2C_0\sigma_f)\\
        &\quad+\frac{\alpha L^2}{n}\prt{1+\frac{32\alpha^3mLC_0^2}{n^2}+\frac{16\alpha^3m^2L^2C_0}{n}}\sum_{k=k_1}^{k_2-1}\sum_{i=1}^n\condE{\norm{x_i(k)-\bar{x}(k_1)}^2}{\cF(k_1)}\\
        &\leq\prt{1+\frac{8\alpha^2mLC_0}{n}}\brk{f(\bar{x}(k_1))-f^*}-\frac{\alpha m}{2}\prt{1-2\alpha^2m^2L^2}\norm{\nabla f(\bar{x}(k_1))}^2+\frac{2\alpha^2mL}{n}(\sigma^2+2C_0\sigma_f)\\
        &\quad+\frac{2\alpha L^2}{n}\sum_{k=k_1}^{k_2-1}\sum_{i=1}^n\condE{\norm{x_i(k)-\bar{x}(k_1)}^2}{\cF(k_1)}\\
        &\leq \prt{1 + \frac{8\alpha^2mLC_0}{n} + 184\alpha^3m^4L^2 C_0}\brk{f(\bar{x}(k_1))-f^*}-\frac{\alpha m}{2}\prt{1-2\alpha^2m^2L^2 - 12\alpha^2m^2L^2}\norm{\nabla f(\bar{x}(k_1))}^2\\
        &\quad +\frac{10\alpha mL^2}{n}\norm{P\x(k_1)}^2+\frac{24\alpha^3m^3L^2}{n}\condE{\norm{P\y(k_1)}^2}{\cF(k_1)} +\frac{2\alpha^2mL}{n}\prt{1 + 34\alpha m^3 nL}(\sigma^2+2C_0\sigma_f),
    \end{aligned}
\end{equation}
where we used $\frac{8\alpha^2mLC_0}{n}\leq1$ and $\frac{32\alpha C_0}{3n}\leq1$ (since $\alpha m^2L\leq1/100$ and $\alpha m^2C_0\leq1/100$) in the second inequality, and invoked \eqref{eq:xkxbar_final} in the last inequality.

\textbf{Combining the bounds.} Substituting \eqref{eq:Pyk2_norm_final}--\eqref{eq:descent_f1} into \eqref{eq:lya_can} leads to
\begin{equation}
    \label{eq:lya_s1}
    \begin{aligned}
        &\condE{\cL(k_2)}{\cF(k_1)}
        \leq \brk{1+\frac{8\alpha^2mLC_0}{n}+184\alpha^3m^4L^2C_0+\frac{17\cC_1\alpha^3m^5L^2C_0}{1-\delta}+\frac{33\cC_2\alpha^3m^5L^2C_0}{(1-\delta)^3}}\brk{f(\bar{x}(k_1))-f^*}\\
        &\quad-\frac{\alpha m}{2}\brk{1-14\alpha^2m^2L^2-\frac{72\cC_1\alpha^4m^7L^3}{(1-\delta)^2}\prt{L+\frac{2C_0}{m}}-\frac{336\cC_2\alpha^4m^7L^3}{(1-\delta)^4}\prt{L+\frac{C_0}{m}}}\norm{\nabla f(\bar{x}(k_1))}^2\\
        &\quad+\frac{\alpha m^2L^2}{n(1-\delta)}\brk{\frac{10(1-\delta)}{m}+\frac{1+\delta}{2}\cC_1+\frac{216\alpha^2m^4L\cC_2}{(1-\delta)^3}\prt{L+\frac{C_0}{m}}}\norm{P\x(k_1)}^2\\
        &\quad+\frac{\alpha^3m^4L^2}{n(1-\delta)^3}\brk{\frac{24(1-\delta)^3}{m}+7\cC_1(1-\delta)+\frac{1+\delta}{2}\cC_2}\condE{\norm{P\y(k_1)}^2}{\cF(k_1)}\\
        &\quad+\prt{\frac{2\alpha^2mL}{n}+68\alpha^3m^4L^2+\frac{9\cC_1\alpha^3m^5L^2}{1-\delta}+\frac{17\cC_2\alpha^3m^5L^2}{(1-\delta)^3}}(\sigma^2+2C_0\sigma_f).
    \end{aligned}
\end{equation}
It suffices to choose $\cC_1$ and $\cC_2$ so that the coefficients of $\normi{P\x(k_1)}^2$ and $\condE{\normi{P\y(k_1)}^2}{\cF(k_1)}$ in \eqref{eq:lya_s1} do not exceed their weights in $\cL(k_1)$, i.e.,
\begin{subequations}
    \label{eq:cCs}
    \begin{align}
        &\frac{10(1-\delta)}{m}+ \frac{1+\delta}{2}\cC_1 + \frac{216\alpha^2m^4L\cC_2}{(1-\delta)^3}\prt{L+\frac{C_0}{m}}\leq \cC_1,\label{eq:c1}\\
        &\frac{24(1-\delta)^3}{m}+7\cC_1(1-\delta)+\frac{1+\delta}{2}\cC_2\leq \cC_2.\label{eq:c2}
    \end{align}
\end{subequations}
Since $m\geq1$, \eqref{eq:c2} holds with $\cC_2=14\cC_1+48$. By \eqref{eq:alpha_small} and $m\geq 1$, \eqref{eq:c1} holds if
\begin{align*}
    10+\frac{216(14\cC_1+48)}{10^4}\leq\frac{\cC_1}{2}.
\end{align*}
Hence, it suffices to set $\cC_1=56$. Then $\cC_2=832$. Consequently, \eqref{eq:lya_s1} becomes
\begin{equation*}
    \begin{aligned}
    &\condE{\cL(k_2)}{\cF(k_1)}
        \leq \brk{1+\frac{8\alpha^2mLC_0}{n}+184\alpha^3m^4L^2C_0\prt{1 + \frac{952m}{184(1-\delta)} + \frac{27456m}{184(1-\delta)^3} }}\condE{\cL(k_1)}{\cF(k_1)}\\
        &\quad-\frac{\alpha m}{2}\brk{1-14\alpha^2m^2L^2-\frac{4032\alpha^4m^7L^3}{(1-\delta)^2}\prt{L+\frac{2C_0}{m}}-\frac{279552\alpha^4m^7L^3}{(1-\delta)^4}\prt{L+\frac{C_0}{m}}}\norm{\nabla f(\bar{x}(k_1))}^2\\
        &\quad+\brk{\frac{2\alpha^2mL}{n}+68\alpha^3m^4L^2\prt{1 + \frac{504m}{68(1-\delta)} + \frac{14144 m}{68(1-\delta)^3}}}(\sigma^2+2C_0\sigma_f).
    \end{aligned}
\end{equation*}

Invoking \eqref{eq:alpha_small} and $m\geq1$ leads to the desired result.

\subsection{Proof of Lemma \ref{lm:gradient-sum}}\label{app:proof-8}
The stepsize condition implies that of Lemma~\ref{lm:lyapnov}, so \eqref{eq:lyap1} applies to every window from $k_t$ to $k_{t+1}$. Define
\begin{equation*}
    \cA:=\frac{8\alpha^2mLC_0}{n}+\frac{28592\alpha^3m^5L^2C_0}{(1-\delta)^3},\quad \tcL(k_t):= \frac{\cL(k_t)}{(1 + \cA)^t}.
\end{equation*}

The stepsize condition, together with $T+1\leq2K/m$, $LC_0 \leq (L+C_0)^2/4$, and $L^2C_0\leq(L+C_0)^3$, yields
\begin{align*}
    \frac{8\alpha^2mLC_0 (T + 1)}{n} \leq \frac{4}{9},\quad \frac{28592\alpha^3m^5L^2C_0(T+1)}{(1-\delta)^3}\leq \frac{57184}{50^3}\leq\frac{5}{9}.
\end{align*}
Hence,
\begin{equation}
    \label{eq:growth}
    \prt{1+\cA}^{T+1}\leq\exp\prt{(T+1)\cA}\leq\exp(1).
\end{equation}

Taking $k_1=k_t$ and $k_2=k_{t+1}$ in \eqref{eq:lyap1} and taking the full expectation, we obtain
\begin{equation}
    \label{eq:lyap_full}
    \E\brk{\cL(k_{t+1})}\leq\prt{1+\cA}\E\brk{\cL(k_t)}-\frac{\alpha m}{4}\E\brk{\norm{\nabla f(\bar{x}(k_t))}^2}+\prt{\frac{2\alpha^2mL}{n}+\frac{14716\alpha^3m^5L^2}{(1-\delta)^3}}(\sigma^2+2C_0\sigma_f).
\end{equation}

\textbf{Bounding the gradient sum.} Multiplying \eqref{eq:lyap_full} by $\prti{1+\cA}^{-(t+1)}$ gives
\begin{equation*}
    \begin{aligned}
        \E\brk{\tcL(k_{t + 1})}&\leq\E\brk{\tcL(k_t)}-\frac{\alpha m}{4(1 + \cA)^{t + 1}}\E\brk{\norm{\nabla f(\bar{x}(k_t))}^2}+ \prt{\frac{2\alpha^2mL}{n}+\frac{14716\alpha^3m^5L^2}{(1-\delta)^3}}\frac{\sigma^2+2C_0\sigma_f}{(1 + \cA)^{t + 1}}.
    \end{aligned}
\end{equation*}
Summing over $t=0,\ldots,T$, we obtain
\begin{equation}
    \label{eq:gradsum}
    \begin{aligned}
        &\frac{\alpha m}{4}\prt{1+\cA}^{-(T+1)}\sum_{t=0}^{T}\E\brk{\norm{\nabla f(\bar x(k_t))}^2}\leq\frac{\alpha m}{4}\sum_{t=0}^{T}\prt{1+\cA}^{-(t+1)}\E\brk{\norm{\nabla f(\bar x(k_t))}^2}\\
        &\leq\E\brk{\tcL(0)}-\E\brk{\tcL(k_{T+1})}+\sum_{t=0}^{T}\prt{1+\cA}^{-(t+1)}\prt{\frac{2\alpha^2mL}{n}+\frac{14716\alpha^3m^5L^2}{(1-\delta)^3}}(\sigma^2+2C_0\sigma_f)\\
        &\leq\E\brk{\tcL(0)}+(T+1)\prt{\frac{2\alpha^2mL}{n}+\frac{14716\alpha^3m^5L^2}{(1-\delta)^3}}(\sigma^2+2C_0\sigma_f),
    \end{aligned}
\end{equation}
where the first inequality uses $\cA\geq0$, the second follows by telescoping with $k_0=0$, and the last uses $\tcL(k_{T+1})\geq0$ and $(1+\cA)^{-(t+1)}\leq1$. Since $\tcL(0)=\cL(0)$, multiplying both sides by $\frac{4}{\alpha m}(1+\cA)^{T+1}$ and applying \eqref{eq:growth} yields \eqref{eq:grad_sum}.

\textbf{Bounding the Lyapunov function.} For $0\leq t\leq T+1$, \eqref{eq:lyap_full} yields
\begin{equation}
    \label{eq:cL_unroll}
    \begin{aligned}
        \E\brk{\cL(k_t)}&\leq\prt{1+\cA}^t\E\brk{\cL(0)}+\sum_{s=0}^{t-1}\prt{1+\cA}^s\prt{\frac{2\alpha^2mL}{n}+\frac{14716\alpha^3m^5L^2}{(1-\delta)^3}}(\sigma^2+2C_0\sigma_f)\\
        &\leq\prt{1+\cA}^{T+1}\brk{\E\brk{\cL(0)}+(T+1)\prt{\frac{2\alpha^2mL}{n}+\frac{14716\alpha^3m^5L^2}{(1-\delta)^3}}(\sigma^2+2C_0\sigma_f)},
    \end{aligned}
\end{equation}
where we used $\cA\geq0$. Substituting \eqref{eq:growth} into \eqref{eq:cL_unroll} leads to \eqref{eq:cLkt}.

\subsection{Proof of Theorem \ref{thm:gt-tv}}\label{app:proof-9}

Throughout, the stepsize satisfies the conditions of Lemmas~\ref{lem:block_errors} and~\ref{lm:gradient-sum} with $m=B\geq1$, so \eqref{eq:alpha_small} holds. Since $K\geq m$, we also have $T+1\leq K/m+1\leq 2K/m$.

Summing \eqref{eq:cons_goal} over $t=0,\ldots,T$ and substituting the result into \eqref{eq:goal}, we obtain
\begin{equation}\label{eq:final1}
    \begin{aligned}
    &\frac{1}{nK}\sum_{k=0}^{K-1}\sumn \E\brk{\norm{\nabla f(x_i(k))}^2} \leq \prt{\frac{2m}{K}+\frac{6\alpha^2m^3L^2}{K}}\sum_{t=0}^T\E\brk{\norm{\nabla f(\bar{x}(k_t))}^2}\\
    &\quad+\frac{10mL^2}{nK}\sum_{t=0}^T\E\brk{\norm{P\x(k_t)}^2}+\frac{24\alpha^2m^3L^2}{nK}\sum_{t=0}^T\E\brk{\norm{P\y(k_t)}^2}\\
    &\quad+\frac{68\alpha^2m^4L^2(T+1)}{K}(\sigma^2+2C_0\sigma_f)+\frac{184\alpha^2m^4L^2C_0}{K}\sum_{t=0}^T\E\brk{f(\bar{x}(k_t))-f^*}.
    \end{aligned}
\end{equation}

\textbf{Accumulated consensus and tracking errors.} Combining \eqref{eq:Pxk2_E} and \eqref{eq:Pyk2_E} yields
\begin{equation}
    \label{eq:H_rec}
    \begin{aligned}
        &\E\brk{\norm{P\x(k_{t+1})}^2}+\frac{18\alpha^2m^2}{(1-\delta)^2}\E\brk{\norm{P\y(k_{t+1})}^2}\leq\brk{\frac{1+\delta}{2}+\frac{3888\alpha^2m^4L}{(1-\delta)^3}\prt{L+\frac{C_0}{m}}}\E\brk{\norm{P\x(k_t)}^2}\\
        &\quad +\brk{\frac{7\alpha^2m^2}{1-\delta} + \frac{(1 + \delta)9\alpha^2m^2}{(1-\delta)^2}}\E\brk{\norm{P\y(k_t)}^2}+ 9\alpha^2m^3n\prt{1+\frac{34}{(1-\delta)^2}}(\sigma^2+2C_0\sigma_f)\\
        &\quad +17\alpha^2m^3nC_0\prt{1+\frac{594}{17(1-\delta)^2}}\E\brk{f(\bar{x}(k_t))-f^*}\\
        &\quad+\frac{36\alpha^4m^6nL}{(1-\delta)^3}\brk{(1-\delta)^2\prt{L+\frac{2C_0}{m}}+84\prt{L+\frac{C_0}{m}}}\E\brk{\norm{\nabla f(\bar{x}(k_t))}^2}\\
        &\leq\frac{8+\delta}{9}\brk{\E\brk{\norm{P\x(k_t)}^2}+\frac{18\alpha^2m^2}{(1-\delta)^2}\E\brk{\norm{P\y(k_t)}^2}}+\frac{315\alpha^2m^3n}{(1-\delta)^2}(\sigma^2+2C_0\sigma_f)\\
        &\quad+\frac{611\alpha^2m^3nC_0}{(1-\delta)^2}\E\brk{f(\bar{x}(k_t))-f^*}+\alpha^2m^2n\E\brk{\norm{\nabla f(\bar{x}(k_t))}^2},
    \end{aligned}
\end{equation}
where we used \eqref{eq:alpha_small}. 

Summing \eqref{eq:H_rec} over $t=0,\ldots,T-1$ and adding $\E\brki{\normi{P\x(0)}^2}+\frac{18\alpha^2m^2}{(1-\delta)^2}\E\brki{\normi{P\y(0)}^2}$ to both sides, we obtain
\begin{equation}
    \label{eq:H_sum}
    \begin{aligned}
        &\sum_{t=0}^T\brk{\E\brk{\norm{P\x(k_t)}^2}+\frac{18\alpha^2m^2}{(1-\delta)^2}\E\brk{\norm{P\y(k_t)}^2}}\leq\frac{9}{1-\delta}\crk{\norm{P\x(0)}^2+\frac{18\alpha^2m^2}{(1-\delta)^2}\E\brk{\norm{P\y(0)}^2}}\\
        &\quad+\frac{2835\alpha^2m^3n T}{(1-\delta)^3}(\sigma^2+2C_0\sigma_f)+\frac{5499\alpha^2m^3nC_0}{(1-\delta)^3}\sum_{t=0}^{T-1}\E\brk{f(\bar{x}(k_t))-f^*}+\frac{9\alpha^2m^2n}{1-\delta}\sum_{t=0}^{T-1}\E\brk{\norm{\nabla f(\bar{x}(k_t))}^2}.
    \end{aligned}
\end{equation}

\textbf{Combining the bounds.} Since
\begin{align*}
    &\frac{10mL^2}{nK}\sum_{t=0}^T\E\brk{\norm{P\x(k_t)}^2}+\frac{24\alpha^2m^3L^2}{nK}\sum_{t=0}^T\E\brk{\norm{P\y(k_t)}^2}\\
    &\leq \frac{10mL^2}{nK}\sum_{t=0}^T\brk{\E\brk{\norm{P\x(k_t)}^2}+\frac{18\alpha^2m^2}{(1-\delta)^2}\E\brk{\norm{P\y(k_t)}^2}},
\end{align*}
substituting \eqref{eq:H_sum} into \eqref{eq:final1} yields
\begin{equation}
    \label{eq:final2}
    \begin{aligned}
        &\frac{1}{nK}\sum_{k=0}^{K-1}\sumn \E\brk{\norm{\nabla f(x_i(k))}^2}
        \leq\prt{\frac{2m}{K}+\frac{6\alpha^2m^3L^2}{K}+\frac{90\alpha^2m^3L^2}{(1-\delta)K}}\sum_{t=0}^T\E\brk{\norm{\nabla f(\bar{x}(k_t))}^2}\\
        &\quad+\brk{184+\frac{54990}{(1-\delta)^3}}\frac{\alpha^2m^4L^2C_0}{K}\sum_{t=0}^T\E\brk{f(\bar{x}(k_t))-f^*}+\brk{68+\frac{28350}{(1-\delta)^3}}\frac{\alpha^2m^4L^2(T+1)}{K}(\sigma^2+2C_0\sigma_f)\\
        &\quad+\frac{90mL^2}{(1-\delta)nK}\norm{P\x(0)}^2+\frac{1620\alpha^2m^3L^2}{(1-\delta)^3nK}\E\brk{\norm{P\y(0)}^2}\\
        &\leq\frac{3m}{K}\sum_{t=0}^T\E\brk{\norm{\nabla f(\bar{x}(k_t))}^2}+\frac{55174\alpha^2m^4L^2C_0}{(1-\delta)^3K}\sum_{t=0}^T\E\brk{f(\bar{x}(k_t))-f^*}\\
        &\quad+\frac{28418\alpha^2m^4L^2(T+1)}{(1-\delta)^3K}(\sigma^2+2C_0\sigma_f)+\frac{90mL^2}{(1-\delta)nK}\norm{P\x(0)}^2+\frac{1620\alpha^2m^3L^2}{(1-\delta)^3nK}\E\brk{\norm{P\y(0)}^2},
    \end{aligned}
\end{equation}
where we used \eqref{eq:alpha_small}.

Since $f(\bar{x}(k_t)) - f^*\leq \cL(k_t)$ for all $t\geq 0$, substituting \eqref{eq:grad_sum} and \eqref{eq:cLkt} into \eqref{eq:final2} yields
\begin{equation}
    \label{eq:final3}
    \begin{aligned}
        &\frac{1}{nK}\sum_{k=0}^{K-1}\sumn \E\brk{\norm{\nabla f(x_i(k))}^2}\leq\frac{\exp(1)}{K}\brk{\frac{12}{\alpha}+\frac{55174\alpha^2m^4L^2C_0(T+1)}{(1-\delta)^3}}\E\brk{\cL(0)}\\
        &\quad+\frac{T+1}{K}\bigg[\frac{24\exp(1)m\alpha L}{n}+\frac{(176592\exp(1)m+28418)\alpha^2m^4L^2}{(1-\delta)^3}\\
        &\quad+\frac{55174\exp(1)\alpha^2m^4L^2C_0(T+1)}{(1-\delta)^3}\prt{\frac{2\alpha^2mL}{n}+\frac{14716\alpha^3m^5L^2}{(1-\delta)^3}}\bigg](\sigma^2+2C_0\sigma_f)\\
        &\quad+\frac{90mL^2}{(1-\delta)nK}\norm{P\x(0)}^2+\frac{1620\alpha^2m^3L^2}{(1-\delta)^3nK}\E\brk{\norm{P\y(0)}^2}\\
        &\leq\frac{13\exp(1)}{\alpha K}\E\brk{\cL(0)}+\brk{\frac{52\exp(1)\alpha L}{n}+\frac{(382616\exp(1)+56836)\alpha^2m^4L^2}{(1-\delta)^3}}(\sigma^2+2C_0\sigma_f)\\
        &\quad+\frac{90mL^2}{(1-\delta)nK}\norm{P\x(0)}^2+\frac{1620\alpha^2m^3L^2}{(1-\delta)^3nK}\E\brk{\norm{P\y(0)}^2}.
    \end{aligned}
\end{equation}
Here, the last inequality uses $T+1\leq2K/m$, $m\geq1$, and
\begin{align*}
    \frac{55174\alpha^2m^4L^2C_0(T+1)}{(1-\delta)^3}\leq\frac{110348\alpha^2m^3L^2C_0K}{(1-\delta)^3}\leq\frac{1}{\alpha},
\end{align*}
which follows from $\alpha^3\leq\frac{(1-\delta)^3}{125000Km^4(L+C_0)^3}$ and $L^2C_0\leq(L+C_0)^3$ in the last inequality.

\textbf{Proof of \eqref{eq:gt-tv}.} Since $y_i(0)=g_i(0)$, we have
\begin{equation}
    \label{eq:Py0}
    \begin{aligned}
        \E\brk{\norm{P\y(0)}^2}&=\norm{P\nabla F(\x(0))}^2+\E\brk{\norm{P\prt{\g(0)-\nabla F(\x(0))}}^2}\\
        &\leq\sumn\norm{\nabla f_i(x_i(0))}^2+\sumn\E\brk{\norm{g_i(0)-\nabla f_i(x_i(0))}^2}\\
        &\leq2\sumn\norm{\nabla f_i(\bar x(0))}^2+2L^2\norm{P\x(0)}^2+n\sigma^2+C_0\sumn\brk{f_i(x_i(0))-f_i^*}\\
        &\leq2\sumn\norm{\nabla f_i(\bar x(0))}^2+L(2L+C_0)\norm{P\x(0)}^2+2nC_0\Delta_f+n(\sigma^2+2C_0\sigma_f),
    \end{aligned}
\end{equation}
where we used Assumptions~\ref{as:abc} and \ref{as:smooth} and \eqref{eq:fi} with $k=0$. Substituting $\cL(0)$ from Lemma~\ref{lm:gradient-sum} into \eqref{eq:final3}, we have
\begin{equation}
    \label{eq:final4}
    \begin{aligned}
        &\frac{1}{nK}\sum_{k=0}^{K-1}\sumn \E\brk{\norm{\nabla f(x_i(k))}^2}\leq\frac{13\exp(1)\Delta_f}{\alpha K} + \frac{(90m+728\exp(1)m^2)L^2}{(1-\delta)nK}\norm{P\x(0)}^2\\
        &\quad +\frac{(1620+10816\exp(1)m)\alpha^2m^3L^2}{(1-\delta)^3nK}\E\brk{\norm{P\y(0)}^2}\\
        &\quad+\brk{\frac{52\exp(1)\alpha L}{n}+\frac{(382616\exp(1)+56836)\alpha^2m^4L^2}{(1-\delta)^3}}(\sigma^2+2C_0\sigma_f)\\
        &\leq\frac{13\exp(1)\Delta_f}{\alpha K}+\frac{7C_0\Delta_f}{K} +\brk{\frac{52\exp(1)\alpha L}{n}+\frac{(382616\exp(1)+87857)\alpha^2m^4L^2}{(1-\delta)^3}}(\sigma^2+2C_0\sigma_f)\\
        &\quad+\frac{2076m^2L(L+C_0)}{(1-\delta)nK}\norm{P\x(0)}^2+\frac{62042\alpha^2m^4L^2}{(1-\delta)^3nK}\sumn\norm{\nabla f_i(\bar x(0))}^2,
    \end{aligned}
\end{equation}
where the second inequality substitutes \eqref{eq:Py0}, uses $1620+10816\exp(1)m\leq31021m$, and bounds the resulting terms as follows
\begin{align*}
    \frac{31021\alpha^2m^4L^2}{(1-\delta)^3nK}\cdot L(2L+C_0)\norm{P\x(0)}^2&\leq\frac{7(1-\delta)L(L+C_0)}{nK}\norm{P\x(0)}^2,\\
    \frac{31021\alpha^2m^4L^2}{(1-\delta)^3nK}\cdot2nC_0\Delta_f&\leq\frac{7C_0\Delta_f}{K},\\
    \frac{31021\alpha^2m^4L^2}{(1-\delta)^3nK}\cdot n(\sigma^2+2C_0\sigma_f)&\leq\frac{31021\alpha^2m^4L^2}{(1-\delta)^3}(\sigma^2+2C_0\sigma_f),\\
    \frac{(90m+728\exp(1)m^2)L^2}{(1-\delta)nK}+\frac{7(1-\delta)L(L+C_0)}{nK}&\leq\frac{2076m^2L(L+C_0)}{(1-\delta)nK}.
\end{align*}
Here, the first two inequalities use $\frac{\alpha^2m^4L^2}{(1-\delta)^4}\leq10^{-4}$ by \eqref{eq:alpha_small} and $L(2L+C_0)\leq2L(L+C_0)$, the third uses $K\geq1$, and the last uses $m\geq1$ and $1-\delta\leq1$. Letting $m = B$ yields the desired \eqref{eq:gt-tv}.

\textbf{Proof of \eqref{eq:order}.} With the stepsize in Theorem~\ref{thm:gt-tv}, we have
\begin{equation}
    \label{eq:step_inv}
    \begin{aligned}
        &\frac{1}{\alpha K}=2\sqrt{\frac{L(\sigma^2+2C_0\sigma_f)}{nK\Delta_f}}+(L+C_0)\brk{\frac{3}{\sqrt{nK}}+\frac{50B^{4/3}}{(1-\delta)K^{2/3}}+\frac{100B^2}{(1-\delta)^2K}},\\
        &\frac{\alpha L}{n}\leq\frac{1}{2}\sqrt{\frac{L\Delta_f}{nK(\sigma^2+2C_0\sigma_f)}},\quad \frac{\alpha^2B^4L^2}{(1-\delta)^3}\leq\frac{B^{4/3}}{2500(1-\delta)K^{2/3}}.
    \end{aligned}
\end{equation}
Substituting \eqref{eq:step_inv} into \eqref{eq:gt-tv} yields \eqref{eq:order}.

\bibliographystyle{siamplain}
\bibliography{references_all}
\end{document}